\documentclass[11pt,letterpaper]{article}
\usepackage[margin=1.1in,top=1.05in,bottom=1.05in,
            headheight=15pt,headsep=16pt,footskip=30pt]{geometry}
\usepackage[T1]{fontenc}
\usepackage{newpxtext}
\usepackage{amsmath,amsthm}
\usepackage{newpxmath}
\usepackage{microtype}
\usepackage{xcolor,fancyhdr,titlesec,booktabs}
\usepackage{tikz,caption}
\usetikzlibrary{arrows.meta}
\definecolor{ink}{HTML}{162D3D}
\definecolor{accent}{HTML}{165E60}
\usepackage[colorlinks,linkcolor=accent,citecolor=accent,urlcolor=accent,
            bookmarksnumbered]{hyperref}
\renewcommand{\sectionmark}[1]{}
\renewcommand{\subsectionmark}[1]{}
\makeatletter
\newcommand{\paperpart}[1]{%
  \part{#1}\def\@currentlabelname{#1}%
  \markright{Part~\thepart\enspace\textperiodcentered\enspace #1}}
\makeatother
\titleformat{\part}[display]
  {\thispagestyle{plain}\centering\color{ink}\normalfont\huge}
  {\large\color{accent}\textls[150]{\scshape Part \thepart}}{5pt}{}
  [\vspace{4pt}\color{accent}\rule{3em}{0.65pt}]
\titlespacing*{\part}{0pt}{0pt}{18pt}
\titleformat{\section}[hang]{\color{ink}\Large\bfseries}
  {\color{accent}\thesection}{0.65em}{}
\titleformat{\subsection}[hang]{\color{ink}\large\bfseries}
  {\color{accent}\thesubsection}{0.65em}{}
\titlespacing*{\section}{0pt}{3ex plus .8ex minus .4ex}{1.3ex}
\titlespacing*{\subsection}{0pt}{2.3ex plus .5ex minus .3ex}{.9ex}
\titlespacing*{\paragraph}{0pt}{1.8ex plus .5ex minus .3ex}{.65em}
\makeatletter
\renewcommand*{\l@section}{\@dottedtocline{1}{0em}{1.9em}}
\makeatother

\newtheoremstyle{result}{9pt plus 2pt}{9pt plus 2pt}
  {\itshape}{}{\bfseries\color{accent}}{.}{.55em}{}
\theoremstyle{result}
\newtheorem{theorem}{Theorem}[section]
\newtheorem{corollary}[theorem]{Corollary}
\newtheorem{lemma}[theorem]{Lemma}
\newtheorem{prop}[theorem]{Proposition}
\newtheoremstyle{upright}{9pt plus 2pt}{9pt plus 2pt}
  {\normalfont}{}{\bfseries\color{accent}}{.}{.55em}{}
\theoremstyle{upright}
\newtheorem{remark}[theorem]{Remark}
\numberwithin{equation}{section}

\newenvironment{properties}
  {\begin{enumerate}%
   }
  {\end{enumerate}}

\newcommand{\D}{\mathbb D}
\newcommand{\C}{\mathbb C}
\newcommand{\sph}{\widehat{\C}}
\renewcommand{\Re}{\operatorname{Re}}
\renewcommand{\Im}{\operatorname{Im}}
\newcommand{\dd}{\,d}
\renewcommand{\thepart}{\Roman{part}}
\newcommand{\Speiser}{\mathcal{S}_{\mathrm{mer}}}
\newcommand{\dist}{\operatorname{dist}}
\newcommand{\diam}{\operatorname{diam}}
\newcommand{\U}{\mathcal U}
\newcommand{\id}{\mathrm{id}}
\newcommand{\Res}{\operatorname{Res}}
\newcommand{\area}{\operatorname{area}}
\newcommand{\Def}{\mathcal J} 
\newcommand{\B}{\mathfrak B}  
\newcommand{\g}{\mathbf g}    
\title{Brjuno optimality and small cycles for rational maps\\
  and meromorphic functions of finite type}
\author{Lukas Geyer}
\date{}
\hypersetup{
  pdftitle={Brjuno optimality and small cycles for rational maps and meromorphic functions of finite type},
  pdfauthor={Lukas Geyer},
  pdfkeywords={Brjuno condition, Siegel disks, Cremer points, small cycles,
    rotation domains, small divisors, rational maps, Speiser class, quadratic differentials, inverse branches,
    Green radius, Dirichlet energy, hyperbolic area, arithmetic Nullstellensatz}
}

\makeatletter
\renewcommand{\maketitle}{%
  \thispagestyle{empty}
  \begin{center}
    \vspace*{1.5\baselineskip}
    {\color{ink}\fontsize{18}{23}\selectfont\@title\par}
    \vspace{18pt}
    {\large\scshape\textls[100]{\@author}\par}
    \vspace{8pt}
    {\color{accent}\rule{3.5em}{.65pt}\par}
  \end{center}}
\makeatother
\renewenvironment{abstract}
  {\begin{quotation}\noindent
   {\color{accent}\scshape\textls[100]{Abstract}}\par\smallskip\noindent\ignorespaces}
  {\end{quotation}}
\begin{document}
\maketitle
\begin{quote}
\begin{flushright}
  \small
  \textit{Die ich rief, die Geister,}\\
  \textit{Werd' ich nun nicht los.}\\[0.4ex]
  {\footnotesize --- Johann Wolfgang von Goethe, \emph{Der Zauberlehrling} (1797)}
\end{flushright}
\end{quote}
\vspace{0.6\baselineskip}

\begin{abstract}
We prove that an irrationally indifferent cycle of a map of finite
type, that is, a rational map of degree at least two or a transcendental
meromorphic function with finitely many singular values, is analytically
linearizable if and only if its rotation number is Brjuno.
We also give a new proof of the
Brjuno--R\"ussmann sufficiency theorem for arbitrary holomorphic germs,
including Yoccoz's lower bound
for the conformal radius of the Siegel disk in terms of the Brjuno function. Necessity and sufficiency both follow
from estimates for the Dirichlet energy of a difference of Green
functions on domains of bounded orbits. The same method gives a new proof
of P\'erez-Marco's small-cycles theorem for holomorphic germs.

Furthermore, we prove that every Cremer cycle of a map of finite type
is the Hausdorff limit of a sequence of repelling cycles whose
multipliers tend to one. For rational maps, the necessity
of the Brjuno condition settles a conjecture of Douady, and the result
on Cremer cycles answers a question of Milnor.

For rational maps and structurally finite entire functions, we also give
alternative proofs of the necessity of the Brjuno condition and of the
result on Cremer cycles, using almost invariant quadratic differentials.
A third proof of the latter uses the arithmetic Nullstellensatz.

All results in this paper have been formally verified in Lean~4.
\end{abstract}

\begin{quote}
\small
\textbf{\color{ink}Keywords.} Brjuno condition, Siegel disks, Cremer points, small
cycles, rotation domains, small divisors, rational maps, Speiser class, quadratic differentials,
inverse branches, Green radius, Dirichlet energy, hyperbolic area, arithmetic Nullstellensatz.

\textbf{\color{ink}2020 Mathematics Subject Classification.} Primary 37F50.
Secondary 37F10.
\end{quote}

\clearpage
\begingroup
\linespread{1.075}\selectfont
\hypersetup{linkcolor=ink}
\pdfbookmark[1]{Contents}{contents}
\tableofcontents
\endgroup

\markright{Introduction}
\section{Introduction}\label{sec:introduction}

\subsection{Results}\label{sec:results}

Let \(\Gamma\) be a cycle of periodic points of a meromorphic map \(f\), of exact period
\(s\) and with multiplier \(e^{2\pi i\alpha}\), where \(\alpha\) is
irrational. We call such a cycle \emph{irrationally indifferent} and
\(\alpha\) its \emph{rotation number}. Two basic questions arise.
\begin{description}
  \item[Linearizability.] Is \(f^s\) analytically conjugate to a rotation
  near each point of \(\Gamma\)?
  \item[Small cycles.] If not, does every neighborhood of \(\Gamma\)
  contain a whole cycle other than \(\Gamma\)?
\end{description}
In the first case \(\Gamma\) is a \emph{Siegel cycle}. Otherwise it is a
\emph{Cremer cycle}. For \(s=1\) we call the fixed point a \emph{Siegel
point} or a \emph{Cremer point}. Let \(p_n/q_n\) be the convergents of the
ordinary continued fraction of \(\alpha\), starting with \(q_0=1\).
We define the Brjuno function \(B\) and the set \(\mathcal B\) of
\emph{Brjuno numbers} by
\begin{equation}\label{eq:brjuno-condition}
     B(\alpha)=\sum_{n\ge0}\frac{\log q_{n+1}}{q_n},\qquad
     \mathcal B=\{\alpha\in\mathbb R\setminus\mathbb Q:B(\alpha)<\infty\}.
\end{equation}

Let \(\mathcal{R}\) be the class of rational maps of degree at least two,
and let \(\Speiser\) be the Speiser class of transcendental meromorphic
functions on \(\C\) with finitely many singular values in \(\sph\). The
singular values are the critical and asymptotic values. Over the
complement of this finite set the map is a covering. We also call the
maps in \(\mathcal{R}\cup\Speiser\) \emph{maps of finite type}.

\begin{theorem}\label{thm:brjuno}
Let \(f\in\mathcal{R}\cup\Speiser\), and let \(\Gamma\) be an irrationally
indifferent cycle of \(f\) with rotation number \(\alpha\). Then
\(\Gamma\) is a Siegel cycle if and only if \(\alpha\in\mathcal{B}\).
\end{theorem}

\begin{theorem}\label{thm:main}
Let \(f\in\mathcal{R}\cup\Speiser\), let \(\Gamma\) be a Cremer cycle of
\(f\) of exact period \(s\), and let \(p_n/q_n\) be the convergents of its
rotation number. Then \(\Gamma\) is the Hausdorff limit of repelling
cycles of exact periods \(s q_{n_j}\) whose multipliers tend to one, for
a strictly increasing sequence of indices \(n_j\) satisfying
\begin{equation}\label{eq:selected-brjuno}
                 \sum_j \frac{\log q_{n_j+1}}{q_{n_j}}=\infty .
\end{equation}
\end{theorem}

Here \(q_{n_j+1}\) immediately follows \(q_{n_j}\) in the full sequence
of denominators.

\paragraph{Necessity of the Brjuno condition.}
Douady \cite[p.~162, Remark~2]{Douady} conjectured that the Brjuno
condition is necessary for rational maps, and Rempe
\cite[Conjecture~7.3.1]{RempeThesis} made the same conjecture for
exponential maps. Theorem~\ref{thm:brjuno} confirms both conjectures.

For polynomials, Yoccoz \cite{Yoccoz} proved necessity in degree two
and Dudko, Luo and Zhang \cite[Theorem~I]{DudkoLuoZhang} recently proved
it in all degrees. Our proofs are independent of the latter work.
Yang and Zhang \cite[Theorems~A--C]{YangZhang} recently proved necessity
at the origin for the sine, tangent and exponential families.

\paragraph{Small cycles.}
Milnor \cite[p.~21, Problem~8]{MilnorProblems} asked whether every Cremer
fixed point of a rational map has small cycles. For arbitrary holomorphic
germs, P\'erez-Marco \cite[Theorem~3]{PerezMarco} proved that a Cremer
point has small cycles whenever its rotation number belongs to the class
\(\mathcal{PM}\) of \emph{P\'erez-Marco numbers}, defined by
\begin{equation}\label{eq:perez-marco-condition}
          \sum_{n\ge1} \frac{\log\log q_{n+1}}{q_n}<\infty.
\end{equation}
Theorem~\ref{thm:main} answers Milnor's question affirmatively even
when this series diverges, and
extends the conclusion to Cremer cycles of arbitrary period for both
rational maps and maps in the Speiser class.

\begin{remark}[Rotation numbers and multipliers of small cycles]\label{rem:rotation-numbers}
We can choose the cycles in Theorem~\ref{thm:main} such that near each
point of \(\Gamma\) the corresponding cycles of \(f^s\) have rotation
numbers \(p_{n_j}/q_{n_j}\), in the following sense. Write \(g\) for
\(f^s\) in a local coordinate centered at a point of \(\Gamma\). The
rotation number of a small cycle of \(g\) is the average over the cycle of
the continuous branch of \(\arg(g(z)/z)/(2\pi)\) tending to \(\alpha\) at
zero. Under a change of coordinate \(\phi\) fixing zero, this branch
changes by \(\theta(g(z))-\theta(z)\), where \(\theta(z)\) is a continuous
branch of \(\arg(\phi(z)/z)/(2\pi)\). The difference sums to zero over the
cycle, so the rotation number does not depend on the coordinate.

For these same repelling cycles we can also bound the distance of the
multipliers \(\mu_j\) from one. Write \(q=q_{n_j}\),
\(Q=q_{n_j+1}\) and \(J(q)=\log\log(16q)\). We can require
\begin{equation}\label{eq:small-multipliers}
         \frac{\log Q}{q}\ge\frac{16}{J(q)},\qquad
         |\mu_j-1|\le 16q\,Q^{-1+J(q)/q}.
\end{equation}
In particular, \(|\mu_j-1|\le Q^{-1+\varepsilon}\) for every
\(\varepsilon>0\) and all sufficiently large \(j\). Indeed, the
first inequality gives \(\log(16q)/\log Q\le J(q)\log(16q)/(16q)\).
The estimate concerns the multiplier of the entire cycle of period
\(sq\).
\end{remark}

\paragraph{Sufficiency and the size of the Siegel disk.}
R\"ussmann and Brjuno \cite{Russmann,Brjuno} proved that the Brjuno
condition suffices for linearizability of every holomorphic germ.
We give a new proof of this theorem, using the same Dirichlet integral and interpolation at
powers of the multiplier as our proof of necessity. It also yields
Yoccoz's lower bound for the size of the Siegel disk
\cite{Yoccoz,BuffCheritatRadius}.

\begin{theorem}[Quantitative linearization]\label{thm:local}
Let \(f(z)=e^{2\pi i\alpha}z+O(z^2)\) be holomorphic and univalent on
\(r\D\), with \(\alpha\in\mathcal B\). There is a simply connected
invariant domain \(0\in U\subset r\D\) on which \(f\) is conformally
conjugate to the rotation by \(2\pi\alpha\). Its conformal radius at
zero satisfies
\begin{equation}\label{eq:local-radius}
                          R(U)\ge c\,r\,e^{-B(\alpha)}
\end{equation}
with a universal constant \(c>0\).
\end{theorem}

\paragraph{Small cycles for holomorphic germs.}
In Section~\ref{sec:local-cycles} we use the same orbit domains as in
the proof of Theorem~\ref{thm:local} to give a new proof of the 
following theorem by 
P\'erez-Marco on small cycles for holomorphic germs.

\begin{theorem}[P\'erez-Marco {\cite[Theorem~3, p.~569]{PerezMarco}}]\label{thm:perez-marco}
Let \(f(z)=e^{2\pi i\alpha}z+O(z^2)\) be a holomorphic germ that is not
linearizable at zero, with \(\alpha\in\mathcal{PM}\). Then \(f\) has
cycles shrinking to zero with exact periods \(q_{n_j}\) and rotation
numbers \(p_{n_j}/q_{n_j}\), for a strictly increasing sequence of
indices \(n_j\) satisfying \eqref{eq:selected-brjuno}.
\end{theorem}

Our proof also shows that we can choose these cycles such that
\eqref{eq:small-multipliers} holds for their multipliers \(\mu_j\). In
particular, the multipliers tend to one.

\paragraph{Infinitely many singular values.}
Yoccoz and Herman asked whether the rotation number of a Siegel disk of a
rational map must be a Brjuno number, and what happens for nonlinear entire
functions \cite[Problem~2.83(a)]{HaymanLingham}. Yang and Zhang
\cite[p.~2]{YangZhang} trace to Brannan and Hayman
\cite[p.~16]{BrannanHayman} the conjecture that the Brjuno condition is
necessary for all transcendental entire functions. By
Theorem~\ref{thm:brjuno} it is necessary for all maps of finite type. The
finiteness of the singular set cannot simply be dropped. For every irrational \(\alpha\) there is a
transcendental entire function without critical points that has a Siegel
disk with rotation number \(\alpha\) \cite[Theorem~1.1]{GeyerGrowth}. We
do not know whether the Brjuno condition is necessary for entire functions
with a bounded set of singular values.

\subsection{Idea of the proofs}\label{sec:idea}

Suppose for simplicity that \(f\) fixes zero with multiplier
\(\lambda=e^{2\pi i\alpha}\). Write \(q=q_n\), \(Q=q_{n+1}\) and
\(b_n=(\log Q)/q\). For a disk \(r\D\) about zero let \(U_N(r)\) be the
component containing zero of the set of points that stay in \(r\D\)
through time \(N\). Write \(R_r(N)\) for its Green radius at zero.
On simply connected domains this is the conformal radius. The loss
\[
         \log\frac{R_r(q)}{R_r(2Q)}
         =\frac1{2\pi}\int_\C
         \bigl|\nabla(G_{U_q(r)}-G_{U_{2Q}(r)})\bigr|^2\dd A
\]
is the Dirichlet energy of a difference of Green functions, up to
normalization. We compare it with \(b_n\) in two different disks.

\paragraph{Sufficiency.}
Take \(r\) small enough that \(f\) is univalent on \(r\D\). We prove
\begin{equation}\label{eq:idea-local}
          \log\frac{R_r(q)}{R_r(2Q)}\le b_n+C2^{-n/16}.
\end{equation}
To see how an upper bound arises, compare two consecutive orbit domains.
If the energy of their Green difference is small, then in a Riemann map
of the larger domain \(f\) is close to a rotation. A weighted average
of iterates improves the conjugacy equation to high order at zero.
Schwarz's lemma then tells us how much to shrink the disk to control
the accumulated error for a prescribed number of steps. In particular
the coefficient of \(b_n\) in \eqref{eq:idea-local} is one. Summing
the smaller losses from \(q\) to \(Q\) gives \eqref{eq:local-radius}.

\begin{figure}[htbp]
\centering
\begin{tikzpicture}[font=\footnotesize,ink]
 \fill[accent!10] (1.1,0) rectangle (3.0,3.25);
 \fill[accent!10] (4.5,0) rectangle (6.4,3.25);
 \fill[accent!10] (8.0,0) rectangle (9.9,3.25);
 \draw[->,ink] (0,0)--(11.3,0) node[right] {\(\log N\)};
 \draw[->,ink] (0,0)--(0,3.6) node[above] {\(\log R_M(N)\)};
 \draw[ink,dashed] (0,.45)--(11.0,.45) node[right] {\(\log R_0\)};
 \draw[accent,very thick,line join=round]
   (0,3.05) .. controls (.6,3.03) and (.9,3.02) .. (1.1,3.0)
   .. controls (1.7,2.95) and (1.8,2.25) .. (3.0,2.15)
   .. controls (3.6,2.12) and (4.1,2.11) .. (4.5,2.08)
   .. controls (5.1,2.04) and (5.2,1.55) .. (6.4,1.46)
   .. controls (7.0,1.43) and (7.6,1.42) .. (8.0,1.40)
   .. controls (8.6,1.37) and (8.7,.98) .. (9.9,.90)
   .. controls (10.3,.88) and (10.7,.87) .. (11.0,.86);
 \draw[ink,densely dotted] (3.0,3.0)--(1.1,3.0) (6.4,2.08)--(4.5,2.08)
   (9.9,1.40)--(8.0,1.40);
 \draw[<->,ink,thin] (2.85,3.0)--(2.85,2.17)
   node[midway,right=1pt] {\(\ge c_f b_n-C_f q_n^{-1/20}\)};
 \draw[<->,ink,thin] (6.25,2.08)--(6.25,1.48);
 \draw[<->,ink,thin] (9.75,1.40)--(9.75,.92);
 \node[below] at (1.1,0) {\(\log q_n\)};
 \node[below] at (3.0,0) {\(\log(2q_{n+1})\)};
\end{tikzpicture}
\caption{The losses of logarithmic Green radius for every third index.
The shaded intervals have disjoint interiors since \(q_{n+3}\ge2q_{n+1}\).
Their total loss is bounded by \(\log(M/R_0)\), where \(R_0\) is the
conformal radius of a fixed linearization disk.}\label{fig:loss}
\end{figure}
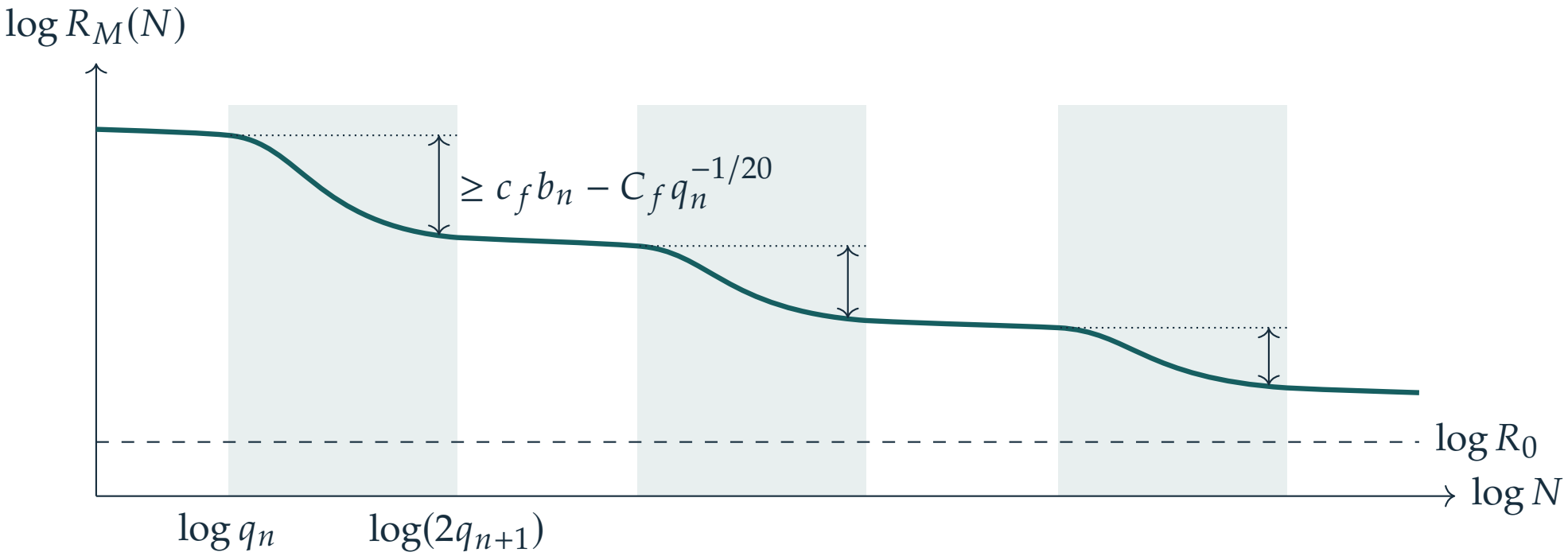

\paragraph{Necessity.}
Now suppose that zero is a Siegel point of a map in
\(\mathcal R\cup\Speiser\). We choose a coordinate and a large disk
\(M\D\) so that a point returning close to itself must have stayed in
the disk. We prove that for all large \(n\),
\begin{equation}\label{eq:idea-loss}
          \log\frac{R_M(q)}{R_M(2Q)}\ge c_f b_n-C_f q^{-1/20}.
\end{equation}
The radii stay bounded below since the domains contain a fixed
linearization disk. The intervals \([q_n,2q_{n+1}]\) have bounded
overlap, so the losses have finite sum (Figure~\ref{fig:loss}).
This forces convergence of the Brjuno sum even when each individual
term tends to zero. For example, one can arrange \(b_n\sim1/n\)
by taking the partial quotients \(a_{n+1}=\lceil e^{q_n/n}\rceil\)
for \(n\ge1\).

If the Brjuno sum diverges, it already diverges over the indices for
which \(\log q_{n+1}\ge\sqrt{q_n}\), since the complementary terms
are bounded by \(q_n^{-1/2}\) and hence summable. Thus even when
\(b_n\to0\), we can restrict attention to exceptionally close returns.
We exploit the bound \(Q\ge e^{\sqrt q}\) both to construct an
approximate conjugacy and to control the error over \(q\) iterates.

To prove \eqref{eq:idea-loss}, we use the same weighted averages as
for sufficiency, now to estimate the first \(Q\) Taylor coefficients
of the linearizing map. Its Taylor polynomial gives a domain \(D\)
of Green radius almost \(R_M(2Q)\) on which \(F=f^q\) is close to the
identity. For \(\log Q\ge\sqrt q\) the error is at most \(Q^{-1/2}\)
even on a neighborhood of \(D\).

\paragraph{Inverse branches and small cycles.}
We mark the singular values of \(F\) and a few other points.
Let \(E\) be the set of finite marks, so that \(\#E=O(q)\). At the
scale of the distance to the nearest mark we measure how far a local inverse of \(F\) is from the identity, through second order.
We call the resulting quantity the \emph{defect} \(\Def\). A cutoff \(0\le u\le\ell\) reaches
height \(\ell\) when the defect is sufficiently small compared to
\(e^{-\ell}\). We prove
\begin{equation}\label{eq:idea-energy}
              \int_{\C}|\nabla u|^2\dd A\le C_f\,q\,\ell .
\end{equation}
Where the defect is small, the Laplacian of \(-\log\Def\) in the target
coordinate \(y=F(z)\) is bounded above by a positive measure of mass
\(2\pi(\#E-1)\).
Since \(F\) is injective on this set, the same mass bound applies to
all the selected branches together.
The resulting energy estimate is independent of the number of inverse
branches, which may be infinite. We therefore expect it to have other
applications in complex dynamics.

For necessity we take \(\ell=(\log Q)/100\). Filling small disks
about the marks and cutting away a countable exceptional set turns
\(u/\ell\) into a test function equal to one on \(D\) and supported
in \(U_q(M)\), with energy \(O(q/\log Q)\).
Cauchy--Schwarz applied to the Green difference gives the reciprocal
bound \(c_f(\log Q)/q\) for the loss from \(U_q(M)\) to \(D\).
We have
\(\log R(D)\ge\log R_M(2Q)-C_f q^{-1/20}\). This gives
\eqref{eq:idea-loss}. When \(\log Q<\sqrt q\) the error term alone
covers \(c_fb_n\).

For small cycles, suppose that \(F\) has no fixed point other than zero
in a disk of radius comparable to \(q^{-2}\). Since
\(|\lambda^q-1|\le2\pi/Q\), Harnack's inequality gives
\(|F(z)-z|\le CQ^{-1/3}|z|\) on the disk of half the radius.
For \(\log Q\ge q\log q\) we can take \(\ell\) comparable to \(\log Q\) and still
have \(u=\ell\) on a disk of radius at least \(cq^{-3}\).
On the other hand \(F=f^{q-1}\circ f\) is injective on \(\{u>0\}\),
and \(f\) takes every value in some fixed disk at least twice. Thus
\(u=0\) on a set of area bounded below independently of \(q\).
Passing from \(\ell\) to zero between these sets costs energy at least
\(c\ell^2/\log q\). Together with \eqref{eq:idea-energy} this gives
\(\log Q\le Cq\log q\). For larger \(Q\) there is therefore a cycle of
exact period \(q\) close to zero.

To deal with the remaining indices, we return to the proof of
sufficiency. In the coordinate obtained by weighted averaging,
the quotient \((G^q(w)-w)/w\) agrees with \(\lambda^q-1\) through
degree \(q-1\). If there is no corresponding cycle, we can take its
logarithm. Schwarz's lemma with multiplicity \(q\) then lets us
control blocks of \(q\) iterates at a loss of radius of order
\((\log\log Q)/q\) instead of \((\log Q)/q\), up to a summable error.
At a Cremer point the total loss is infinite. Thus the indices
carrying cycles must account for a divergent subseries of the Brjuno
sum.

\subsection{Earlier work on linearizability}

Let \(f(z)=\lambda z+O(z^2)\) be a holomorphic germ with
\(\lambda=e^{2\pi i\alpha}\) and \(\alpha\) irrational. The equation \(f(H(w))=H(\lambda w)\) has a unique
formal solution with \(H(0)=0\) and \(H'(0)=1\). For \(k\ge2\), the
recurrence for the coefficient of degree \(k\) involves division by
\(\lambda^k-\lambda\), which can be arbitrarily small. When the series
converges, it gives a linearizing coordinate, and zero is a Siegel point.
Otherwise zero is a Cremer point. Here we use these terms also for germs.

Pfeiffer gave early examples of divergent linearizing series
\cite{Pfeiffer}, and Cremer gave arithmetic conditions that force
divergence even for quadratic polynomials \cite{Cremer1928,Cremer1932}.
Siegel proved that a Diophantine condition on \(\alpha\) guarantees
convergence \cite{Siegel}. Brjuno and R\"ussmann then proved that zero is a
Siegel point for every \(\alpha\in\mathcal B\) \cite{Brjuno,Russmann}.
Yoccoz obtained the quantitative estimate \eqref{eq:local-radius} by
renormalization \cite{Yoccoz}. Carletti and Marmi gave a proof of the
corresponding bound for the radius of convergence of \(H\) by majorant
series, using the normalization \eqref{eq:brjuno-condition}
\cite[Theorem~2.1 and Appendix~A]{CarlettiMarmi}.
Yoccoz proved that the Brjuno condition is sharp for quadratic polynomials, that
is, zero is a Cremer point of \(z\mapsto e^{2\pi i\alpha}z+z^2\) for every
irrational \(\alpha\notin\mathcal{B}\) \cite{Yoccoz}.
Ch\'eritat gave another proof of the same result by parabolic explosion
\cite[Theorem~1.2]{CheritatExplosion}.

For polynomials of degree \(d\ge2\), Tortrat's potential-theoretic
argument shows that a fixed point with rotation number \(\alpha\) is a
Cremer point if \(\limsup_n(\log q_{n+1})/d^{q_n}>0\)
\cite{Tortrat1987} (see also \cite[p.~612]{PerezMarco}).
For quadratics, Buff and Ch\'eritat obtained sharp estimates for the
conformal radius of the Siegel disk
\cite{BuffCheritatUpper,BuffCheritatRadius,BuffCheritat}.
Among polynomials of a given degree fixing zero with prescribed
multiplier \(\lambda\), the structurally stable ones form an open
dense set. P\'erez-Marco proved necessity on this set
\cite[p.~570, Theorem~5]{PerezMarco}.
He also observed that the method applies to structurally stable
rational maps \cite[p.~612]{PerezMarco}.
Later he proved that for \(\alpha\notin\mathcal B\) the polynomials
\(\lambda z+a_2z^2+\dots+a_dz^d\) for which zero is a Siegel point form a
pluripolar set in the space of coefficients, and he obtained similar results for rational maps and for families of entire functions
\cite[Corollaries~2--4]{PerezMarcoTotal}. He pointed out that it was open,
even for cubic polynomials, whether there are nonlinear exceptions.
For necessity in other polynomial families see
\cite{OkuyamaPolynomials,GeyerSaturated}. The proof for arbitrary degree
by Dudko, Luo and Zhang \cite{DudkoLuoZhang} combines multicritical
pseudo-Siegel bounds with a reduction of Buff, Ch\'eritat and Roesch
\cite{BuffCheritatRoesch}.

For structurally finite entire functions with critical points, Okuyama
proved necessity at a fixed point under a \(1\)-hyperbolicity hypothesis
\cite[Main Theorem~1]{ok}. He asked whether \(\alpha\in\mathcal B\) if zero
is a Siegel point of \(E_\lambda(z)=\lambda(e^z-1)\)
\cite[p.~349]{ok}. Yang and Zhang \cite[Theorems~A--C]{YangZhang}
answered this question affirmatively and proved the analogous results
for \(\lambda\sin z\) and \(\lambda\tan z\). As they note
after Theorem~C, the exponential case also follows from the
\href{https://arxiv.org/abs/2612.29380v1}{first version} of the present
paper, which treated only rational maps and structurally finite entire
functions. For earlier results on entire families see
\cite{GeyerEntire,KisakaNaba}. In particular, Kisaka and Naba used
polynomial-like mappings to obtain a Brjuno criterion for a family
of functions of the form \(Pe^Q\), with \(P,Q\) polynomials.
Using near-parabolic renormalization,
Cheraghi proved the optimality of the Brjuno condition for maps in the
Inou--Shishikura class with rotation numbers of sufficiently high type
\cite[Theorem~G]{Cheraghi}.

\subsection{Earlier work on small cycles}

A Siegel point has a neighborhood that contains no other periodic point. In
his polynomial argument, Cremer used periodic points tending to the fixed
point to show that it is a Cremer point
\cite{Cremer1938} (see also \cite[Section~IV.3]{PerezMarco}).
The question about small cycles is whether the corresponding whole orbits
can be chosen to tend to the Cremer point, or, for a Cremer cycle of higher
period, to the cycle in the Hausdorff metric. In 1989 Yoccoz proved this
for Cremer fixed points of quadratic polynomials, as reported by
P\'erez-Marco \cite[Section~3.1.c]{PerezMarcoBourbaki}. For the proof see
\cite[Theorem~IV.1.1]{PerezMarco}. Ch\'eritat gave a new
proof of this result using parabolic explosion
\cite[Theorem~1.1 and Remarque~1]{CheritatExplosion}.
Przytycki obtained a complementary bound on the number of such
cycles. In the form strengthened by Petersen
\cite[Theorems~1.5 and~1.6 and Remark~6.1]{Przytycki}, it says that
if \(\Gamma\) is a Cremer cycle of exact period \(s\) of a quadratic
polynomial, then for every \(\delta>0\) and all sufficiently large \(n\),
the union of the disks \(B(z,e^{-\delta n})\), \(z\in\Gamma\),
contains at most one entire cycle of exact period \(sn\).

Sad conjectured that every Cremer point of a germ has small cycles
\cite{Sad1980} (see \cite[p.~569]{PerezMarco}).
P\'erez-Marco showed that \eqref{eq:perez-marco-condition} is the
precise arithmetic condition under which this holds for all germs.
For every irrational
\(\alpha\notin\mathcal{PM}\), P\'erez-Marco constructed a germ with a Cremer
point that has no small cycles
\cite[Theorems~2 and~3 and Proposition~V.4.1]{PerezMarco}.
See also \cite{PerezMarcoHedgehogs,Petracovici} for related local results.

For \(\alpha\notin\mathcal B\), P\'erez-Marco obtained small cycles for
structurally stable polynomials and, with the coefficients of degree
at least three fixed, for an open dense set of quadratic coefficients
\cite[Theorems~4 and~4~bis, pp.~570 and~612]{PerezMarco}. In his Bourbaki
expos\'e \cite[Section~3.1.c]{PerezMarcoBourbaki}, he observed that
Yoccoz's argument also applies to rational maps that are structurally
stable under perturbations fixing the multiplier at the fixed point.
Without a stability hypothesis, P\'erez-Marco proved the polynomial
case for rotation numbers in the set
\[
 \mathcal C_\infty=\left\{\alpha\in\mathbb R\setminus\mathbb Q:
    \limsup_{n\to\infty}\frac{\log\log q_{n+1}}{q_n}=+\infty\right\}
\]
and singled out the case where the series in
\eqref{eq:perez-marco-condition} diverges with bounded terms
\cite[pp.~612--614, Proposition~IV.3.1]{PerezMarco}. Fu and Zhou
\cite[Theorem~1.1, p.~125]{FuZhou} proved the existence of small
cycles for rational maps under the same condition \(\alpha\in\mathcal C_\infty\).
For other results in global families see \cite{OkuyamaCremer,MilnorBook}
and, for entire examples obtained by polynomial-like straightening,
\cite{KisakaNaba,Naba}.

\subsection{Guide to the proofs}\label{sec:guide}

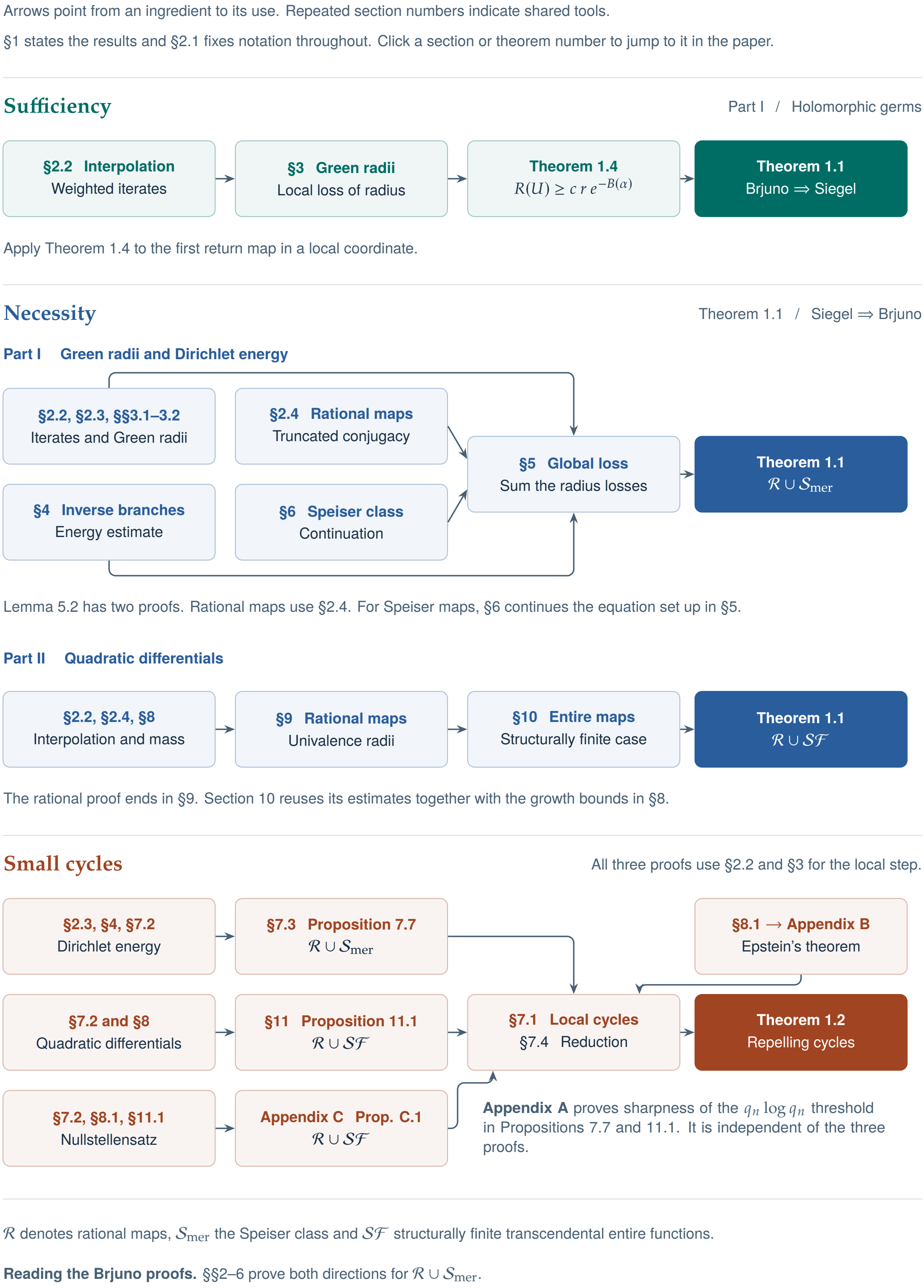
\begin{figure}[p]
\centering
\begingroup
\hypersetup{hidelinks}
\newcommand{\depref}[2]{\ref{#1}}
\IfFileExists{t1qhv.fd}{\renewcommand{\sfdefault}{qhv}}{\renewcommand{\sfdefault}{phv}}
\renewcommand{\small}{\fontsize{9}{11}\selectfont}
\linespread{1}\selectfont
\resizebox{!}{0.94\textheight}{
\definecolor{ink}{HTML}{192F46}%
\definecolor{muted}{HTML}{475F74}%
\definecolor{teal}{HTML}{006D65}%
\definecolor{blue}{HTML}{295D9B}%
\definecolor{rust}{HTML}{A04421}%
\definecolor{rulegray}{HTML}{CCD7DE}%
\newcommand{\sref}[2]{\S\depref{sec:#1}{#2}}%
\newcommand{\R}{\mathcal R}%
\newcommand{\Sp}{\mathcal S_{\mathrm{mer}}}%
\newcommand{\SF}{\mathcal{SF}}%
\newcommand{\block}[6]{%
  \node[box,fill=#4!6,draw=#4!40] (#1) at (#2,#3)
  {\textcolor{#4}{\bfseries #5}\\[1.5pt]#6};}%
\newcommand{\result}[5]{%
  \node[box,fill=#3,draw=#3,text=white] (#1) at (172,#2)
  {{\bfseries #4}\\[1.5pt]#5};}%
\newcommand{\link}[2]{\draw[flow] (#1.east)--(#2.west);}%
\newcommand{\band}[4]{%
  \draw[rulegray] (14,#1)--(196,#1);
  \node[anchor=west,font=\rmfamily\bfseries\large,text=#2] at (14,#1+6) {#3};
  \node[anchor=east,text=muted] at (196,#1+6) {#4};}%
\newcommand{\noteat}[2]{\node[anchor=west,text=muted] at (14,#1) {#2};}%
\begin{tikzpicture}
\begin{scope}[x=1mm,y=-1mm,
 every node/.style={inner sep=0pt,text=ink,font=\sffamily\small},
 box/.style={rounded corners=1.4mm,minimum width=42mm,minimum height=15mm,
 align=center,line width=.5pt},
 flow/.style={draw=muted,line width=.8pt,-{Stealth[length=2.1mm,width=1.65mm]},rounded corners=1.3mm}]
\ifdefined\standalonegraph
\node[anchor=west,font=\rmfamily\bfseries\LARGE] at (14,16) {Brjuno optimality and small cycles};
\node[anchor=east,font=\sffamily\bfseries\small,text=muted] at (196,16) {PROOF DEPENDENCIES};
\fi
\noteat{26}{Arrows point from an ingredient to its use. Repeated section numbers indicate shared tools.}
\noteat{32}{\sref{introduction}{1} states the results and \sref{conventions}{2.1} fixes notation throughout. \ifdefined\unlinkedgraph\else Click a section or theorem number to jump to it in the paper.\fi}
\band{39}{teal}{Sufficiency}{Part I \enspace / \enspace Holomorphic germs}
\block{interp}{35}{59}{teal}{\sref{interpolation}{2.2} \enspace Interpolation}{Weighted iterates}
\block{green}{81}{59}{teal}{\sref{sufficiency}{3} \enspace Green radii}{Local loss of radius}
\block{local}{127}{59}{teal}{Theorem \depref{thm:local}{1.4}}{$R(U)\ge c\,r\,e^{-B(\alpha)}$}
\result{suff}{59}{teal}{Theorem \depref{thm:brjuno}{1.1}}{Brjuno $\Rightarrow$ Siegel}
\link{interp}{green}\link{green}{local}\link{local}{suff}
\noteat{73}{Apply Theorem \depref{thm:local}{1.4} to the first return map in a local coordinate.}
\band{80}{blue}{Necessity}{Theorem \depref{thm:brjuno}{1.1} \enspace / \enspace Siegel $\Rightarrow$ Brjuno}
\node[anchor=west,font=\sffamily\bfseries\small,text=blue] at (14,94) {Part I \quad Green radii and Dirichlet energy};
\block{base}{35}{108}{blue}{\sref{interpolation}{2.2}, \sref{iterates}{2.3}, \S\S\depref{sec:green-difference}{3.1}--\depref{sec:orbit-domains}{3.2}}{Iterates and Green radii}
\block{energy}{35}{127}{blue}{\sref{energy}{4} \enspace Inverse branches}{Energy estimate}
\block{rat}{81}{108}{blue}{\sref{truncation}{2.4} \enspace Rational maps}{Truncated conjugacy}
\block{speiser}{81}{127}{blue}{\sref{green-general}{6} \enspace Speiser class}{Continuation}
\block{loss}{127}{117.5}{blue}{\sref{green}{5} \enspace Global loss}{Sum the radius losses}
\result{nec}{117.5}{blue}{Theorem \depref{thm:brjuno}{1.1}}{$\R\cup\Sp$}
\draw[flow] (base.north) -- ++(0,-3) -| (loss.north);
\draw[flow] (energy.south) -- ++(0,3) -| (loss.south);
\draw[flow] (rat.east) -- ([yshift=3mm]loss.west);
\draw[flow] (speiser.east) -- ([yshift=-3mm]loss.west);
\link{loss}{nec}
\noteat{144}{Lemma \depref{cont}{5.2} has two proofs. Rational maps use \sref{truncation}{2.4}. For Speiser maps, \sref{green-general}{6} continues the equation set up in \sref{green}{5}.}
\node[anchor=west,font=\sffamily\bfseries\small,text=blue] at (14,154) {Part II \quad Quadratic differentials};
\block{qd}{35}{168}{blue}{\sref{interpolation}{2.2}, \sref{truncation}{2.4}, \sref{tools}{8}}{Interpolation and mass}
\block{qr}{81}{168}{blue}{\sref{rational}{9} \enspace Rational maps}{Univalence radii}
\block{qe}{127}{168}{blue}{\sref{entire}{10} \enspace Entire maps}{Structurally finite case}
\result{nec2}{168}{blue}{Theorem \depref{thm:brjuno}{1.1}}{$\R\cup\SF$}
\link{qd}{qr}\link{qr}{qe}\link{qe}{nec2}
\noteat{182}{The rational proof ends in \sref{rational}{9}. Section \depref{sec:entire}{10} reuses its estimates together with the growth bounds in \sref{tools}{8}.}
\band{189}{rust}{Small cycles}{All three proofs use \sref{interpolation}{2.2} and \sref{sufficiency}{3} for the local step.}
\block{e}{35}{209}{rust}{\sref{iterates}{2.3}, \sref{energy}{4}, \sref{local}{7.2}}{Dirichlet energy}
\block{q}{35}{228}{rust}{\sref{local}{7.2} and \sref{tools}{8}}{Quadratic differentials}
\block{a}{35}{247}{rust}{\sref{local}{7.2}, \sref{pushforward}{8.1}, \sref{qd-returns}{11.1}}{Nullstellensatz}
\block{p}{81}{209}{rust}{\sref{large-quotients}{7.3} \enspace Proposition \depref{prop:area-cycles}{7.7}}{$\R\cup\Sp$}
\block{r}{81}{228}{rust}{\sref{small-cycles}{11} \enspace Proposition \depref{prop:quantitative}{11.1}}{$\R\cup\SF$}
\block{c}{81}{247}{rust}{Appendix \depref{sec:nullstellensatz}{C} \enspace Prop. \depref{prop:arithmetic-cycles}{C.1}}{$\R\cup\SF$}
\link{e}{p}\link{q}{r}\link{a}{c}
\block{red}{127}{228}{rust}{\sref{local-cycles}{7.1} \enspace Local cycles}{\sref{reduction}{7.4} \enspace Reduction}
\block{ep}{172}{209}{rust}{\sref{pushforward}{8.1} $\to$ Appendix \depref{sec:nonrepelling}{B}}{Epstein's theorem}
\result{cyc}{228}{rust}{Theorem \depref{thm:main}{1.2}}{Repelling cycles}
\draw[flow] (p.east) -| (red.north);
\draw[flow] (c.east) -- (104,247) |- (111,238) -- ([xshift=-16mm]red.south);
\draw[flow] (ep.south) -- ++(0,2) -| ([xshift=13mm]red.north);
\link{r}{red}\link{red}{cyc}
\node[anchor=west,text width=84mm,align=left,text=muted] at (109,247) {\textbf{Appendix \depref{sec:threshold}{A}} proves sharpness of the $q_n\log q_n$ threshold in Propositions \depref{prop:area-cycles}{7.7} and \depref{prop:quantitative}{11.1}. It is independent of the three proofs.};
\draw[rulegray] (14,261)--(196,261);
\noteat{268}{$\R$ denotes rational maps, $\Sp$ the Speiser class and $\SF$ structurally finite transcendental entire functions.}
\noteat{276}{\textbf{Reading the Brjuno proofs.} \S\S\depref{sec:preliminaries}{2}--\depref{sec:green-general}{6} prove both directions for $\R\cup\Sp$.}
\end{scope}
\end{tikzpicture}%
}\par
\endgroup
\caption{Dependencies among the proofs of Theorems~\ref{thm:brjuno},
\ref{thm:main} and~\ref{thm:local}.}\label{fig:dependencies}
\end{figure}

Figure~\ref{fig:dependencies} shows which sections are needed for each proof.

\paragraph{Green radii and Dirichlet energy.}
Sections~\ref{sec:preliminaries}--\ref{sec:green-general} contain a
complete proof of Theorem~\ref{thm:brjuno}, and
Section~\ref{sec:area-cycles} is devoted to small cycles.
For Theorem~\ref{thm:local} one can go directly from
Section~\ref{sec:interpolation} to Section~\ref{sec:sufficiency}, and from
there to Section~\ref{sec:local-cycles} for Theorem~\ref{thm:perez-marco}.
Section~\ref{sec:energy} proves the energy estimate for inverse branches
(Proposition~\ref{energy}). We use it in Section~\ref{sec:green} to prove
the necessity of the Brjuno condition for rational maps.
Section~\ref{sec:green-general} extends the proof to the Speiser class
by continuing an approximate conjugacy equation. In
Section~\ref{sec:large-quotients} we apply the same energy estimate to
small cycles.

The finiteness of the singular set enters three times. It gives the bound
\(O(q)\) for the number of marked values of \(f^q\) in
Section~\ref{sec:energy}, and it lets us lift paths through \(f\)
while avoiding a fixed finite set in Section~\ref{sec:chains}.
Finally, in Appendix~\ref{sec:nonrepelling} we show that a map in
\(\Speiser\) has at most as many nonrepelling cycles as finite singular
values. This ensures that all but finitely many of the
small cycles constructed in the proof of Theorem~\ref{thm:main} are
repelling.

\paragraph{Reduction for small cycles.}
Proposition~\ref{prop:reduction} reduces
Theorem~\ref{thm:main} to finding a cycle of period \(q_n\) close to zero
whenever \(\log q_{n+1}\) is large compared to a power of \(q_n\).
The idea of combining a criterion for large partial quotients with
P\'erez-Marco's theorem also occurs in Ch\'eritat's treatment of
quadratic polynomials \cite[Remarque~1]{CheritatExplosion}.
Corollary~\ref{cor:pm} only needs convergence of the
P\'erez-Marco sum over the indices for which a suitable cycle is
missing. The estimate at the first zero of the return quotient in
Lemma~\ref{lem:first-zero} allows us to include a bound on the
multiplier in this test. This gives a single reduction for all
irrational rotation numbers.

\paragraph{A short route to a necessary condition.}
Sections~\ref{sec:preliminaries}, \ref{sec:energy}, \ref{sec:local} and
\ref{sec:large-quotients} already show that every Siegel cycle of a map
in \(\mathcal R\cup\Speiser\) has rotation number in \(\mathcal{PM}\).
Indeed, the first return map \(f\) is conjugate to an irrational
rotation near zero, so it has no small cycles there.
Proposition~\ref{prop:area-cycles} therefore gives
\(\log q_{n+1}\le C_f q_n\log q_n\) for all sufficiently large \(n\).
Hence \(\log\log q_{n+1}=O(\log q_n)\), and the series in
\eqref{eq:perez-marco-condition} converges since the denominators
grow at least as fast as the Fibonacci numbers.
Sections~\ref{sec:green} and~\ref{sec:green-general} rule out the
remaining non-Brjuno rotation numbers in \(\mathcal{PM}\setminus\mathcal B\).

\paragraph{Alternative proofs for a smaller class.}
Let \(\mathcal{SF}\) be the class of \emph{structurally finite} transcendental
entire functions, that is, those with finitely many critical points and
finitely many asymptotic tracts. Equivalently, \(f'=Pe^Q\) with polynomials
\(P\ne0\) and \(Q\), where \(Q\) is not constant
\cite{TaniguchiRepresentation}, \cite[Theorem~1.1]{ok}. The inclusion
\(\mathcal{SF}\subset\Speiser\) is strict. For example, \(\lambda\sin z\)
has infinitely many critical points but only three singular values
\(\pm\lambda,\infty\), while \(\lambda\tan z\) has poles and only two
singular values \(\pm i\lambda\).

Part~\ref{part:area} already proves both main theorems for the larger
class \(\mathcal R\cup\Speiser\). We include the alternative proofs
for \(\mathcal R\cup\mathcal{SF}\) in Part~\ref{part:qd} and
Appendix~\ref{sec:nullstellensatz} because their methods may be of
independent interest.

The proofs in Part~\ref{part:qd} compare the masses of a quadratic
differential and its pushforward. They use the preliminaries in
Section~\ref{sec:preliminaries} and the estimates in Section~\ref{sec:tools}.
All three proofs of Theorem~\ref{thm:main} use the local estimates in
Section~\ref{sec:local} and the reduction in Section~\ref{sec:reduction},
including its local input from Section~\ref{sec:local-cycles}.
For Theorem~\ref{thm:brjuno} we estimate the
univalence radii of Taylor polynomials of the linearizing map, first for
rational maps (Section~\ref{sec:rational}) and then for structurally finite
maps (Section~\ref{sec:entire}). Section~\ref{sec:small-cycles} gives
the second proof of Theorem~\ref{thm:main}.
Appendix~\ref{sec:nullstellensatz} gives a third proof of the same
theorem using the arithmetic Nullstellensatz to bound a Taylor
coefficient from below at a nearby root of unity.

\paragraph{Appendices~\ref{sec:threshold} and~\ref{sec:nonrepelling}.}
Appendix~\ref{sec:threshold} shows that the arithmetic hypothesis in our
quantitative criteria for small cycles is sharp.
Appendix~\ref{sec:nonrepelling} gives a direct proof of a consequence of
Epstein's Fatou--Shishikura inequality for maps in \(\Speiser\)
\cite{EpsteinTowers,EpsteinFiniteType}.

\paragraph{Formal verification.}
All results in this paper have been formally verified in Lean~4. The
verification uses no axioms beyond the standard ones of Lean. In
particular, every result from the literature on which the formal proofs
rely is itself proved in Lean, either in the library Mathlib or in our
code. The only numbered item without a formal counterpart is
Remark~\ref{rem:yoccoz-comparison}, which compares one of our estimates
with a known result. The code is publicly
available~\cite{GeyerLean}.

\section{Preliminaries}\label{sec:preliminaries}
\markright{Preliminaries}

Lemma~\ref{lem:interpolation} provides the weights for the averages of
iterates in both parts of the paper.

\subsection{Conventions}\label{sec:conventions}

We write \(f^n\) for the \(n\)-th iterate of a map \(f\), with \(f^0\) the
identity, and \(f^{-n}(E)\) for the preimage of a set \(E\) under \(f^n\).
Positive constants denoted by \(c\) and \(C\) may change from one estimate
to the next.

\paragraph{Continued fractions.}
Throughout, \(\alpha\) is irrational, \(\lambda=e^{2\pi i\alpha}\), and
\(p_n/q_n\) are the convergents of \(\alpha\). When the index \(n\) is
clear, we write \(q=q_n\) and \(Q=q_{n+1}\).
Let \(\|x\|\) be the distance
of \(x\in\mathbb R\) from the nearest integer and put
\(\epsilon_n=q_n\alpha-p_n\). For \(n\ge1\) we use
\begin{equation}\label{eq:best-approximation}
 \|j\alpha\|>\max\{1/(2q_n),|\epsilon_n|\}\quad(1\le j<q_n),\qquad
 \frac1{2q_{n+1}}<|\epsilon_n|=\|q_n\alpha\|<\frac1{q_{n+1}} .
\end{equation}
Indeed, for \(\xi=[a_{n+1};a_{n+2},\ldots]\) we have
\(\epsilon_{n-1}=-\xi\epsilon_n\) and
\(|\epsilon_n|=1/(q_n\xi+q_{n-1})\), giving the second estimate.
By the determinant identity \(p_nq_{n-1}-p_{n-1}q_n=(-1)^{n-1}\),
the vectors \((q_{n-1},p_{n-1})\) and \((q_n,p_n)\) form a basis of
\(\mathbb Z^2\). Thus for \(0<j<q_n\) and \(b\in\mathbb Z\) we can write
\((j,b)=u(q_{n-1},p_{n-1})+v(q_n,p_n)\) with \(u,v\in\mathbb Z\).
Since \(0<uq_{n-1}+vq_n<q_n\), we have \(u\ne0\) and \(uv\le0\).
Hence \(|j\alpha-b|\ge|\epsilon_{n-1}|=\xi|\epsilon_n|\),
which gives the first estimate.
In particular \(|\lambda^{q_n}-1|\le2\pi/q_{n+1}\). The denominators grow at
least as fast as the Fibonacci numbers, so
\(\sum_nq_n^{-a}<\infty\) for every \(a>0\).

\paragraph{Formal linearization.}
For a holomorphic germ \(g(z)=\lambda z+O(z^2)\), we call the unique
formal power series \(H(w)=w+O(w^2)\) satisfying
\[
 g(H(w))=H(\lambda w)
\]
the \emph{normalized formal linearizing map} of \(g\).

\paragraph{First return map.}
In the global arguments \(\varphi\) denotes a map in \(\mathcal R\cup\Speiser\). Let
\(\Gamma\) be an irrationally indifferent cycle of \(\varphi\) of exact
period \(s\) and with rotation number \(\alpha\). Its \emph{first return
map} \(f\) is the iterate \(\varphi^s\), written in a M\"obius coordinate in
which a point of \(\Gamma\) is zero. Thus \(f(0)=0\) and
\(f'(0)=\lambda\). We do not restrict \(f\) to a neighborhood of zero.

\subsection{Interpolation at powers of the multiplier}\label{sec:interpolation}

For a root of unity of order \(m\), averaging over its powers separates
the first \(m\) frequencies. When \(m\) is a convergent denominator of
\(\alpha\), a weighted average over \(2m-1\) successive powers of
\(\lambda\) does the same.

\begin{lemma}[Finite interpolation]\label{lem:interpolation}
Let \(m\) be a convergent denominator of \(\alpha\). For \(1\le k\le m\)
there are coefficients \(a_{kj}\in\C\) for \(0\le j\le 2m-2\) such that
\[
 \sum_{j=0}^{2m-2}|a_{kj}|=1,\qquad
 \sum_{j=0}^{2m-2}a_{kj}\lambda^{jb}=
 \begin{cases}1& b=k,\\0& b\ne k,\end{cases}
 \qquad 1\le b\le m .
\]
\end{lemma}

\begin{proof}
We claim that all coefficients of the polynomial
\[
       P(X)=\prod_{b=1}^{m-1}(1-\lambda^b X)(1-\lambda^{-b}X)
\]
are positive. Write \(D(X)=(1-X)P(X)=\sum_j c_jX^j\). Shifting the
indices in the product gives
\[
 (1-\lambda^{1-m}X)D(\lambda X)=(1-\lambda^m X)D(X).
\]
Comparing coefficients, we obtain for \(1\le j<m\)
\[
 c_j=\frac{\lambda^{j-m}-\lambda^m}{\lambda^j-1}\,c_{j-1}
     =\frac{\sin\bigl(\pi(j\alpha-2\epsilon)\bigr)}
            {\sin(\pi j\alpha)}\,c_{j-1},
 \qquad \epsilon=m\alpha-p ,
\]
where \(p/m\) is the convergent. The interval with endpoints \(j\alpha\)
and \(j\alpha-2\epsilon\) has midpoint \((j-m)\alpha+p\). The distance
from this midpoint to the nearest integer exceeds \(|\epsilon|\) by
\eqref{eq:best-approximation}. Thus the sines have the same sign, and
\(c_0=1\) gives \(c_j>0\) for \(0\le j<m\). The first \(m\) coefficients
of \(P\) are the corresponding partial sums. Since
\(X^{2m-2}P(1/X)=P(X)\), this proves the claim.

Now put
\[
       \sum_{j=0}^{2m-2} a_{kj}X^j=\frac{P(\lambda^{-k}X)}{P(1)} .
\]
Positivity gives the norm equality, and evaluation at \(X=\lambda^b\)
gives the required values.
\end{proof}

\paragraph{Action on Taylor series.}
Let \(g(z)=\lambda z+O(z^2)\) be a holomorphic germ and \(H\) its
normalized formal linearizing map.
For every holomorphic germ \(\psi\) vanishing at zero,
\(\psi(g^j(H(w)))=(\psi\circ H)(\lambda^jw)\), so
Lemma~\ref{lem:interpolation} gives
\begin{equation}\label{eq:projection}
 \sum_{j=0}^{2m-2}a_{kj}\,\psi\bigl(g^j(H(w))\bigr)
   =\bigl([w^k](\psi\circ H)\bigr)w^k+O(w^{m+1}) .
\end{equation}
Here \([w^k]\) denotes the operator which extracts the coefficient of \(w^k\).

For \(\psi=\id\) and \(k=1\), the holomorphic germ
\(h=\sum_{j=0}^{2m-2}a_{1j}g^j\) satisfies \(h(H(w))=w+O(w^{m+1})\).
Substitution of \(\lambda w\) and formal inversion of \(H\) give
\begin{equation}\label{eq:projected-conjugacy}
       h'(0)=1,\qquad h(g(z))-\lambda h(z)=O(z^{m+1}) .
\end{equation}
This construction does not require \(H\) to converge. When \(H\) does
converge, we will use \eqref{eq:projection} for all \(k\le m\) to bound the
coefficients of \(H\) and of other functions \(\psi\circ H\).

\paragraph{Comparison with related methods.}
For \(k=1\) and \(\psi=\id\), our construction is a finite analogue of
the classical averaging argument for linearizability at a stable fixed
point. There one takes a subsequential limit of the averages
\(N^{-1}\sum_{j=0}^{N-1}\lambda^{-j}g^j\)
\cite[Proposition~4.3]{AbateLocal}. Saiki and Yorke \cite{SaikiYorke}
use weighted averages along an orbit in a Siegel disk to approximate the
Fourier coefficients of the conjugacy. Tong and Li
\cite[Theorem~1.4]{TongLi} establish stretched-exponential convergence
estimates for such weighted Fourier approximations under analyticity
and Diophantine assumptions. Here the choice of weights makes the
projection exact through degree \(m\), even for a formal conjugacy.

The exact cancellation in \eqref{eq:projection} can also be viewed as a
positive trigonometric quadrature formula (see \cite{Peherstorfer}).
Indeed, write \(P(X)/P(1)=\sum_{j=0}^{2m-2}p_jX^j\). Since \(P\) vanishes
at \(\lambda^{\pm b}\) for \(1\le b<m\), we have
\[
 \sum_{j=0}^{2m-2}p_j T(\lambda^j)
   =\frac{1}{2\pi}\int_0^{2\pi}T(e^{it})\,dt
\]
for every trigonometric polynomial \(T\) of degree at most \(m-1\).
Taking \(T(z)=z^{-k}\sum_{b=1}^m u_bz^b\) recovers \(u_k\) with weights
\(a_{kj}=p_j\lambda^{-jk}\). Since \(\sum_j|a_{kj}|=1\), the modulus of
each coefficient is bounded by the maximum modulus of the polynomial
at the interpolation nodes.

\subsection{Iterates of maps of finite type}\label{sec:iterates}

\begin{lemma}\label{lem:iterates}
Let \(\varphi\in\mathcal R\cup\Speiser\), let \(S\) be its set of singular
values in \(\sph\), and let \(k\ge1\). Then the following statements hold.
\begin{properties}
  \item\label{it:singular} The singular values of \(\varphi^k\) lie in
  \(\bigcup_{0\le j<k}\varphi^j(S)\), where we follow each orbit as long as
  it is defined. In particular there are at most \(k\cdot\#S\) of them.
  \item\label{it:domain} The domain of \(\varphi^k\) is
  \(\sph\setminus P_k\), where \(P_k\) is closed and countable. If
  \(\varphi\) is rational, then \(P_k=\varnothing\).
  \item\label{it:nolimit} As \(z\) tends to a point of \(P_k\),
  \(\varphi^k(z)\) has no limit in \(\sph\).
  \item\label{it:two} Let \(f\) be the first return map of an irrationally
  indifferent cycle of \(\varphi\). There are values arbitrarily close to
  zero with two distinct finite preimages under \(f\) near which \(f\) is
  injective.
\end{properties}
\end{lemma}

\begin{proof}
Since \(S\) is the set of singular values of the inverse function
\(\varphi^{-1}\), the map \(\varphi\) is a covering over
\(\sph\setminus S\). Applying this property inductively gives
\ref{it:singular}.

For rational maps \(P_k=\varnothing\), so \ref{it:domain} is immediate
and \ref{it:nolimit} holds vacuously. Statement \ref{it:two} is standard
for rational maps of degree at least two.

Now suppose that \(\varphi\) is transcendental. Then \(P_1=\{\infty\}\).
Assume inductively that \(P_k\) is closed and countable and that \(\varphi^k\) is not constant.
The complement of \(P_k\) is connected, so the poles of \(\varphi^k\) are
isolated there. Hence the union \(P_{k+1}\) of \(P_k\) and these poles is
closed and countable, and \(\varphi^{k+1}\) is not constant. This proves
\ref{it:domain} by induction.

To prove \ref{it:nolimit} let \(z_0\in P_k\), and let \(j<k\) be the first
time with \(\varphi^j(z_0)=\infty\). The map \(\varphi^j\) is meromorphic
and not constant near \(z_0\). So the image of every neighborhood of
\(z_0\) contains a neighborhood of infinity. By Picard's theorem
\(\varphi^{j+1}\) takes every value in \(\sph\), with at most two
exceptions, in every neighborhood of \(z_0\). Choose two of these values at
which \(\varphi^{k-j-1}\) is defined and has different values. Then
\(\varphi^k\) takes both of the resulting values arbitrarily close to
\(z_0\).

To prove \ref{it:two}, let \(x_0\in\Gamma\) correspond to zero and put
\(x_1=\varphi(x_0)\). The map
\(\varphi^{s-1}\) is injective near \(x_1\) and takes \(x_1\) to \(x_0\).
Choose \(y'\) close to \(x_1\) that is neither a singular value of
\(\varphi\) nor one of the at most two exceptional values in Picard's
theorem. Then \(y'\) has infinitely many preimages under \(\varphi\), and
\(\varphi\) is injective near each of them. All of these points are
preimages of \(\varphi^{s-1}(y')\) under \(\varphi^s\), and at most one of
them is infinite in the coordinate of \(f\).
\end{proof}

\subsection{Truncating the conjugacy for a rational map}\label{sec:truncation}

Write \(H_k\) for the Taylor polynomial of \(H\) through degree \(k\).
For a rational map we can estimate the error in the conjugacy equation
directly by clearing denominators.

\begin{lemma}[Approximate conjugacy for rational maps]\label{lem:approximate-conjugacy}
Let \(f=A/B\) be a rational map of degree \(d\) with \(f(0)=0\) and
\(f'(0)=\lambda\), where \(A\) and \(B\) are coprime polynomials. Let \(H\)
be its normalized formal linearizing map. There are constants
\(C,\varepsilon_1>0\) depending only on \(A\) and \(B\) with the following
property. Suppose that \(T(w)=H_k(\rho w)\), \(\rho>0\), and \(|T|\le M\)
on \(r\D\), where \(M\ge1\). If \(0<\vartheta<1\) and
\((1+M)^{d+1}e^{-k\vartheta}\le\varepsilon_1\), then for
\(|w|\le(1-\vartheta)r\)
\begin{equation}\label{approx}
 |f(T(w))-T(\lambda w)|\le C(1+M)^{d+2}e^{-k\vartheta},\qquad
 |B(T(w))|\ge\frac1{C(1+M)} .
\end{equation}
\end{lemma}

\begin{proof}
By the formal conjugacy equation the polynomial
\(P(w)=A(T(w))-B(T(w))T(\lambda w)\) vanishes to order at least \(k+1\)
at zero. On \(|w|=r\) we have \(|P|\le C(1+M)^{d+1}\). Applying the
maximum principle to \(P(w)/w^{k+1}\) gives
\[
 |P(w)|\le C(1+M)^{d+1}(1-\vartheta)^{k+1}
          \le C(1+M)^{d+1}e^{-k\vartheta}
          \qquad(|w|\le(1-\vartheta)r).
\]
Since \(A\) and \(B\) are coprime,
\(\delta_0=\inf_{z\in\C}(|A(z)|+|B(z)|)>0\). Thus
\[
       \delta_0\le (1+M)|B(T(w))|+|P(w)|.
\]
For \(\varepsilon_1\) sufficiently small we have \(|P(w)|\le\delta_0/2\),
which gives the lower bound for \(|B(T(w))|\). Division of \(P(w)\) by
\(B(T(w))\) gives the first estimate.
\end{proof}

\clearpage
\paperpart{Green radii and Dirichlet energy}\label{part:area}

How much does a neighborhood of zero shrink if we require its orbits to
stay in a disk for a longer time? We measure the change by a Dirichlet
integral. For a germ univalent on the disk we bound this integral from
above. For a linearizable first return map in the classes of
Theorem~\ref{thm:brjuno} we use a larger disk and bound it from below.
Both arguments use the same linear combinations of iterates from
Section~\ref{sec:interpolation}.

\section{Green radii and sufficiency of the Brjuno condition}\label{sec:sufficiency}

\subsection{The energy of a Green difference}\label{sec:green-difference}

Let \(V\) be a bounded plane domain containing zero. We use the positive
Green function \(G_V\) with pole at zero, extended by zero outside \(V\).
The \emph{Green radius} \(R(V)\) at zero, also called the inner radius,
is the exponential of Robin's constant for \(V\) at zero, explicitly defined by
\[
             R(V):=\exp\left(\lim_{z\to0}\bigl(G_V(z)+\log|z|\bigr)\right).
\]
Under exhaustion by smoothly bounded relatively compact subdomains
containing zero, the Green functions increase to \(G_V\) and the radii
increase to \(R(V)\). For the relation to the reduced modulus see
\cite{DubininSymmetrization}.

On a simply connected domain the Green radius is the conformal radius.
On a multiply connected domain it is strictly larger than \(|\pi'(0)|\)
for a universal covering \(\pi\colon(\D,0)\to(V,0)\)
\cite[Theorem~2]{MindaCapacity}. The latter radius is the one used in
\cite[Definition~1]{BuffCheritatUpper}.

The next lemma expresses the change in the logarithm of the Green radius
as the Dirichlet energy of the difference of two Green functions.
For smoothly bounded domains with \(W\Subset V\), this identity follows
from Prilepkina's composition formula for reduced moduli
\cite[proof of Theorem~1, (14)]{Prilepkina} with one subdomain and one
interior pole. We include a proof for arbitrary bounded plane domains.

\begin{lemma}[Green differences]\label{cond}
Let \(0\in W\subset V\) be bounded plane domains. Then
\(G_V-G_W\in W^{1,2}_0(V)\) and
\begin{equation}\label{eq:green-energy}
 \mathcal E(V,W):=\frac1{2\pi}\int_V|\nabla(G_V-G_W)|^2\dd A
                  =\log\frac{R(V)}{R(W)} .
\end{equation}
For every real-valued function \(w\in W^{1,2}(V)\) with compact support in \(V\) and \(w\equiv 1\) a.e.\ on \(W\), we have
\begin{equation}\label{eq:green-dual}
             \mathcal E(V,W)\ge\frac{2\pi}{\int_V|\nabla w|^2\dd A}.
\end{equation}
\end{lemma}

\begin{proof}
First suppose that both domains are smooth and \(W\Subset V\).
The poles cancel in \(P=G_V-G_W\). By Green's formula
\(-\Delta P=2\pi\omega_W^0\) in \(V\), where \(\omega_W^0\) is harmonic
measure at zero on \(\partial W\). Since \(P\) vanishes on \(\partial V\)
and is harmonic on \(W\), integration by parts gives
\[
 \int_V|\nabla P|^2\dd A=2\pi\int_{\partial W}P\dd\omega_W^0
      =2\pi P(0)=2\pi\log\frac{R(V)}{R(W)} .
\]
By Cauchy--Schwarz, \eqref{eq:green-dual} follows from the identity
\(\int_V\nabla w\cdot\nabla P\dd A=2\pi\).
For \(w\in C_c^\infty(V)\) equal to one in a neighborhood of
\(\overline W\), this identity follows by testing
\(-\Delta P=2\pi\omega_W^0\) against \(w\),
since \(\omega_W^0\) is a probability measure on \(\partial W\).

In the general case take smooth exhaustions \(V_j,W_j\) with
\(W_j\Subset V_j\). By the smooth identity applied to two members of
either exhaustion, the gradient of their Green difference tends to zero
in \(L^2\) as both indices tend to infinity. Thus \(G_{V_j}-G_{W_j}\)
is Cauchy in \(W^{1,2}_0(V)\) by Poincar\'e's inequality. Since
\(G_{V_j}-G_{W_j}\) converges pointwise to \(G_V-G_W\) on
\(V\setminus\{0\}\), its Sobolev limit is \(G_V-G_W\), proving
\eqref{eq:green-energy}.
For large \(j\) the support of \(w\) lies in \(V_j\). Mollifications of
\(w\) on a sufficiently small scale have support in \(V_j\) and are
identically one in a neighborhood of \(\overline{W_j}\). Passing to the limit first in the
mollification and then in \(j\) gives
\(\int_V\nabla w\cdot\nabla P\dd A=2\pi\).
\end{proof}

For \(W=a\D\) and \(V=b\D\), \(0<a<b\), the difference \(G_V-G_W\) is the constant
\(\log(b/a)\) on \(W\) and equals \(\log(b/|z|)\) on \(V\setminus W\).
Dividing by \(\log(b/a)\) gives a function of energy \(2\pi/\log(b/a)\).
We will use these logarithmic cutoffs several times.

\subsection{Domains of bounded orbits}\label{sec:orbit-domains}

Let \(f\) be a holomorphic map defined on a neighborhood of zero with
\(f(0)=0\) and \(f'(0)=\lambda\). For \(r>0\) and \(N\ge0\) put
\[
 \U_N(r)=\{z:f^j(z)\text{ is defined and }|f^j(z)|<r,\ 0\le j\le N\}.
\]
Let \(U_N(r)\) be its component containing zero and let
\(R_r(N)=R(U_N(r))\) be its Green radius. These radii decrease with \(N\).

For the rest of this section we fix \(r>0\) and assume that \(f\) is
defined and univalent on \(r\D\). Write \(q=q_n\) and \(Q=q_{n+1}\).
Since a dilation scales all Green radii by the same factor, we may
assume \(r=1\). We write \(U_N=U_N(1)\) and
\(R_N=R_1(N)\). The map \(f\) carries \(U_N\) conformally onto the
component of \(f(\D)\cap U_{N-1}\) containing zero. Each component of an
intersection of two simply connected plane domains is simply connected. Induction from \(U_0=\D\) gives
simple connectivity of all \(U_N\), so that \(R_N\) is actually the conformal radius of \(U_N\). Let \(\phi_N\colon\D\to U_N\)
be the Riemann map fixing zero with \(\phi_N'(0)=R_N\).

\paragraph{The limiting domain.}
If \(f\) is linearizable, a small invariant linearization disk lies in
all \(U_N\), so \(\inf_N R_N>0\). Conversely, if \(\inf_N R_N>0\),
Koebe's quarter theorem gives a common disk about zero in all \(U_N\).
By the Carath\'eodory kernel theorem the component \(U\) at zero of
the interior of \(\bigcap_N U_N\) is simply connected with conformal
radius \(\lim R_N\). Since \(f\) is open and \(f(U_N)\subset U_{N-1}\),
we have \(f(U)\subset U\). Let \(\phi\colon\D\to U\) be a Riemann map
fixing zero. Then \(\phi^{-1}\circ f\circ\phi\) fixes zero and has
derivative \(\lambda\) there. Since \(|\lambda|=1\), Schwarz's lemma
gives \(f(\phi(w))=\phi(\lambda w)\) for \(w\in\D\).

Our goal is to bound the loss of radius between consecutive convergent
denominators. We first construct a coordinate in which one iterate is
close to a rotation.

\subsection{A coordinate in which one step is close to a rotation}\label{sec:near-rotation}

We first bound the loss when we double the number of iterates.
For every integer \(l\ge1\) we have
\begin{equation}\label{eq:doubling}
                            R_{2l}\ge R_l/10 .
\end{equation}
Indeed \(f^l\circ\phi_l\) is univalent with derivative of modulus \(R_l\)
at zero. Koebe's growth and quarter theorems give
\[
          f^l\left(\phi_l\left(\tfrac1{10}\D\right)\right)
                   \subset (R_l/4)\D\subset U_l .
\]
Hence \(\phi_l \left(\tfrac1{10}\D\right)\subset U_{2l}\), as claimed.

Fix \(N\ge2\) and put \(l=\lceil N/2\rceil\). By \eqref{eq:doubling}
and monotonicity, \(R_l\le10R_{2l}\le10R_N\).
Summing \eqref{eq:green-energy} over the last \(N-l\ge N/3\) steps,
we find an integer \(k\) with \(l<k\le N\) such that
\[
 d_k:=\mathcal E(U_{k-1},U_k)=\mathcal E(U_{k-1},f(U_k))
      =\log\frac{R_{k-1}}{R_k}\le C/N,
\]
where \(C\) is a universal constant. We have \(R(f(U_k))=R_k\) by univalence
and \(|f'(0)|=1\).

There are two natural embeddings of \(U_k\) into \(U_{k-1}\), namely
the inclusion \(\iota\) and \(f\). We compare them in Riemann coordinates,
removing the rotation from the latter. Set \(\psi=\phi_{k-1}\) and
\[
 A=\psi^{-1}\circ\phi_k,\qquad
 B=\lambda^{-1}\psi^{-1}\circ f\circ\phi_k,
\]
so that the following diagram commutes.
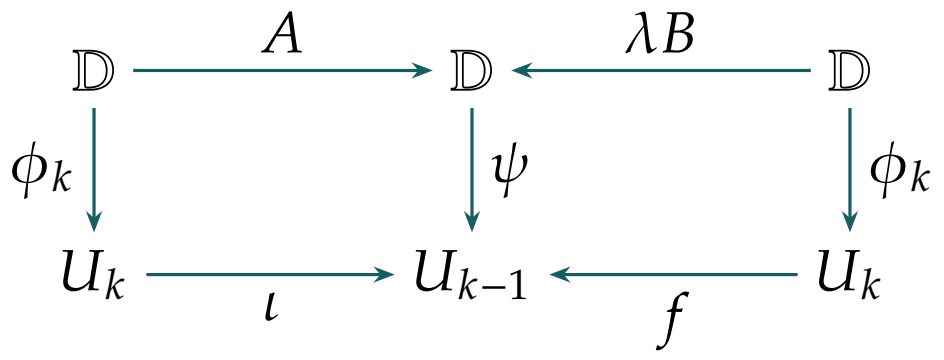
\[
\begin{tikzpicture}[>={Stealth[length=4pt]},inner sep=3pt,
                    map/.style={->,draw=accent,semithick}]
  \node (L) at (-2.5,0) {\(\D\)};
  \node (M) at (0,0) {\(\D\)};
  \node (R) at (2.5,0) {\(\D\)};
  \node (l) at (-2.5,-1.35) {\(U_k\)};
  \node (m) at (0,-1.35) {\(U_{k-1}\)};
  \node (r) at (2.5,-1.35) {\(U_k\)};
  \draw[map] (L) -- node[above] {\(A\)} (M);
  \draw[map] (R) -- node[above] {\(\lambda B\)} (M);
  \draw[map] (L) -- node[left] {\(\phi_k\)} (l);
  \draw[map] (M) -- node[right] {\(\psi\)} (m);
  \draw[map] (R) -- node[right] {\(\phi_k\)} (r);
  \draw[map] (l) -- node[below] {\(\iota\)} (m);
  \draw[map] (r) -- node[below] {\(f\)} (m);
\end{tikzpicture}
\]
Both \(A\) and \(B\) are univalent self-maps of \(\D\) fixing zero with derivative
\(e^{-d_k}\). For \(X\in\{A,B\}\) let \(p(z)=-\log(X(z)/z)\), with \(p(0)=d_k\).
Writing \(\Phi=\phi_k\) for
\(X=A\) and \(\Phi=f\circ\phi_k\) for \(X=B\), we have
\[
          \Re p=(G_{U_{k-1}}-G_{\Phi(\D)})\circ\Phi \ge 0 .
\]
Thus Carath\'eodory's inequality (see \cite[p.~82, (12)]{PommerenkeBoundary})
gives \(|p(z)|\le d_k(1+|z|)/(1-|z|)\).
Integrating \(e^{-tp(z)}p(z)\) for \(0\le t\le1\), we obtain
for \(0<\delta\le1/100\)
\[
        |X(z)-z|\le |p(z)|\le 2d_k/\delta\qquad (|z|\le1-\delta).
\]
In particular, the error is linear in the energy \(d_k\).
If \(N\delta^2>2C\), then for \(|z|=1-\delta\) and
\(|w|<1-2\delta\) we have \(|A(z)-z|<\delta<|z-w|\).
Hence Rouch\'e's theorem applied to \(A(z)-w\) and \(z-w\) gives
\(A((1-\delta)\D)\supset(1-2\delta)\D\). Thus
\(g=\psi^{-1}\circ f\circ\psi=\lambda B\circ A^{-1}\) satisfies
\begin{equation}\label{eq:near-rotation}
 |g(z)-\lambda z|\le\frac{C_0}{N\delta}\qquad\text{for } |z|<1-2\delta.
\end{equation}

Averaging the iterates of \(g\) with the weights from
Section~\ref{sec:interpolation} improves this estimate to high order at
zero. We state the result for any univalent map \(\psi\) with this
property, since in Section~\ref{sec:local-cycles} we will also apply it
when \(\psi\) is linear.

\begin{lemma}[Averaged coordinate]\label{lem:average}
There is a universal constant \(K>0\) with the following property.
Let \(m\) be a convergent denominator, \(0<\delta\le1/100\),
\(N\ge Km/\delta^2\) and \(\rho=1-6\delta\). Let \(\psi\colon\D\to\D\) be
univalent with \(\psi(0)=0\), and suppose that
\(g=\psi^{-1}\circ f\circ\psi\) is defined on \((1-2\delta)\D\) and
satisfies \eqref{eq:near-rotation}. Then there are a simply connected
domain \(V\supset\rho\D\), a univalent map \(\Phi\colon V\to\psi(\D)\) and
a holomorphic map \(G\colon\rho\D\to V\), both fixing zero, with
\(\Phi'(0)=\psi'(0)\) and \(f\circ\Phi=\Phi\circ G\) on \(\rho\D\), such that
\begin{equation}\label{eq:averaged}
         |G(w)-\lambda w|\le\frac{C_0}{N\delta}
                            \left(\frac{|w|}{\rho}\right)^{m+1}
                            \qquad(|w|<\rho).
\end{equation}
\end{lemma}

\begin{proof}
For \(j\le2m+1\) the iterates \(g^j\) are defined on \((1-3\delta)\D\)
and satisfy
\[
            |g^j(z)-\lambda^jz|\le jC_0/(N\delta)\le\delta/100
\]
by induction, provided \(K\) is large. With the coefficients from
Lemma~\ref{lem:interpolation} put
\[
                    h=\sum_{j=0}^{2m-2}a_{1j}g^j .
\]
Since \(\sum a_{1j}\lambda^j=1\) and \(\sum|a_{1j}|=1\), we have
\(|h(z)-z|\le\delta/100\) on \((1-3\delta)\D\).
Cauchy's estimate gives \(|h'-1|\le1/100\) on \((1-4\delta)\D\),
so \(h\) is univalent there. Put \(V=h((1-4\delta)\D)\) and
\(\Phi=\psi\circ h^{-1}\). By Rouch\'e's theorem the image under \(h\) of
\((1-5\delta)\D\) contains \(\rho\D\).
Since \(g((1-5\delta)\D)\subset(1-4\delta)\D\), the conjugate
\(G=h\circ g\circ h^{-1}\) maps \(\rho\D\) into \(V\), and
\(f\circ\Phi=\Phi\circ G\) there.

By \eqref{eq:projected-conjugacy}, \(h'(0)=1\) and
\(G(w)-\lambda w=O(w^{m+1})\). The first identity gives
\(\Phi'(0)=\psi'(0)\). To estimate the difference in the second we need
only the error in a single step. Indeed, for \(z=h^{-1}(w)\),
\[
 G(w)-\lambda w=\sum_{j=0}^{2m-2}a_{1j}
            \bigl(g(g^j(z))-\lambda g^j(z)\bigr).
\]
Each summand in parentheses is bounded by \eqref{eq:near-rotation}.
Schwarz's lemma now gives \eqref{eq:averaged}.
\end{proof}

\subsection{Extending the orbit segments}\label{sec:extend}

\begin{lemma}\label{lem:extend}
There are universal constants \(K,C>0\) with the following property.
Let \(m\) be a convergent denominator, \(0<\delta\le1/100\) and
\(N\ge Km/\delta^2\). For every positive integer \(T\),
\begin{equation}\label{eq:extend}
 \log\frac{R_N}{R_T}\le C\delta+\frac1m\log^+\frac{KT}{N\delta^2},
 \qquad \log^+x=\max(0,\log x).
\end{equation}
\end{lemma}

\begin{proof}
For \(K\) sufficiently large we can take \(k,\psi,g\) as in
\eqref{eq:near-rotation} and apply Lemma~\ref{lem:average}.
Put \(a=m^{-1}\log^+(KT/(N\delta^2))\). For \(|w|<\rho e^{-a}\)
the bound in \eqref{eq:averaged} is at most \(\delta|w|/T\) if \(K\ge2C_0\).
Since \((1+\delta/T)^T\le e^\delta\), every orbit of \(G\) starting in
\(\rho e^{-a-\delta}\D\) stays in \(\rho e^{-a}\D\) through time \(T\).
Lifting by \(\Phi\) puts the resulting domain in \(U_T\).
Since \(\Phi'(0)=R_{k-1}\), comparison of conformal radii gives
\[
           R_T\ge R_{k-1}\rho e^{-a-\delta}\ge R_N\rho e^{-a-\delta},
\]
which proves \eqref{eq:extend}.
\end{proof}

\subsection{Proof of Theorem~\ref{thm:local}}\label{sec:proof-local}

\begin{prop}[Local loss of radius]\label{prop:local-loss}
For every \(n\ge0\) and every integer \(T\ge q\),
\begin{equation}\label{eq:local-loss}
       0\le\log\frac{R_r(q)}{R_r(T)}
             \le\frac{\log(T/q)}q+C2^{-n/16}
\end{equation}
with a universal constant \(C\).
\end{prop}

\begin{proof}
By dilation it suffices to treat \(r=1\).
Set \(\delta=2^{-n/16}/100\) and \(N_*=\lceil Kq/\delta^2\rceil\).
For the step from \(N_*\) to \(T\) apply Lemma~\ref{lem:extend} with
\(m=q\). Since \(N_*\delta^2\ge Kq\) and \(T\ge q\), we get
\[
              \log(R_{N_*}/R_T)\le C\delta+q^{-1}\log(T/q).
\]
This also holds if \(T<N_*\).

To get from \(q\) to \(N_*\) use the smaller denominator
\(m=q_{\lfloor n/2\rfloor}\). Both \(m\) and \(q/m\) are at least
\(c2^{n/4}\) by \(q_{j+2}\ge2q_j\). Thus \(q\ge Km/\delta^2\)
for all sufficiently large \(n\), and \eqref{eq:extend} gives
\[
            \log(R_q/R_{N_*})\le C\delta+C(n+1)/m\le C'\delta .
\]
For the bounded range of remaining indices, \(N_*/q\) is universally
bounded, so the same conclusion follows from \eqref{eq:doubling}
with a larger constant. Adding the two estimates proves the proposition.
\end{proof}

Taking \(T=2Q\) gives \eqref{eq:idea-local}, since
\((\log 2)/q=O(2^{-n/2})\). To prove the bound for the Siegel disk
we take \(T=Q\), so that the losses telescope.

\begin{proof}[Proof of Theorem~\ref{thm:local} from Proposition~\ref{prop:local-loss}]
Suppose that \(B(\alpha)<\infty\). By Koebe's growth theorem
\(\frac14\D\subset U_1\). Adding \eqref{eq:local-loss} with \(T=Q\)
over the convergents gives
\[
 \log\frac{R_1}{R_{q_{J+1}}}
 \le \sum_{n=0}^J\frac{\log(q_{n+1}/q_n)}{q_n}+C'
 \le B(\alpha)+C' .
\]
Thus \(\inf_N R_N\ge\tfrac14 e^{-B(\alpha)-C'}\). The limiting domain
of Section~\ref{sec:orbit-domains} gives the desired linearization, and scaling back gives
\eqref{eq:local-radius}.
\end{proof}

\section{The energy estimate for inverse branches}\label{sec:energy}

From now on let \(f\) be the first return map of an irrationally
indifferent cycle of a map in \(\mathcal R\cup\Speiser\), as in
Section~\ref{sec:conventions}. Our two global arguments use a cutoff
that measures how closely a local inverse of \(F=f^q\) agrees with the
identity. To bound its energy we use the fact that \(F\) has only
\(O(q)\) singular values, even when it has infinitely many inverse
branches. Inspired by Ye's use of hyperbolic area in the study of wandering
domains \cite{Ye}, we puncture the plane at these values and a few other
points. The resulting surface has hyperbolic area \(O(q)\).

\subsection{Marks, defect and the main estimate}\label{sec:marks}

Fix an integer \(q\ge1\) and put \(F=f^q\). We mark zero, infinity, the
singular values of \(F\), a fixed finite point distinct from zero, and
\(F(\infty)\) if it is defined. Let \(E\) be the set of finite marks and put
\[
        Y=\C\setminus E,\qquad r(y)=\dist(y,E).
\]
By Lemma~\ref{lem:iterates}\ref{it:singular} we have \(\#E=O(q)\), with a
constant that depends only on \(f\).

The marks have the following purposes. Zero is marked, so \(r(y)\le|y|\).
The additional finite point ensures that \(\#E\ge2\). So \(Y\) is hyperbolic,
and its area in the metric of curvature \(-1\) is \(2\pi(\#E-1)\). All
singular values are marked, so \(F\) is a covering over \(Y\). Finally,
inverse branches of \(F\) over disks in \(Y\) do not take the value
infinity, because \(F(\infty)\) is marked or undefined.

Let \(P\subset\sph\) be the union of \(\{\infty\}\), the points at which
\(F\) is not defined, and \(F^{-1}(E\cup\{\infty\})\). By
Lemma~\ref{lem:iterates}\ref{it:domain} this set is closed and countable.
For \(z\in\C\setminus P\) let \(y=F(z)\), and let \(g\) be the inverse
branch of \(F\) on \(B(y,r(y))\) with \(g(y)=z\). We define the
\emph{defect} of \(F\) at \(z\) by
\begin{equation}\label{jet}
 \Def(z)=\max\left\{\frac{|g(y)-y|}{r(y)},\ |g'(y)-1|,\
                     r(y)|g''(y)|\right\},\qquad y=F(z).
\end{equation}
It is a function of the source point \(z\), written in terms of \(y\). It is
small if \(g\) and its first two derivatives are close to those of the
identity at the scale \(r(y)\).

We use the unnormalized Dirichlet energy \(\int|\nabla w|^2\dd A\),
which is conformally invariant.

The following energy estimate is the main result of this section.
We devote the rest of the section to its proof.

\begin{prop}[Energy estimate]\label{energy}
There are universal constants \(A_0>\log 2\) and \(C>0\) such that
for every \(\ell\ge1\) the function
\[
 u(z)=\min\{\ell,\max\{0,-\log\Def(z)-A_0-1\}\},
 \qquad z\in\C\setminus P,
\]
is locally Lipschitz and satisfies the following properties.
\begin{properties}
  \item\label{it:levels} \(u=0\) where \(\Def\ge e^{-A_0-1}\), and
  \(u=\ell\) where \(\Def\le e^{-A_0-\ell-1}\).
  \item\label{it:injective} \(F\) is injective on
  \(\{z\in\C\setminus P:u(z)>0\}\).
  \item\label{it:energy} \(u\) extends to a function in
  \(W^{1,2}_{\rm loc}(\C)\) with \(\int_\C|\nabla u|^2\dd A\le C\ell\,\#E\).
\end{properties}
\end{prop}

The function \(u\) is the truncation of \(-\log\Def-A_0-1\) to
\([0,\ell]\), so its positivity set \(\{u>0\}=\{\Def<e^{-A_0-1}\}\)
is independent of the height \(\ell\). It consists of approximate fixed
points of \(F\) at which the inverse branch is close to the identity
through second order at the scale \(r(F(z))\). In particular, the closer
\(F(z)\) is to a mark, the smaller the displacement \(|F(z)-z|\) must
be. The injectivity in \ref{it:injective} holds across all components
of \(\{u>0\}\).

In the target coordinate \(y\), the Laplacian of \(-\log\Def\) is bounded above on
the selected branches by a measure of mass \(2\pi(\#E-1)\). Integration
by parts gives the energy estimate once we bound the energy on a strip
of height one just below the truncation interval. The main difficulty
lies on long annuli separating clusters of marks, where the hyperbolic
density is too small for a direct comparison. There the second derivative
in \eqref{jet} rules out monodromy, and a Laurent expansion gives a bound
independent of the modulus of the annulus.

\subsection{Selected branches}\label{sec:selection}

\paragraph{Constants.}
We choose two universal constants, a tolerance \(0<\varepsilon<1/11\)
for the inverse branch and a separation factor \(K>8e^5\) for the
marks, and put \(A_0=-\log\varepsilon\). We may decrease \(\varepsilon\)
and increase \(K\) as needed in the course of the proof.

\begin{lemma}[Selected branches]\label{lem:selected}
Let \(Z\) be the set of all \(z\in\C\setminus P\) with
\(\Def(z)<2\varepsilon\). Then \(F\) is injective on \(Z\). Define \(v\) on
\(F(Z)\) by \(v(F(z))=-\log\Def(z)\). Then
\[
        \Delta v\le\nu,\qquad \nu=-\Delta\log r .
\]
Here \(\nu\) is a positive measure on \(Y\) with \(\nu(Y)=2\pi(\#E-1)\).
\end{lemma}

\begin{proof}
Let \(z\in Z\) and \(y=F(z)\), and let \(g\) be the branch in \eqref{jet}. By
the quarter theorem the image of \(B(y,r(y))\) under \(g\) contains the disk
of radius \((1-2\varepsilon)r(y)/4\) about \(g(y)\). Since
\(2\varepsilon<(1-2\varepsilon)/4\), this disk contains \(y\). If \(z'\in Z\) is another point with
\(F(z')=y\), then the image of \(B(y,r(y))\) under the branch at \(z'\)
contains \(y\) as well. Both branches take the value \(y\) at the point
\(F(y)\). So they coincide, and \(z'=z\).

We take the usual real Laplacian in the sense of distributions.
By injectivity the selected branches define a holomorphic inverse \(g\) of
\(F\) on the open set \(F(Z)\), and there
\[
 -v-\log r=\max\bigl\{\log|g(y)-y|-2\log r,\
         \log|g'(y)-1|-\log r,\ \log|g''(y)|\bigr\} .
\]
The function \(-\log r\) is subharmonic, since it is the maximum of the
functions \(-\log|y-a|\), \(a\in E\), which are harmonic on \(Y\). The
right-hand side is not identically \(-\infty\) on any open set. Otherwise
\(F\) would be the identity on an open set and hence on its connected domain,
contrary to \(F'(0)=\lambda^q\ne1\). So the right-hand side is subharmonic.
Thus \(\Delta v\le-\Delta\log r=\nu\) and \(\nu\ge0\).

To find the mass of \(\nu\) we consider \(\log r\) on \(\C\). There
\(\Delta\log r=2\pi\sum_{a\in E}\delta_a-\nu\). On the circle \(|y|=R\) the
radial derivative of \(\log|y-a|\) is \(1/R+O(R^{-2})\), uniformly in the
angle and in \(a\in E\). So the flux of \(\nabla\log r\) through this circle
tends to \(2\pi\) as \(R\to\infty\). This gives \(2\pi\,\#E-\nu(Y)=2\pi\).
\end{proof}

At the isolated points where \(\Def=0\) we have \(v=+\infty\). By the lemma we
can work in the target coordinate \(y=F(z)\), since Laplacians and energies
are conformally invariant.

\subsection{The transition set and clusters of marks}\label{sec:clusters}

For \(y\in F(Z)\) let \(g\) be the inverse branch of \(F\) with \(g(y)\in Z\).
Let \(\mathcal{T}\) be the set of all \(y\in F(Z)\) with \(A_0\le v(y)\le A_0+1\). On
this \emph{transition set} we have \(\varepsilon/e\le\Def(g(y))\le\varepsilon\).
In this and the next two subsections we prove the following estimate.

\begin{lemma}\label{lem:transition}
There is a universal constant \(C\) such that
\(\int_{\mathcal{T}}|\nabla v|^2\dd A\le C\,\#E\).
\end{lemma}

\paragraph{A pointwise bound.}
Let \(y\in \mathcal{T}\) and \(r=r(y)\). Since \(|g'(y)-1|\le\varepsilon\) and \(g\) is
univalent on \(B(y,r)\), we have \(|g''(y)|\le C/r\) and
\(|g'''(y)|\le C/r^2\). We differentiate \eqref{jet} and use
\(|\nabla r|\le1\) and \(\Def(g(y))\ge\varepsilon/e\). This gives
\begin{equation}\label{eq:gradient}
        |\nabla v|\le C/r\qquad\text{almost everywhere on }\mathcal{T} .
\end{equation}

\paragraph{The thick part.}
We call \(y\in \mathcal{T}\) \emph{thick} if for some nearest mark \(a\) there is a
second mark \(b\) with \(r/K\le|b-a|\le Kr\). The affine map that takes \(a\)
to zero and \(b\) to one takes such a point \(y\) into a compact subset of
\(\C\setminus\{0,1\}\) that depends only on \(K\). Since
\(Y\subset\C\setminus\{a,b\}\), the density \(\rho_Y\) of the metric of
curvature \(-1\) satisfies \(\rho_Y(y)\ge c/r\). This is the case of bounded
\(\beta\) of the Beardon--Pommerenke estimate \cite{BeardonPommerenke}. By
\eqref{eq:gradient} and the area of \(Y\) we obtain
\begin{equation}\label{thick}
 \int_{\{y\in \mathcal{T}:\ y\text{ thick}\}}|\nabla v|^2\dd A
       \le C\int_Y\rho_Y^2\dd A=2\pi C(\#E-1).
\end{equation}

\paragraph{Clusters.}
Now let \(y\in \mathcal{T}\) be a point that is not thick. Let \(a\) be a nearest mark
and \(r=r(y)\). All other marks have distance less than \(r/K\) or more than
\(Kr\) from \(a\). Put
\[
 E_0=E\cap B(a,r/K),\qquad d=\diam E_0,\qquad
 d'=\dist(E_0,E\setminus E_0),
\]
with \(d'=\infty\) if \(E_0=E\). We say that \(y\) is \emph{assigned} to the
\emph{cluster} \(E_0\). We have
\begin{equation}\label{eq:cluster-size}
              d\le2r/K,\qquad d'\ge(K-1/K)r .
\end{equation}

Any two clusters are nested or disjoint. If they intersect and neither
contains the other, then the diameter of each is at least the separation
\(d'\) of the other. This is impossible because \(d<d'\) for every cluster.
If we add the one-point subsets of \(E\) and \(E\) itself, then inclusion
defines a tree in which every vertex with more than one point has at least two
children. Such a tree has at most \(2\,\#E-1\) vertices. So there are at most
\(2\,\#E-1\) clusters.

\begin{figure}[htbp]
\centering
\begin{tikzpicture}[font=\small,draw=ink,text=ink,line cap=round,
                    cluster point/.style={circle,fill=ink,inner sep=1.75pt}]
  \node (root) at (0,1.38) {$E$};
  \node[draw=accent,text=accent,fill=accent!7,rounded corners=2pt]
    (cluster) at (-.98,.23) {$E_0$};
  \node (other) at (1.17,.23) {$\{b_1,b_2\}$};
  \draw (root)--(cluster) (root)--(other);
  \foreach \i/\x in {0/-1.8,1/-.98,2/-.16}{
    \node[cluster point,fill=accent,label=below:{$a_{\i}$}] (a\i) at (\x,-1.02) {};
    \draw[accent] (cluster)--(a\i);
  }
  \foreach \i/\x in {1/.77,2/1.57}{
    \node[cluster point,label=below:{$b_{\i}$}] (b\i) at (\x,-1.02) {};
    \draw (other)--(b\i);
  }
  \begin{scope}[shift={(5,0)}]
    \fill[accent!9,even odd rule] (0,0) circle (1.62) (0,0) circle (.48);
    \draw[accent] (0,0) circle (1.62) (0,0) circle (.48);
    \draw[accent,dashed] (0,0) circle (1.01);
    \node[cluster point,fill=accent,inner sep=1.25pt] at (0,0) {};
    \node[cluster point,fill=accent,inner sep=1.25pt] at (.235,.03) {};
    \node[cluster point,fill=accent,inner sep=1.25pt] at (.09,.22) {};
    \node[inner sep=0pt] at (0,-.25) {$a_0$};
    \node[cluster point] at (36:1.01) {};
    \node[inner sep=0pt] at (36:1.30) {$y$};
    \node[text=accent] at (-1.27,.15) {$\mathcal A$};
    \draw (120:.48)--(-.82,1.38)--(-1.53,1.38) node[left] {$2d$};
    \draw (-40:1.62)--(1.67,-1.4)--(2,-1.4) node[right] {$d'/2$};
  \end{scope}
\end{tikzpicture}
\caption{The tree of clusters for five marks, and the annulus \(\mathcal A\)
of the cluster \(E_0=\{a_0,a_1,a_2\}\), drawn schematically. The dashed circle
passes through a transition point \(y\) assigned to \(E_0\). The marks \(b_1\)
and \(b_2\) lie beyond the outer boundary.}\label{fig:cluster}
\end{figure}
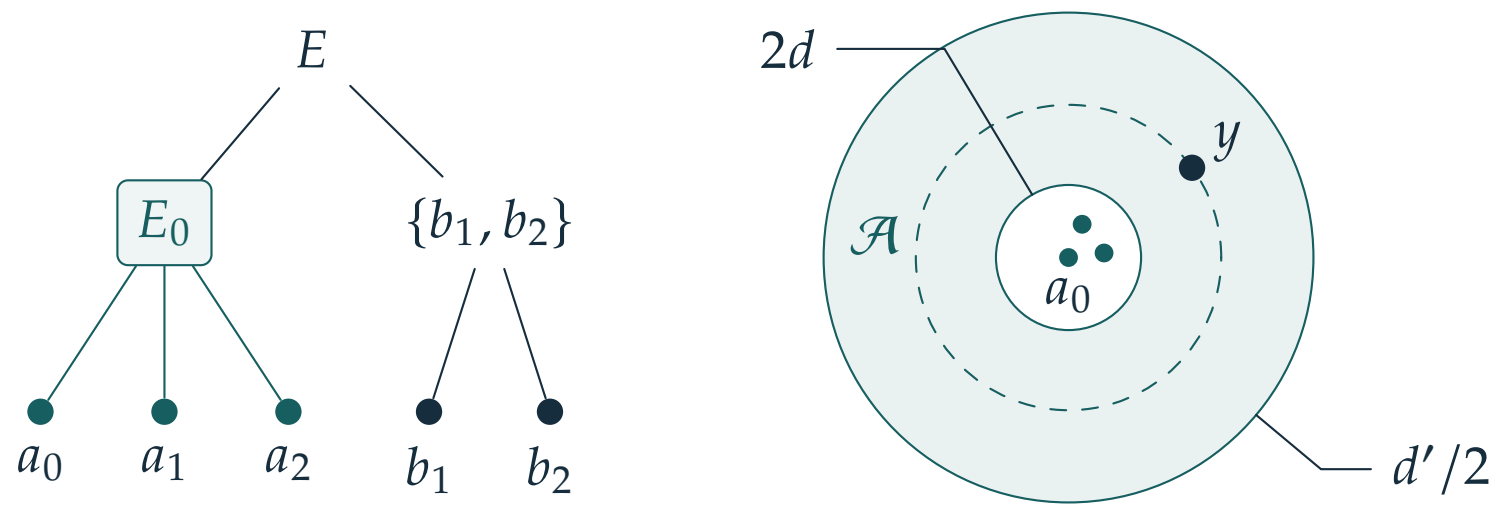

For each cluster we fix a point \(a_0\in E_0\) and put
\[
              \mathcal A=\{y:2d<|y-a_0|<d'/2\} .
\]
This annulus contains no marks. If \(y\) is assigned to the cluster, then
\(r\le|y-a_0|\le r+d\le2r\), and \eqref{eq:cluster-size} gives
\begin{equation}\label{eq:deep}
 \frac{|y-a_0|}{2d}\ge\frac K4,\qquad
 \frac{d'}{2|y-a_0|}\ge\frac{K-1/K}4 .
\end{equation}
If \(E_0\) is a singleton, then \(d=0\) and we interpret the first ratio
as \(+\infty\). Since \(K>8e^5\), both ratios are larger than \(e^5\).
So the assigned points lie deep inside \(\mathcal A\). See
Figure~\ref{fig:cluster}.

\subsection{One branch on each annulus}\label{sec:annulus}

\begin{lemma}\label{lem:annulus}
Let \(\mathcal A\) be the annulus of a cluster to which at least one point of
\(\mathcal{T}\) is assigned. There is an inverse branch \(g\) of \(F\), defined and
univalent on \(\mathcal A\), that agrees with the selected branch near every
assigned point. If \(y\) is an assigned point and \(\rho=|y-a_0|\), then
\begin{equation}\label{circ}
           |g(\xi)-\xi|<\rho/10\qquad(|\xi-a_0|=\rho).
\end{equation}
\end{lemma}

\begin{proof}
We translate the source and the target so that \(a_0=0\).

\paragraph{No monodromy.}
Let \(y\) be an assigned point and \(g\) the selected branch at \(y\). We
lift \(t\mapsto ye^t\) through \(F\) to a map \(\Psi\) on the strip
\(\{t:ye^t\in\mathcal A\}\) with \(\Psi(0)=g(y)\). This is possible because
\(\mathcal A\subset Y\), and \(\Psi\) does not take the value infinity. By
\eqref{eq:deep} the strip contains the disk \(\{|t|<5\}\). Suppose that the
branch changes after one turn, so that \(\Psi(t+2\pi i)\ne\Psi(t)\) for some
\(t\). Then this holds for all \(t\) by uniqueness of lifts. It follows that
\(\Psi\) is injective on \(\{|t|<5\}\), since two points of this disk with the
same image have the same value of \(ye^t\) and therefore differ by
\(\pm2\pi i\). The estimate for the second coefficient of a univalent function,
applied to \(\Psi(5t)\) on \(\D\), gives
\[
 \left|1+\frac{yg''(y)}{g'(y)}\right|
        =\left|\frac{\Psi''(0)}{\Psi'(0)}\right|\le\frac45 .
\]
But \(|yg''(y)/g'(y)|\le\varepsilon|y|/((1-\varepsilon)r)
\le2\varepsilon/(1-\varepsilon)<1/5\) by \eqref{jet} and the choice of
\(\varepsilon\). This contradiction shows that \(g\) extends to a
single-valued inverse branch on \(\mathcal A\). It is univalent because
\(F\circ g=\id\). This step is the reason for including the second derivative
in the defect.

\paragraph{Control on a circle.}
Suppose that \eqref{circ} fails for arbitrarily small \(\varepsilon\) and
arbitrarily large \(K\). We take a sequence of such examples with
\(\varepsilon\to0\) and \(K\to\infty\), with assigned points \(y\) and
extended branches \(g\). The functions \(t\mapsto g(yt)/y\) are univalent on
annuli that exhaust \(\C\setminus\{0\}\). By \eqref{jet} and \(|y|\le2r\),
their values and first derivatives at \(t=1\) tend to one, and their second
derivatives at \(t=1\) tend to zero. By Koebe distortion a subsequence
converges locally uniformly to a univalent function
\(\C\setminus\{0\}\to\C\). Such a function is a M\"obius transformation with
its pole at zero or infinity. A map \(c+b/t\) cannot have first derivative one
and second derivative zero at \(t=1\). So the limit is affine and therefore
the identity. The convergence is uniform on \(|t|=1\), which contradicts the
failure of \eqref{circ}. This proves \eqref{circ} for suitable
\(\varepsilon\) and \(K\).

\paragraph{One branch.}
Suppose that distinct branches \(g_1\) and \(g_2\) are selected at assigned
points with moduli \(\rho_1\le\rho_2\). Then \(g_1(\mathcal A)\) and
\(g_2(\mathcal A)\) are disjoint. By \eqref{circ} the images of the circles
\(|\xi|=\rho_1\) under \(g_1\) and \(|\xi|=\rho_2\) under \(g_2\) are Jordan
curves in \(B(0,2\rho_2)\) that surround zero. So they are nested. Let \(g_i\)
be the branch that gives the inner curve. Since \(g_i(\mathcal A)\) is
connected and does not meet the outer curve, it is contained in
\(B(0,2\rho_2)\). Consider the coefficient of \(\xi\) in the Laurent expansion
of \(g_i\) on \(\mathcal A\). By \eqref{circ} on \(|\xi|=\rho_i\) its modulus
is at least \(9/10\). By \eqref{eq:deep} the circle \(|\xi|=10\rho_2\) is
contained in \(\mathcal A\), and Cauchy's estimate there bounds the modulus by
\(1/5\). This contradiction shows that all assigned points select the same
branch.
\end{proof}

\subsection{Energy on the thin part}\label{sec:thin}

\begin{proof}[Proof of Lemma~\ref{lem:transition}]
By \eqref{thick} we only have to consider the points that are not thick. Since
there are at most \(2\,\#E-1\) clusters, it suffices to bound the integral over the
points assigned to one cluster by a universal constant. Let \(g\) be the branch
in Lemma~\ref{lem:annulus}, and assume again that \(a_0=0\). We write
\(y=e^\xi\) with \(\xi=x+i\theta\) and define the \(2\pi i\)-periodic
holomorphic function
\[
                    p(\xi)=\frac{g(e^\xi)-e^\xi}{e^\xi}.
\]

\paragraph{Bounds for \(p\).}
Let \(x_-\le x_+\) be the logarithms of the moduli of two assigned points. On
the lines \(\Re\xi=x_--1\) and \(\Re\xi=x_++1\) the function \(p\) is bounded
by a universal constant. This follows from the compactness argument for
\eqref{circ}, or from \eqref{circ} and Koebe distortion. By the maximum
principle \(p\) is bounded between these lines. We estimate the terms with
positive exponents in its Laurent expansion on the outer line and the terms
with negative exponents on the inner line. Differentiation removes the constant
term, so
\[
 |p^{(j)}(\xi)|\le C\bigl(e^{x_--x}+e^{x-x_+}\bigr),
 \qquad x_-\le x\le x_+,\quad1\le j\le3 .
\]

\paragraph{Bounds for \(v\).}
In these coordinates the three entries in \eqref{jet} are
\[
 \frac{|y|}r|p|,\qquad|p+p'|,\qquad\frac r{|y|}|p'+p''| .
\]
At an assigned point the nearest mark belongs to the cluster and has modulus at
most \(d\), so \(|\nabla_\xi\log(r/|y|)|\le Cde^{-x}\) almost everywhere on the
set of assigned points. Since \(\Def(g(y))\ge\varepsilon/e\) there, we obtain
\[
 |\nabla_\xi v|\le C\bigl(e^{x_--x}+e^{x-x_+}+de^{-x}\bigr).
\]

\paragraph{Integration.}
The integral of the square over the assigned points with
\(x_-\le x\le x_+\), for \(\theta\) in one period, is at most a constant times
\[
 \int_{x_-}^{x_+}\bigl(e^{2(x_--x)}+e^{2(x-x_+)}+d^2e^{-2x}\bigr)\dd x
 \le1+\tfrac12d^2e^{-2x_-}\le C .
\]
This bound does not depend on \(x_+-x_-\). We let \(x_-\) and \(x_+\) tend to
the infimum and the supremum of the logarithms of the moduli of assigned
points. This gives the required bound for the cluster.
\end{proof}

\subsection{Integration by parts}\label{sec:energy-proof}

We first record that a closed countable set can be cut out at
arbitrarily small cost in energy.

\begin{lemma}\label{lem:countable}
Let \(P\subset\sph\) be closed and countable. There are smooth functions
\(\eta_j\colon\sph\to[0,1]\), \(j\ge1\), that vanish in a neighborhood of
\(P\), are equal to one at spherical distance at least \(2/j\) from \(P\),
and have energy at most \(2/j\).
\end{lemma}

\begin{proof}
Let \(z_1,z_2,\ldots\) be the points of \(P\). For each \(i\) take a
function that is zero on a small disk \(B_i\) about \(z_i\), one outside a
larger concentric disk of spherical diameter less than \(1/j\), and linear in
the logarithm of the distance to \(z_i\) in between, all in a local conformal
coordinate. If the ratio of the two radii is sufficiently large, its energy
is less than \(2^{-i}/j\). Finitely many of the disks \(B_i\) cover \(P\).
The minimum of the corresponding functions vanishes near \(P\). Its energy is
at most \(1/j\), since almost everywhere its gradient is that of one of the
functions. Smoothing on a sufficiently small scale gives \(\eta_j\).
\end{proof}

\begin{proof}[Proof of Proposition~\ref{energy}]
Write \(V(z)=-\log\Def(z)\) on \(\C\setminus P\), so that
\(V=v\circ F\) on the open set \(Z\) of Lemma~\ref{lem:selected}.
The cutoff \(u\) defined in Proposition~\ref{energy} is locally Lipschitz,
being constant near each zero of \(\Def\).
It satisfies \ref{it:levels}, and \ref{it:injective} follows since
\(\{u>0\}\subset Z\). By Lemma~\ref{lem:selected} we have
\(\Delta V\le\kappa\) on \(Z\), where \(\kappa\) is the pullback of
\(\nu|_{F(Z)}\) by \(F|_Z\). Injectivity gives
\(\kappa(Z)\le2\pi(\#E-1)\). By conformal invariance and
Lemma~\ref{lem:transition},
\[
 \int_{\{A_0\le V\le A_0+1\}}|\nabla V|^2\dd A
              =\int_{\mathcal{T}}|\nabla v|^2\dd A\le C\,\#E .
\]

Choose a continuous piecewise linear function \(\chi\) that rises
from zero to \(\ell\) on \([A_0,A_0+1]\), falls with slope \(-1\)
on \([A_0+1,A_0+1+\ell]\), and vanishes elsewhere, including at
\(+\infty\). Let \(0\le\eta\le1\) be smooth with compact support in
\(\C\setminus P\). The support of \(\eta^2\chi(V)\) is a compact
subset of \(Z\) disjoint from the zeros of \(\Def\). On a neighborhood
of this support \(V\) is locally Lipschitz. Thus we may test
\(\Delta V\le\kappa\) against \(\eta^2\chi(V)\) by approximating it
uniformly and in \(W^{1,2}\) by nonnegative smooth mollifications.

Put \(I=\int\eta^2|\nabla u|^2\dd A\) and
\(S=\{A_0<V<A_0+1+\ell\}\). In the integral
\(-\int\eta^2\chi'(V)|\nabla V|^2\dd A\) the falling part of \(\chi\)
gives \(I\) and the rising part contributes at worst \(-C\ell\,\#E\).
The corners of \(\chi\) cause no difficulty since \(\nabla V=0\)
almost everywhere on each level set of \(V\). Integration by parts gives
\[
 \begin{aligned}
 I &\le \ell\kappa(Z)+\ell\int_{\{A_0\le V\le A_0+1\}}|\nabla V|^2\dd A
                 +2\ell\int_S\eta|\nabla\eta|\,|\nabla V|\dd A\\
   &\le C\ell\,\#E+2\ell\|\nabla\eta\|_2(I+C\,\#E)^{1/2}.
 \end{aligned}
\]
Absorbing \(I/2\) gives \(I\le C(\ell\,\#E+\ell^2\|\nabla\eta\|_2^2)\).
Take \(\eta=\eta_j\) from Lemma~\ref{lem:countable}, which vanishes
near infinity. Fatou's lemma yields the energy bound on \(\C\setminus P\).

Finally, \(\eta_j u\) extended by zero near \(P\) converges to \(u\)
in \(L^2_{\rm loc}(\C)\), since \(P\) has area zero. Its gradients
converge to \(\nabla u\) in \(L^2(\C)\), since
\(\eta_j\nabla u\to\nabla u\) by dominated convergence and
\(\|u\nabla\eta_j\|_2\le\ell\|\nabla\eta_j\|_2\to0\).
This proves \ref{it:energy}.
\end{proof}

\section{Necessity of the Brjuno condition for rational maps}\label{sec:green}

We give the complete proof for rational maps. The same argument applies
to the Speiser class, except that Lemma~\ref{cont} needs a different proof
there. We prove this lemma for rational maps below and defer the proof for
the Speiser class to Section~\ref{sec:green-general}.

Suppose that \(f\) is linearizable at zero. We now work in a disk
\(M\D\) large enough that a point returning close to itself cannot
have left the disk in the meantime. We no longer assume that \(f\) is
univalent on this disk, so the orbit domains \(U_N(M)\) can have holes.
We use the Green radius
both to estimate Taylor coefficients on these domains and to measure
the loss of radius forced by a close return.

\subsection{Choice of the coordinate}\label{sec:bounded}

We first choose the coordinate of \(f\) such that orbits that leave a large
disk immediately enter a small linearization disk.

Fix a closed linearization disk on which \(f\) is injective. By
Lemma~\ref{lem:iterates}\ref{it:two} there are values arbitrarily close to
zero that have a finite preimage \(b\) outside this disk such that \(f\) is
injective near \(b\). We conjugate \(f\) by \(z\mapsto z/(1-z/b)\). Since
\(|b|\) is bounded from below, these coordinate changes have bounded distortion
on a fixed neighborhood of zero. In the new coordinate, which we also denote by
\(z\), the map \(f\) is injective near infinity, and \(f(\infty)\) is as close
to zero as we like. So we can find bounded linearization disks
\(D_0\Subset D_1\) and \(M>2\) such that
\begin{equation}\label{eq:coordinate}
 2\sup_{D_0}|z|<\dist(0,\partial D_1),\qquad
 \overline{D_1}\subset B(0,M/4),\qquad f(\{|z|>M/2\})\subset D_0 .
\end{equation}
Here \(D_0\) and \(D_1\) are images of round disks under a linearizing map, so
they are invariant under \(f\), and \(\{|z|>M/2\}\) includes infinity. To see
this, choose the round disks with a sufficiently small ratio of radii, then a
value \(f(b)\) in the smaller linearization disk, and finally \(M\) by
continuity of \(f\) at infinity.

Recall from Section~\ref{sec:orbit-domains} that \(\U_N(M)\) consists
of the points \(z\) for which \(z,f(z),\ldots,f^N(z)\) are all defined
and lie in \(M\D\), and \(U_N(M)\) is its component containing zero.
In this coordinate we write \(\U_N=\U_N(M)\) and \(U_N=U_N(M)\).
Since \(D_1\subset U_N\subset M\D\), we have
\begin{equation}\label{eq:fixed-bounds}
                     0<R(D_1)\le R_M(N)\le M .
\end{equation}

\begin{lemma}\label{lem:excursion}
Let \(D_0\), \(D_1\) and \(M\) be as in \eqref{eq:coordinate}.
Suppose that \(y=f^q(z)\) is defined and finite and that
\(|y-z|\le|y|/2\) or \(|y-z|<\dist(\overline{D_0},\partial D_1)\). Then
\(|f^j(z)|\le M/2\) for \(0\le j<q\).
\end{lemma}
\begin{proof}
If \(|f^j(z)|>M/2\) for some \(j<q\), then \(f^{j+1}(z)\in D_0\) by
\eqref{eq:coordinate}, and \(y\in D_0\) by invariance. Either condition on
\(|y-z|\) implies that \(z\in D_1\). Then the whole orbit of \(z\) stays in
\(D_1\subset B(0,M/4)\), a contradiction.
\end{proof}

\subsection{A polynomial approximation of the linearizing map}\label{sec:polynomial}

Write \(q=q_n\) and \(Q=q_{n+1}\). Our goal is the lower bound
\eqref{eq:idea-loss} for the loss of Green radius from \(q\) to \(2Q\).
To this end we first construct a domain \(D\) of Green radius close
to \(R_M(2Q)\) on which \(f^q\) is close to the identity.
We need the same control on a neighborhood of \(D\) to estimate
derivatives and to deal with the marks of \(f^q\).

For the construction we take \(n\) sufficiently large with
\begin{equation}\label{eq:close-return}
             L=\log Q\ge\sqrt q,\qquad N=2Q,\qquad R=R_M(N).
\end{equation}

Let \(H(w)=\sum_{k\ge1}h_kw^k\) be the linearizing map of \(f\) with
\(h_1=1\). If \(H\) mapped \(R\D\) into \(M\D\) and conjugated the
rotation to \(f\) there, we could estimate the return directly.
Indeed, on a slightly smaller disk, Cauchy's estimate for \(H'\) and
the bound \(|1-\lambda^q|\le 2\pi/Q\) would control
\(f^q(H(w))-H(w)=H(\lambda^q w)-H(w)\).
But the Green radius \(R\) of the finite orbit domain may exceed the
radius of convergence of \(H\). We therefore replace \(H\) by a Taylor
polynomial.

Apply Lemma~\ref{lem:interpolation} with \(m=Q\).
For \(1\le k\le Q\), \eqref{eq:projection} gives
\[
 \B_k=\sum_{j=0}^{N-2} a_{kj}f^j,\qquad
 |\B_k|\le M\ \text{on } U_N,\qquad
 \B_k(H(w))=h_kw^k+O(w^{Q+1}).
\]
In particular \(\B_k(z)=h_kz^k+O(z^{k+1})\). On a smooth domain
\(0\in V\Subset U_N\), the function \(\log|\B_k|+kG_V\) is subharmonic
with value \(\log|h_k|+k\log R(V)\) at zero, allowing \(\log0=-\infty\).
Its boundary values are at most \(\log M\). The maximum principle and
exhaustion of \(U_N\) give
\begin{equation}\label{coefs}
                    |h_k|R^k\le M\qquad(1\le k\le Q).
\end{equation}
Thus \(2Q\) iterates suffice to bound the Taylor polynomial of degree
\(Q\) on every smaller concentric disk in \(R\D\), even when \(U_N\)
is multiply connected. We will show that after a small reduction in
radius the polynomial satisfies the conjugacy equation up to an
exponentially small error.

Put
\begin{equation}\label{eq:truncation}
 T(w)=\sum_{k=1}^Q h_kR^kw^k,\qquad
 \Delta_j=(1-j\sigma)\D,\qquad \sigma=q^{-1/20}.
\end{equation}
We use the disks \(\Delta_1,\ldots,\Delta_7\).
By \eqref{coefs} we have on \(\Delta_1\)
\begin{equation}\label{eq:T-bounds}
     |T|\le M/\sigma,\qquad |T'|\le M/\sigma^2 .
\end{equation}
By \eqref{eq:fixed-bounds}, on a fixed small disk about zero we have
\begin{equation}\label{eq:germ-error}
          T(w)=H(Rw)+O(e^{-cQ}),\qquad f(T(w))=T(\lambda w)+O(e^{-cQ}).
\end{equation}
We want to continue the second estimate to nearly the whole unit disk.

\begin{lemma}[Approximate conjugacy]\label{cont}
Let \(f\) be linearizable at zero, in the coordinate of
Section~\ref{sec:bounded}, and let \(T\) and \(\Delta_j\) be as in
\eqref{eq:truncation}. For all sufficiently large \(n\) with
\(\log Q\ge\sqrt q\), the map \(f\) is defined and finite on
\(T(\Delta_5)\), and
\[
           \sup_{w\in\Delta_5}|f(T(w))-T(\lambda w)|\le e^{-Q^{1/3}} .
\]
\end{lemma}

\begin{proof}[Proof for rational maps]
Apply Lemma~\ref{lem:approximate-conjugacy} with \(k=Q\), \(\rho=R\),
\(r=1-\sigma\), \(\vartheta=\sigma\) and bound \(M/\sigma\) for \(T\).
Since \(\Delta_5\subset(1-\sigma)^2\D\), the error there is at most
\[
          C(1+M/\sigma)^{d+2}e^{-Q\sigma}\le e^{-Q^{1/3}},
\]
where \(d\) is the degree of \(f\). Here we used \(Q\ge e^{\sqrt q}\).
\end{proof}

For a transcendental map we have to show in particular that \(T\)
avoids all the points where the first return map is undefined.
We give this proof in Section~\ref{sec:green-general}. The rest of
the argument is common to both classes.

\subsection{A neighborhood of controlled returns}\label{sec:controlled}

We now want to iterate the approximate conjugacy equation \(q\) times.
To control the accumulation of errors we need bounds for \(f'\) near
the points \(T(\lambda^j w)\). Cauchy's estimate will give these bounds
if we know how far \(T(\Delta_6)\) lies from the complement of
\(T(\Delta_5)\). Since we do not know that \(T\) is univalent, we cannot
apply Koebe's theorem to \(T\). Instead we use Harnack's inequality.

\begin{lemma}[Gaps between images]\label{lem:gap}
Let \(f\), \(T\) and \(\Delta_j\) be as in Lemma~\ref{cont}. There is a
constant \(C>0\) depending only on \(f\) such that, for all sufficiently
large \(n\) with \(\log Q\ge\sqrt q\) and all \(1\le j<k\le7\),
\[
       \dist\Bigl(T\bigl(\overline{\Delta_k}\bigr),\,\C\setminus T\bigl(\Delta_j\bigr)\Bigr)
          \ge\exp(-C\sigma^{-2}) .
\]
\end{lemma}

\begin{proof}
Let \(a\notin T(\Delta_j)\). By \eqref{eq:germ-error} and
\eqref{eq:fixed-bounds}, all the images contain a fixed disk about zero,
so \(|a|\ge c\). We may assume that \(|a|\le2M/\sigma\) by
\eqref{eq:T-bounds}. The function \(\log((4M/\sigma)/|T-a|)\) is
positive and harmonic on \(\Delta_j\), and its value at zero is
\(O(\log(1/\sigma))\). Harnack's inequality bounds it by
\(C\sigma^{-1}\log(1/\sigma)\) on \(\overline{\Delta_k}\), which suffices.
\end{proof}

\begin{lemma}[Controlled returns]\label{lem:orbits}
Let \(f\), \(T\) and \(\Delta_j\) be as in Lemma~\ref{cont}. For all
sufficiently large \(n\) with \(L=\log Q\ge\sqrt q\) we have
\(T(\Delta_6)\subset\U_q\), and
\begin{equation}\label{full}
              |f^q(z)-z|\le e^{-L/2}\qquad(z\in T(\Delta_6)).
\end{equation}
\end{lemma}

\begin{proof}
We compare the orbit of \(T(w)\), \(w\in\Delta_6\), with the points
\(T(\lambda^jw)\). By Lemma~\ref{cont} and \eqref{eq:T-bounds} we have
\(|f|\le C/\sigma\) on \(T(\Delta_5)\). By Lemma~\ref{lem:gap} and
Cauchy's estimate, for \(\omega=e^{-C\sigma^{-2}}\) with \(C\) large,
\(f\) is holomorphic with \(|f'|\le1/\omega\) on the disk of radius
\(\omega\) about each point of \(T(\Delta_6)\).
While \(e_j=|f^j(T(w))-T(\lambda^jw)|\le\omega\), Lemma~\ref{cont} gives
\[
                       e_{j+1}\le e_j/\omega+e^{-Q^{1/3}}.
\]
Since \(e_0=0\) and \(Q\ge e^{\sqrt q}\), induction gives
\[
       e_j\le q\exp(Cq\sigma^{-2}-Q^{1/3})\le e^{-Q^{1/4}}<\omega
                   \qquad(0\le j\le q).
\]
Thus all these iterates are defined. For \(j=q\) we use
\(|1-\lambda^q|\le2\pi/Q\) and \eqref{eq:T-bounds} to obtain
\[
       |f^q(T(w))-T(w)|\le e^{-Q^{1/4}}+\frac{C}{\sigma^2Q}
                         \le Q^{-1/2}=e^{-L/2}.
\]
By Lemma~\ref{lem:excursion} the first \(q\) points of the orbit,
starting with \(T(w)\), have modulus at most \(M/2\). The last point
has modulus at most \(M/2+e^{-L/2}<M\).
\end{proof}

\paragraph{Construction of the return domain.}
Let \(D=T(\Delta_7)\). Passing from \(\Delta_6\) to \(\Delta_7\) leaves
room to estimate the derivatives of \(f^q-\id\) on \(D\) in the next
subsection. By Lemmas~\ref{lem:gap} and~\ref{lem:orbits},
increasing \(C\) in \(\omega=e^{-C\sigma^{-2}}\) if necessary,
\begin{equation}\label{eq:neighborhood}
 \{z:\dist(z,\overline D)<\omega\}\subset T(\Delta_6)\subset\U_q,
 \qquad \log(1/\omega)=o(L).
\end{equation}
Since \(T'(0)=R\), the Green radius of \(D\) is at least the radius
of \(\Delta_7\) times \(R\), even if \(T\) is not univalent. Thus
\begin{equation}\label{eq:inner-radius}
                      R(D)\ge(1-7\sigma)R_M(2Q).
\end{equation}
Indeed, \(\psi(w)=T((1-7\sigma)w)\) maps \(\D\) into \(D\) and fixes
zero. The function \(G_D(\psi(w))+\log|w|\) is superharmonic on \(\D\),
with nonnegative lower limits at the unit circle. Its value at zero is
\(\log R(D)-\log|\psi'(0)|\ge0\) by the minimum principle. This proves
\eqref{eq:inner-radius}.

\subsection{The Dirichlet test}\label{sec:gain}

\begin{prop}[Global loss of radius]\label{prop:loss}
Let \(f\) be linearizable at zero, in the coordinate of
Section~\ref{sec:bounded}. There are constants \(c,C>0\) depending on
\(f\) such that, for \(q=q_n\) and \(Q=q_{n+1}\),
\begin{equation}\label{eq:loss}
             \log\frac{R_M(q)}{R_M(2Q)}
                 \ge c\,\frac{\log Q}{q}-Cq^{-1/20}
\end{equation}
for all sufficiently large \(n\).
\end{prop}

\begin{proof}
If \(\log Q<\sqrt q\), then \((\log Q)/q<q^{-1/2}\), so
\eqref{eq:loss} follows from monotonicity. Suppose henceforth that
\(\log Q\ge\sqrt q\), so that the construction above applies.

Use the marks \(E\), exceptional set \(P\) and defect \(\Def\) of
Section~\ref{sec:marks} for \(F=f^q\). Let \(u\) be the cutoff of
Proposition~\ref{energy} with height \(\ell=L/100\), and put
\(\delta=e^{-L/20}\). We will use \(u/\ell\) to compare \(D\) with
the component \(U_q\) of \(\U_q\) containing zero.

\paragraph{Where the cutoff has full height.}
Let \(z\in D\) be outside the disks \(B(a,2\delta)\), \(a\in E\).
By \eqref{full}, \(y=F(z)\) satisfies \(\delta\le r(y)\le|y|\le M\).
Cauchy's estimates for \(F-\id\) on \(B(z,\omega)\) give
\[
     |F'(z)-1|+|F''(z)|\le C\omega^{-2}e^{-L/2}\le e^{-L/3}
\]
by \eqref{eq:neighborhood}. The inverse branch \(g\) in \eqref{jet} has
\(g'(y)=1/F'(z)\) and \(g''(y)=-F''(z)/F'(z)^3\). Thus
\[
 \Def(z)\le C\bigl(\delta^{-1}e^{-L/2}+(1+M)e^{-L/3}\bigr)
              \le e^{-A_0-\ell-1},
\]
and \(u(z)=\ell\).

\paragraph{The exceptional disks.}
Whenever \(B(a,2\delta)\) meets \(D\), the larger closed disk
\(\overline B(a,\sqrt\delta)\) lies in \(\U_q\) by
\eqref{eq:neighborhood}, since \(3\sqrt\delta<\omega\).
Let \(w_a\) be one on \(B(a,2\delta)\), zero outside
\(B(a,\sqrt\delta)\), and linear in \(\log|z-a|\) in between.
Its energy is \(2\pi/\log(\sqrt\delta/(2\delta))=O(1/L)\).
The maximum \(w\) of \(u/\ell\) and these functions is one almost
everywhere on \(D\). Its gradient agrees almost everywhere with that
of one of the functions. By Proposition~\ref{energy}\ref{it:energy},
\[
        \int_\C|\nabla w|^2\dd A
          \le \ell^{-2}\int_\C|\nabla u|^2\dd A+C\,\#E/L\le C'q/L .
\]

\paragraph{Support.}
If \(z\notin P\) and \(u(z)>0\), then
\(|F(z)-z|\le e^{-A_0}r(F(z))\le e^{-A_0}|F(z)|\).
Here \(e^{-A_0}<1/2\). Lemma~\ref{lem:excursion} gives
\[
 |f^j(z)|\le M/2\quad(0\le j<q),\qquad
 |F(z)|\le\frac{M}{2(1-e^{-A_0})}<M .
\]
These bounds persist on the closure off \(P\) by continuity.
It follows that \(w\) has compact support and that the part \(P'\) of
its support outside \(\U_q\) is compact and countable. It is disjoint
from \(\overline D\). Take the functions \(\eta_j\) of
Lemma~\ref{lem:countable} for \(P'\). For large \(j\), the function \(\eta_j w\) has compact support in \(\U_q\) and satisfies \(\eta_j w \equiv 1\)
a.e.\ on \(D\).
Its energy is at most \(C'q/L+o(1)\) as \(j\to\infty\), by the triangle
inequality in \(L^2\).

Restrict to \(U_q\), which contains \(D\). Applying
\eqref{eq:green-dual} and letting \(j\to\infty\), we obtain
\[
 \log\frac{R_M(q)}{R(D)}\ge c\,\frac{L}{q}.
\]
Together with \eqref{eq:inner-radius} and
\(-\log(1-7\sigma)\le C\sigma\), this gives \eqref{eq:loss}.
\end{proof}

\subsection{Proof of Theorem~\ref{thm:brjuno}}\label{sec:loss}

\begin{proof}
If \(\alpha\in\mathcal B\), Theorem~\ref{thm:local} applied to the first
return map gives a Siegel cycle. Conversely, suppose that we have a
Siegel cycle. Put \(a_n=\log R_M(q_n)\) and
\(t_n=a_n+a_{n+1}+a_{n+2}\). Since \(q_{n+3}\ge2q_{n+1}\),
monotonicity gives
\[
 \log\frac{R_M(q_n)}{R_M(2q_{n+1})}
 \le a_n-a_{n+3}=t_n-t_{n+1}.
\]
By \eqref{eq:fixed-bounds}, \(3\log R(D_1)\le t_n\le3\log M\).
Thus the sum of these losses is at most \(3\log(M/R(D_1))\).
Now \eqref{eq:loss} and \(\sum_n q_n^{-1/20}<\infty\) give
\(B(\alpha)<\infty\).
\end{proof}

The constants in \eqref{eq:loss}, the coordinate and the disk \(M\D\)
depend on a linearization disk of \(f\). Thus this argument gives no
uniform upper bound for the size of a Siegel disk in terms of \(B(\alpha)\).

This completes the proof of Theorem~\ref{thm:brjuno} for rational maps.

\section{Extension to the Speiser class}\label{sec:green-general}

To complete the proof of Theorem~\ref{thm:brjuno} for the Speiser class,
it remains to establish the approximate conjugacy of Lemma~\ref{cont}.

Let \(f\) be the first return map of a Siegel cycle of a map in
\(\Speiser\). We retain the notation of Section~\ref{sec:polynomial} and
take \(n\) sufficiently large with \eqref{eq:close-return}.
Put \(Y_0(w)=T(\lambda w)\).
We know the approximate equation \(f(T(w))\approx Y_0(w)\) near zero
by \eqref{eq:germ-error}. To continue it we lift the polynomial \(Y_0\)
through \(f\) and compare the lift with \(T\). This lets us work with
holomorphic functions before we know that \(f\) is defined at \(T(w)\).

\subsection{Paths avoiding the marked values}\label{sec:chains}

\paragraph{A uniform bound.}
We first replace the bound \(M/\sigma\) for \(|T|\) in
\eqref{eq:T-bounds} by a constant. For an integer \(p\ge1\) apply
\eqref{eq:projection} with \(m=Q\) to \(\psi(z)=z^p\). Since
\(|f^j|<M\) on \(U_N\) for \(j\le N\), the argument for \eqref{coefs}
shows that the Taylor coefficients of \(H(Rw)^p\) through degree \(Q\)
have modulus at most \(M^p\). Let \(P\) be the Taylor polynomial of \(H(Rw)^p\) of degree
\(Q\). On \(\Delta_1\) we have \(|P|\le M^p/\sigma\) and
\(|T^p-P|\le2(M/\sigma)^p\). Since \(T^p-P=O(w^{Q+1})\), Schwarz's lemma
gives
\[
      |T^p-P|\le2(M/\sigma)^pe^{-Q\sigma}\qquad\text{on }\Delta_2 .
\]
For \(p=q\) the right-hand side is less than \(M^q\), since
\(Q\ge e^{\sqrt q}\). Hence \(|T|^q\le(1+1/\sigma)M^q\) on \(\Delta_2\),
and taking roots we obtain
\begin{equation}\label{eq:T-uniform}
                     |T|\le2M\qquad\text{on }\Delta_2 .
\end{equation}
Since \(|\lambda|=1\), the same bound holds for \(Y_0\).

\paragraph{Preimages of the marked values.}
Let \(S\) consist of zero, \(a_\infty=f(\infty)\) and all the finite
singular values of \(f\). In contrast to the set \(E\) for \(f^q\), this
set is fixed. Choose a small \(w_*\ne0\) in the disk of
\eqref{eq:germ-error} so that \(Y_0(w_*)\) stays a fixed positive
distance from \(S\). This is possible since \(H'(0)=1\) and \(R\) lies
between fixed positive bounds.

For \(a\in S\), the Poisson--Jensen formula on \(\Delta_2\) at \(w_*\)
and \eqref{eq:T-uniform} give
\[
              \sum_\zeta G_{\Delta_2}(\zeta,w_*)\le C,
\]
where the sum is over the zeros of \(Y_0-a\), with multiplicities.
Each zero in \(\Delta_3\) contributes at least \(c\sigma\), by the
formula for the Green function of a disk. Thus the set
\(Z=Y_0^{-1}(S)\cap\Delta_3\) has at most \(C/\sigma\) points.

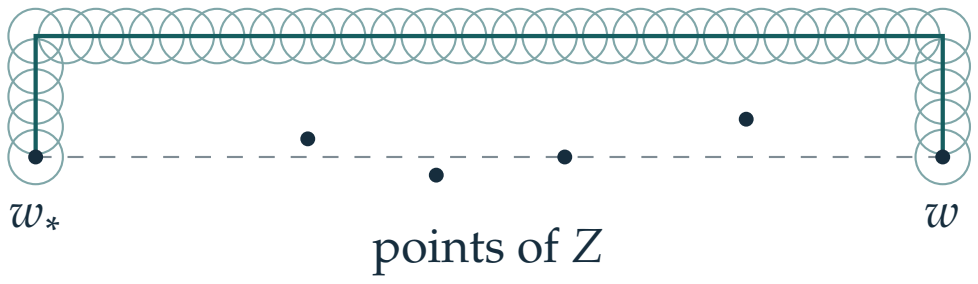
\begin{figure}[htbp]
\centering
\begin{tikzpicture}[font=\footnotesize,ink]
 \draw[ink!55,dashed] (-3,0)--(3,0);
 \foreach \x in {-3,-2.8,...,3}{\draw[accent!55,thin] (\x,.8) circle (.18);}
 \foreach \x in {-3,3}{\foreach \y in {0,.2,.4,.6}
   {\draw[accent!55,thin] (\x,\y) circle (.18);}}
 \draw[accent,thick] (-3,0)--(-3,.8)--(3,.8)--(3,0);
 \foreach \p in {(-3,0),(3,0),(-1.2,.12),(-.35,-.12),(.5,0),(1.7,.25)}
   {\fill[ink] \p circle (1.4pt);}
 \node[below=5pt] at (-3,0) {\(w_*\)};
 \node[below=5pt] at (3,0) {\(w\)};
 \node[below=6pt] at (0,-.12) {points of \(Z\)};
\end{tikzpicture}
\caption{Translating the segment to avoid \(Z\). The disks along the
three segments are drawn schematically.}\label{fig:chain}
\end{figure}

\paragraph{The path.}
Put \(\eta=\sigma^4\) and \(\tau=\sigma^6\).
We have \(\dist(w_*,Z)\ge\eta\) by the uniform estimates near zero.
For \(w\in\Delta_4\) with \(\dist(w,Z)\ge\eta\), translate the segment
from \(w_*\) to \(w\) perpendicularly by at most \(\eta/2\).
We can keep the translated line at distance at least \(8\tau\) from
\(Z\), since the forbidden translations have total length at most
\(16\tau\,\#Z=O(\sigma^5)<\eta\). Join the translated endpoints to the
original ones by segments. Both stay at distance at least \(\eta/2\) from
\(Z\). The path has bounded length. For \(w=w_*\) take the constant path.
Subdivision gives \(w_*=w_0,\ldots,w_\ell=w\) with
\begin{equation}\label{eq:chain-length}
       |w_{j+1}-w_j|\le\tau,\qquad
       \ell=O(\sigma^{-6})=O(q^{3/10})=o(\log Q).
\end{equation}
The disks \(B_j=B(w_j,8\tau)\) lie in \(\Delta_3\), since
\(\eta/2+8\tau<\sigma\), and \(Y_0(B_j)\) avoids \(S\). Since \(f\) is a
covering over \(\C\setminus S\), on each \(B_j\) there is a holomorphic
lift \(X_j\) with \(f\circ X_j=Y_0\).
Start with the local inverse fixing zero and choose each successive
lift to agree with the preceding one at \(w_j\). They agree throughout
the overlap by uniqueness of lifts. All lifts are finite since
\(a_\infty\in S\) (Figure~\ref{fig:chain}).

\subsection{Comparison with the lift}\label{sec:lift}

\begin{lemma}[Estimate away from the marked preimages]\label{lem:offholes}
Let \(f\), \(T\) and \(\Delta_j\) be as in Lemma~\ref{cont}, where \(f\)
is the first return map of a Siegel cycle of a map in \(\Speiser\). Put
\(Y_0(w)=T(\lambda w)\) and \(Z=Y_0^{-1}(S)\cap\Delta_3\), where \(S\)
consists of zero, \(f(\infty)\) and the finite singular values of \(f\).
For all sufficiently large \(n\) with \(\log Q\ge\sqrt q\) the following
holds. If \(w\in\Delta_4\) and \(\dist(w,Z)\ge\sigma^4\), then \(f\) is
defined and finite at \(T(w)\), and
\[
       |f(T(w))-Y_0(w)|\le e^{-Q^{1/3}},\qquad
       \dist(Y_0(w),S)\ge e^{-Q^{1/10}} .
\]
\end{lemma}

\begin{proof}
Let \(w_0,\ldots,w_\ell=w\) be the chain and \(X_0,\ldots,X_\ell\) the lifts
constructed in Section~\ref{sec:chains}.
We need an upper bound for the lifts along the chain and a disk about
the last lifted point on which \(f\) is bounded. We obtain both by
Harnack's inequality.

\paragraph{Values omitted by the lifts.}
Let \(A\) consist of the points where \(f\) is undefined and the points
where \(|f|\ge4M\). Since \(f(0)=0\) and \(|f|<M\) on \(\{|z|>M/2\}\) by
\eqref{eq:coordinate}, \(A\) is a fixed compact subset of
\(\C\setminus\{0\}\). By \eqref{eq:T-uniform} each \(X_j\) omits \(A\).
Consider the functions on \(B_j\)
\[
            Y_0-a\quad(a\in S),\qquad
            (X_j-b)(Y_0-a_\infty)\quad(b\in A).
\]
They have no zeros, and all have modulus at most \(C\).
Indeed, for large \(|x|\) we have
\(|x|\,|f(x)-a_\infty|\le C\) by holomorphy at infinity.
This controls the product when \(|X_j|\) is large, and otherwise we
use \eqref{eq:T-uniform}. At \(w_*\) the moduli are bounded below by a
fixed positive constant, since \(X_0(w_*)\) lies in a small neighborhood
of zero disjoint from \(A\).

For any of these functions \(h_j\), apply Harnack's inequality to
\(\log(2C/|h_j|)\). On the concentric disk of radius \(4\tau\)
this is at most three times its value at \(w_j\). Consecutive functions
agree on overlaps, so on all these smaller disks the bound is
\(3^{\ell+1}O(1)\le Q^{1/10}\) by \eqref{eq:chain-length}.
Thus \(|h_j|\ge e^{-Q^{1/10}}\). Taking \(a=a_\infty\) in the first
family and using the estimate at infinity gives the first bound below.
Dividing the second family by \(Y_0-a_\infty\) gives the second bound.
\[
   |X_j|\le e^{2Q^{1/10}},\qquad
   \dist(X_j,A)\ge e^{-2Q^{1/10}}\qquad\text{on }B(w_j,4\tau).
\]

\paragraph{Three circles.}
On \(B(w_0,\tau)\) we have \(|X_0-T|\le e^{-cQ}\) by
\eqref{eq:germ-error} and regularity of the local inverse.
On every \(B(w_j,4\tau)\) the difference is bounded by
\(M_*=\exp(3Q^{1/10})\). Put
\[
                  e_j=M_*^{-1}\sup_{B(w_j,\tau)}|X_j-T|.
\]
Since \(B(w_{j+1},\tau)\subset B(w_j,2\tau)\), Hadamard's three-circles
theorem with radii \(\tau,2\tau,4\tau\) gives \(e_{j+1}\le e_j^{1/2}\).
In particular, by \eqref{eq:chain-length},
\[
           |X_\ell(w)-T(w)|\le M_*\exp(-cQ2^{-\ell})\le e^{-Q^{1/2}}.
\]
The disk about \(X_\ell(w)\) of radius \(\exp(-2Q^{1/10})\) misses \(A\).
On it \(f\) is holomorphic and bounded by \(4M\), and \(T(w)\)
lies in the concentric disk of half the radius. Cauchy's estimate gives
\[
 |f(T(w))-Y_0(w)|=|f(T(w))-f(X_\ell(w))|
         \le C\exp(2Q^{1/10}-Q^{1/2})\le e^{-Q^{1/3}} .
\]
This conclusion is independent of the path chosen to reach \(w\).
\end{proof}

\subsection{Filling a disk about each remaining point}\label{sec:holes}

\begin{proof}[Proof of Lemma~\ref{cont} for the Speiser class]
It remains to treat \(w\in\Delta_5\) with \(\dist(w,Z)<\eta=\sigma^4\).
Choose \(r\) among \((2j+1)\eta\), \(0\le j\le\#Z\), so that
\(\partial B_*\) for \(B_*=B(w,r)\) stays at distance at least
\(\eta\) from \(Z\). Each \(z\in Z\) rules out at most one radius,
since it excludes only \(|r-|z-w||<\eta\).
Then \(r=O(\sigma^3)\), so \(\overline B_*\subset\Delta_4\).
For some \(z\in B_*\cap Z\) put \(a=Y_0(z)\). By \eqref{eq:T-uniform} and
Cauchy's estimate \(|Y_0'|\le M/\sigma\) on \(\Delta_4\), so
\(|Y_0-a|=O(\sigma^2)\) throughout \(\overline B_*\).
By Lemma~\ref{lem:offholes}, on \(\partial B_*\) we have
\[
          |f(T)-Y_0|\le e^{-Q^{1/3}}<e^{-Q^{1/10}}\le|Y_0-a|.
\]
Thus \(f(T)\) maps the boundary into \(0<|y-a|<\sigma\).
Fix \(K>2M\) such that \(f\) takes no value in \(S\) for
\(K\le|x|<\infty\). This is possible since \(f\) is injective near
infinity and \(a_\infty\) has a positive distance from the other points of
\(S\). For large \(n\) the punctured disk misses both \(S\) and the image
of the circle \(|x|=K\).

\paragraph{Contracting the boundary loop.}
Write \(u(t)=T(w+re^{it})\), \(0\le t\le2\pi\), and choose a continuous
logarithm \(k(t)\) of \((f(u(t))-a)/\sigma\). Lift
\(\zeta\mapsto a+\sigma e^\zeta\) on the left half-plane through \(f\)
to a map \(G\) with \(G(k(0))=u(0)\). By uniqueness of lifts,
\(G(k(t))=u(t)\). Since \(|u(0)|\le2M<K\) and \(G\) omits the circle
\(|x|=K\), we have \(|G|<K\).

Let \(\Omega\) be the open set of finite points where \(f\) is defined
and finite. If \(k\) is closed, contracting it in the half-plane
and composing with \(G\) contracts \(u\) in \(\Omega\). Otherwise
\(k(2\pi)-k(0)=2\pi i h\) for a nonzero integer \(h\).
Since \(u\) is closed, uniqueness of lifts gives \(G\) period
\(2\pi i d\), where \(d=|h|\). Thus \(U(e^\zeta)=G(d\zeta)\)
defines a bounded holomorphic map on the punctured unit disk.
Extend it across zero. Since \(f(U(v))=a+\sigma v^d\) for \(v\ne0\),
openness of \(U\) gives \(f(x)\to a\) as \(x\to U(0)\) (apply
openness on arbitrarily small disks about zero).
By Lemma~\ref{lem:iterates}\ref{it:nolimit}, \(U(0)\in \Omega\).
Now \(u(t)=U(e^{k(t)/d})\) contracts in \(\Omega\) since the parameter
loop is closed in \(\D\).

In either case \(u\) has winding number zero about every \(b\notin \Omega\)
in the plane. The argument principle for \(T-b\) gives \(T(B_*)\subset \Omega\).
Hence \(f(T)-Y_0\) is holomorphic throughout \(B_*\), and the maximum
principle extends the boundary estimate to the interior.
\end{proof}

This finishes the proof of Proposition~\ref{prop:loss} and hence of
Theorem~\ref{thm:brjuno}.

\section{Small cycles}\label{sec:area-cycles}

We first prove P\'erez-Marco's theorem for holomorphic germs, including
the bound for the multipliers. This uses only the results of
Section~\ref{sec:sufficiency}. The rest of the section contains the proof
of Theorem~\ref{thm:main}. In Section~\ref{sec:large-quotients}
we use the energy estimate from Section~\ref{sec:energy} to find a cycle of
period \(q_n\) close to zero whenever \(\log q_{n+1}\) is large compared to
\(q_n\log q_n\). In Section~\ref{sec:reduction} we reduce the theorem to
this case, using the results for germs.

\subsection{Small cycles for holomorphic germs}\label{sec:local-cycles}

We prove Theorem~\ref{thm:perez-marco}, P\'erez-Marco's small-cycles
theorem, using ordinary convergents and the same orbit domains as in the
proof of Theorem~\ref{thm:local}. For the original proof see
\cite[Section~III.2, pp.~601--603]{PerezMarco}.
When a renormalized lift \(F\) has no fixed point, P\'erez-Marco
takes a holomorphic logarithm of \(F(z)-z\). This reduces the
logarithmic loss to a double-logarithmic one
\cite[Proposition~III.2.1, pp.~601--602]{PerezMarco}.

Here we apply this idea directly to the return quotient
\(\Xi(w)=(G^q(w)-w)/w\), without renormalization or a change of rotation
number. In the averaged coordinate of Lemma~\ref{lem:average} with
\(m=q\), we have \(\Xi(w)-\Xi(0)=O(w^q)\).
On a disk about zero where \(\Xi\) does not vanish, a logarithm of \(\Xi\)
has the same order of contact with its constant term. Applying Schwarz's
lemma at order \(q\) gives the factor \(1/q\) in the loss of logarithmic
radius. We also use this estimate to bound the multiplier of the cycle
corresponding to a zero of least modulus.

\begin{lemma}[The first zero]\label{lem:first-zero}
Suppose that \(\Xi\) is holomorphic on \(\rho'\D\), with
\[
       |\Xi|\le3,\qquad 0<|\Xi(0)|\le 8/Q,\qquad
       \Xi(w)-\Xi(0)=O(w^q).
\]
Let \(w_0\) be a zero of least modulus and \(s=|w_0|\).
For \(0<\eta\le2\) we have
\[
    s\le\rho' e^{-16/(q\eta)}
     \quad\Longrightarrow\quad
    |w_0\Xi'(w_0)|\le16q\,Q^{-1+\eta}.
\]
\end{lemma}

\begin{proof}
First suppose that \(\Xi\) has no zero in \(a\D\) and \(|\Xi|<B\)
there. Choose a holomorphic logarithm \(h=\log(B/\Xi)\) on \(a\D\).
Since \(\Re h>0\), the function
\[
               \frac{h(w)-h(0)}{h(w)+\overline{h(0)}}
\]
maps \(a\D\) into \(\D\) and vanishes to order at least \(q\).
Schwarz's lemma gives
\begin{equation}\label{eq:flat-log}
    |h(w)-h(0)|\le\frac{2x}{1-x}\log\frac{B}{|\Xi(0)|},
                     \qquad x=(|w|/a)^q .
\end{equation}

Now assume \(s\le\rho' e^{-16/(q\eta)}\) and put
\[
       u=8^{-1/q}s,\qquad v=3^{1/q}s,\qquad
       M=\max_{|w|\le v}|\Xi(w)|.
\]
Then \(u<s<v<\rho'\). The point is to use \(2M\) as the bound
\(B\) in \eqref{eq:flat-log}, with \(a=s\). On \(|w|\le u\) we have
\(x\le1/8\), so \(\Re h(w)\ge\tfrac12\Re h(0)\) and
\[
                    |\Xi(w)|\le(2M|\Xi(0)|)^{1/2}
                                  \le(16M/Q)^{1/2}.
\]
By Hadamard's three-circles theorem, using \(16\) as an upper
bound at the outer radius \(\rho'\) by passage to the limit,
\[
     M\le(16M/Q)^{(1-t)/2}16^t,\qquad
     t=\frac{\log(v/u)}{\log(\rho'/u)}
       =\frac{\log24}{q\log(\rho'/s)+\log8}\le\eta/2 .
\]
Solving for \(M\) gives \(M\le16Q^{-(1-t)/(1+t)}\le16Q^{-1+\eta}\).
Since \((1+1/q)^q<3\), the circle about \(w_0\) of radius \(s/q\)
lies in \(v\D\). Cauchy's estimate gives \(|w_0\Xi'(w_0)|\le qM\).
\end{proof}

In the rest of this subsection \(f\) is a general holomorphic germ, as in
Section~\ref{sec:sufficiency}. Suppose that \(f\) is univalent on \(r\D\),
with \(f(0)=0\) and \(f'(0)=\lambda=e^{2\pi i\alpha}\). Recall that
\(R_r(N)\) is the conformal radius at zero of the component \(U_N(r)\) of
the set of points that stay in \(r\D\) through time \(N\). For \(r=1\) we
write \(U_N\) and \(R_N\). If \(N\delta^2\) is sufficiently large, then by
Section~\ref{sec:near-rotation} there is an index \(k\le N\) such that the
Riemann map \(\psi\colon\D\to U_{k-1}\) with \(\psi'(0)=R_{k-1}\)
conjugates \(f\) to a map \(g\) satisfying \eqref{eq:near-rotation}.

Let \(I_r\) be the set of
indices \(n\ge0\) for which \(r\D\) contains a nonzero cycle of \(f\)
of exact period \(q_n\) and rotation number \(p_n/q_n\). We use the
branch of \(\arg(f(z)/z)/(2\pi)\) equal to \(\alpha\) at zero. It is
defined on \(r\D\) by univalence.

\begin{prop}[Loss in the absence of a cycle]\label{prop:pm-loss}
Let \(0<\eta\le2\). Suppose that \(r\D\) contains no such cycle
of period \(q=q_n\) with multiplier \(\mu\) satisfying
\(|\mu-1|\le16q\,Q^{-1+\eta}\). Then
\begin{equation}\label{eq:pm-loss}
       \log\frac{R_r(q)}{R_r(Q)}
       \le \frac{16}{q\eta}+\frac{\log^+\!\log Q}{q}+C2^{-n/16}
\end{equation}
with a universal constant \(C\) and \(\log^+0=0\).
\end{prop}

\begin{proof}
Take \(r=1\) by dilation. We may assume \(Q\ge2\), since the loss
is zero if \(q=Q=1\). With \(\delta=2^{-n/16}/100\) and
\(N=\lceil Kq/\delta^2\rceil\), Proposition~\ref{prop:local-loss} gives
\(\log(R_q/R_N)\le C\delta\) since \((n+1)/q=O(\delta)\).
Take \(k,\psi,g\) as in \eqref{eq:near-rotation} and apply
Lemma~\ref{lem:average} with \(m=q\). Then
\(\Phi'(0)=R_{k-1}\ge R_N\). On \(\rho\D\) we have
\[
   G(w)=\lambda w+O(w^{q+1}),\qquad
   |G(w)-\lambda w|
   \le\frac{C_0}{N\delta}\left(\frac{|w|}{\rho}\right)^{q+1}
   \le\frac{\delta}{q}|w|,
\]
taking \(K\) sufficiently large.

Put \(\rho'=\rho e^{-\delta}\). Since
\((1+\delta/q)^q\le e^\delta\), all iterates through time \(q\)
of points in \(\rho'\D\) lie in \(\rho\D\).
Any nonzero \(w\in\rho'\D\) with \(G^q(w)=w\) gives a cycle
of \(f\) with the required period and rotation number. Indeed,
write \(\theta_f\) and \(\theta_G\) for the arguments in turns of
\(f(z)/z\) and \(G(z)/z\) through \(\alpha\). Choose a continuous
argument \(\chi\) of \(\Phi(z)/z\) in turns on the simply connected
domain \(V\). On \(\rho\D\),
\[
      \theta_G=\theta_f\circ\Phi+\chi-\chi\circ G,
\]
since both sides agree at zero and differ by an integer.
Thus the two angular sums agree over the \(q\) steps. The ratio
\(G(w)/(\lambda w)\) lies within \(\delta/q\) of one. Its logarithm
vanishing at zero has modulus at most \(2\delta/q\), giving
\(|\theta_G-\alpha|\le\delta/q\) on \(\rho\D\).
The sum is therefore an integer within \(\delta+1/Q<1\) of \(p_n\),
hence equals \(p_n\). The number of repetitions of the least period
divides both \(p_n\) and \(q\), so the period is \(q\).

Consider the holomorphic function
\[
       \Xi(w)=\frac{G^q(w)-w}{w},\qquad \Xi(0)=\lambda^q-1.
\]
On \(\rho'\D\) we have \(|\Xi|\le1+e^\delta<3\) and
\(\Xi(w)-\Xi(0)=O(w^q)\). By \eqref{eq:best-approximation},
\(2/Q\le |\Xi(0)|\le2\pi/Q\). For \(n=0\) the same bounds follow
from \(1/(Q+1)<\alpha-p_0<1/Q\) and \(Q\ge2\).
At a zero \(w\) of \(\Xi\), the multiplier of the image cycle is
\(\mu=(G^q)'(w)=1+w\Xi'(w)\). By Lemma~\ref{lem:first-zero} and the
hypothesis of the proposition, \(\Xi\) has no zero in \(\tau\D\), where
\[
                 \tau=\rho' e^{-16/(q\eta)}.
\]

Apply \eqref{eq:flat-log} with \(a=\tau\) and \(B=4\). Put
\(b=q^{-1}\log(2\log(2Q))\). For \(|w|<\tau e^{-b}\)
we have \(x\le1/(2\log(2Q))<1/2\), so \(|h(w)-h(0)|\le2\).
Consequently
\[
            |G^q(w)-w|\le C_1|w|/Q,\qquad C_1=2\pi e^2 .
\]

Start in \(\tau e^{-b-C_1/q}\D\). At the beginning of every
block of \(q\) steps through time \(Q\) we are in
\(\tau e^{-b}\D\), since
\((1+C_1/Q)^{\lfloor Q/q\rfloor}\le e^{C_1/q}\).
All intermediate iterates, including the last incomplete block,
stay in \(\rho\D\). Lifting by \(\Phi\) gives
\[
                 R_Q\ge R_N\tau e^{-b-C_1/q}.
\]
Since \(-\log\rho'=O(\delta)\) and
\(b\le(\log^+\!\log Q+C)/q\), this proves \eqref{eq:pm-loss}.
\end{proof}

\paragraph{Returns at the scale \(1/q\).}
Write \(J(q)=\log\log(16q)\). Let \(I_r^*\subset I_r\)
consist of the indices \(n\) for which the cycle can be chosen with
\(|\mu-1|\le16q\,Q^{-1+J(q)/q}\), where \(q=q_n\) and \(Q=q_{n+1}\).
A single return close to zero already produces such a cycle. We will use
this in Section~\ref{sec:reduction}.

\begin{lemma}[Return criterion]\label{lem:return}
Let \(f\) be univalent on \(r\D\) with \(f(0)=0\) and \(f'(0)=\lambda\).
There is a constant \(c>0\), depending on \(f\) and \(r\), such that for
all sufficiently large \(n\) and \(q=q_n\),
\begin{equation}\label{eq:disk-return}
   f^q(z)=z\quad\text{for some }0<|z|<c/q
                 \quad\Longrightarrow\quad n\in I_r^* .
\end{equation}
\end{lemma}

\begin{proof}
Take \(r=1\) by dilation. Let \(\delta=1/100\),
\(N=\lceil Kq/\delta^2\rceil\) and \(\psi(w)=aw/q\) for a small fixed
\(a>0\). Since \(f(z)=\lambda z+O(z^2)\), the map
\(g=\psi^{-1}\circ f\circ\psi\) differs from \(\lambda w\) by
\(O(a/q)\) on \(\D\). Taking \(a\) small gives \eqref{eq:near-rotation},
so we can apply Lemma~\ref{lem:average} with \(m=q\). Define \(\rho'\)
and \(\Xi\) as in the proof of Proposition~\ref{prop:pm-loss}. The bounds
for \(\Xi\) and the cycles of \(f\) given by its zeros carry over, since
there we used only the conclusions of Lemma~\ref{lem:average}.
Now \(\Phi'(0)=a/q\), and Koebe's quarter theorem gives
\(\Phi((\rho'/2)\D)\supset (a\rho'/(8q))\D\).
Thus, for \(c=a\rho'/8\), a return as in \eqref{eq:disk-return}
lifts to a nonzero fixed point of \(G^q\) in \((\rho'/2)\D\),
by injectivity of \(\Phi\). Since \(e^{-16/J(q)}\to1\),
Lemma~\ref{lem:first-zero} with \(\eta=J(q)/q\) applies to a zero
of least modulus of \(\Xi\), which gives \(n\in I_r^*\).
\end{proof}

\paragraph{Summing the losses.}
Put \(b_n=(\log Q)/q\) and \(d_n=16/J(q)\), the first term in
\eqref{eq:pm-loss} for \(\eta=J(q)/q\). With a universal constant \(C\)
we have
\begin{equation}\label{eq:truncated-sum}
                        \sum_n\min(b_n,d_n)\le C .
\end{equation}
Indeed, when \(J(Q)\le2J(q)\), we have
\(b_n\le(\log(16q))^2/q=O(q^{-1/2})\), with a universally bounded
sum by the growth of the denominators. Otherwise
\(d_n\le2(d_n-d_{n+1})\), and these differences telescope.

\begin{prop}[Conformal radius and missing cycles]\label{prop:mixed-radius}
Let \(f\) and \(r\) be as in Lemma~\ref{lem:return}. For \(I=I_r\) or
\(I=I_r^*\), put
\[
 B(I)=\sum_{n\in I}\frac{\log q_{n+1}}{q_n}
       +\sum_{\substack{n\ge0\\n\notin I}}
                          \frac{\log^+\!\log q_{n+1}}{q_n}.
\]
If \(B(I)<\infty\), there is a linearization domain
\(U\subset r\D\) of \(f\) with \(R(U)\ge cr\exp(-B(I))\), for a universal
constant \(c>0\). In particular, if \(r\D\) contains no nonzero cycle of
\(f\), then \(I_r=\varnothing\) and only the double logarithms occur in
\(B(I_r)\).
\end{prop}

\begin{proof}
For \(n\in I\) use \eqref{eq:local-loss} with \(T=Q\).
For \(n\notin I\) take the better of that estimate and
\eqref{eq:pm-loss} with \(\eta=J(q)/q\), which is at most \(2\)
since \(J(q)\le\log(16q)-1\le q+1\).
The extra cost is at most \(\min(b_n,d_n)\), apart from the
summable error \(C2^{-n/16}\). By \eqref{eq:truncated-sum} the total loss
is at most \(B(I)+C\), and the proof of
Theorem~\ref{thm:local} gives the assertion.
\end{proof}

\begin{corollary}[Small cycles]\label{cor:pm}
Let zero be a Cremer point of a holomorphic germ \(f\).
Suppose that for every sufficiently small \(r>0\),
\begin{equation}\label{eq:pm-missing}
        \sum_{\substack{n\ge1\\ n\notin I}}
                    \frac{\log^+\!\log q_{n+1}}{q_n}<\infty
\end{equation}
with \(I=I_r\). Then \(f\) has cycles shrinking to zero of exact
periods \(q_{n_j}\) and rotation numbers \(p_{n_j}/q_{n_j}\), for
strictly increasing indices satisfying \eqref{eq:selected-brjuno}.

If \eqref{eq:pm-missing} holds with \(I=I_r^*\), we can also
require \eqref{eq:small-multipliers}.
\end{corollary}
\begin{proof}
For every sufficiently small \(r>0\) the germ is univalent on
\(r\D\). Since zero is a Cremer point, \(B(I)=\infty\) by
Proposition~\ref{prop:mixed-radius}.
By \eqref{eq:pm-missing}, \(\sum_{n\in I} b_n=\infty\).
Discarding all indices with \(b_n<d_n\) leaves a divergent sum
by \eqref{eq:truncated-sum}.

Take a sequence of such radii decreasing to zero. At each radius
choose a finite set of the remaining indices in \(I\), all larger
than those previously chosen, whose terms sum to at least one.
For each index take a corresponding cycle in \(r\D\).
This gives the desired sequence, including both inequalities
in \eqref{eq:small-multipliers} when \(I=I_r^*\).
\end{proof}

\begin{proof}[Proof of Theorem~\ref{thm:perez-marco}]
Since \(\alpha\in\mathcal{PM}\), the series \eqref{eq:pm-missing}
converges for \(I=I_r^*\) and every sufficiently small \(r>0\). So the
theorem follows from Corollary~\ref{cor:pm}, and we can also require
\eqref{eq:small-multipliers}.
\end{proof}

Corollary~\ref{cor:pm} also applies to \(\alpha\notin\mathcal{PM}\) if the
series in \eqref{eq:perez-marco-condition} converges over the indices for
which a suitable cycle is missing. In Section~\ref{sec:reduction} we use
this to prove Theorem~\ref{thm:main}.

\subsection{Local estimates for small cycles}\label{sec:local}

All three proofs of Theorem~\ref{thm:main} use the following elementary
estimates.

\begin{lemma}\label{lem:local}
Let \(f(z)=\lambda z+O(z^2)\) be a holomorphic germ. There are constants
\(c,C>0\) such that the following holds for all sufficiently large \(n\),
with \(r=c/q_n^2\).
\begin{properties}
  \item\label{it:orbit} If \(|z|\le4r\) and \(0\le j\le q_n\), then
  \(|f^j(z)|\le2|z|\) and \(|f^j(z)-\lambda^jz|\le Cj|z|^2\).
  \item\label{it:period} If \(f^{q_n}\) has a fixed point \(z\ne0\) in
  \(4r\D\), then the orbit of \(z\) is a cycle of exact period \(q_n\) in
  \(8r\D\).
  \item\label{it:harnack} If \(f^{q_n}\) has no such fixed point, then
  \(|f^{q_n}(z)-z|\le Cq_{n+1}^{-1/3}|z|\) for \(|z|\le2r\).
\end{properties}
\end{lemma}

\begin{proof}
Choose \(M\ge1\) with \(|f(z)-\lambda z|\le M|z|^2\) on a neighborhood of
zero, and let \(c<1/(16M)\).

\ref{it:orbit} Suppose that \(|f^i(z)|\le2|z|\) for all \(i<j\). Then
\[
 |f^j(z)-\lambda^jz|
   \le\sum_{i<j}|f(f^i(z))-\lambda f^i(z)|\le4Mj|z|^2 .
\]
Since \(j\le q_n\) and \(|z|\le4c/q_n^2\), the right-hand side is at most
\(|z|\). So \(|f^j(z)|\le2|z|\), and the claim follows by induction.

\ref{it:period} Suppose that \(f^j(z)=z\) for some \(1\le j<q_n\). By
\ref{it:orbit} we have \(|\lambda^j-1|\le4Mj|z|<16Mc/q_n<1/q_n\). But
\(|\lambda^j-1|\ge4\|j\alpha\|>2/q_n\) by \eqref{eq:best-approximation}.
So the period of \(z\) is \(q_n\), and the cycle is contained in \(8r\D\)
by \ref{it:orbit}.

\ref{it:harnack} The function \(\Xi(z)=(f^{q_n}(z)-z)/z\) extends across
zero with \(\Xi(0)=\lambda^{q_n}-1\ne0\). By hypothesis it does not vanish
in \(4r\D\), and \(|\Xi|\le3\) by \ref{it:orbit}. Thus
\(\log(4/|\Xi|)\) is a positive harmonic function on \(4r\D\). By
Harnack's inequality it is at least \(\frac13\log(4/|\Xi(0)|)\) on
\(2r\D\), so
\[
 |\Xi(z)|\le4\left(\frac{|\lambda^{q_n}-1|}4\right)^{1/3}
          \le Cq_{n+1}^{-1/3}\qquad(|z|\le2r).\qedhere
\]
\end{proof}

\subsection{A criterion for large partial quotients}\label{sec:large-quotients}

For quadratic polynomials there are small cycles if
\(\limsup_n(\log q_{n+1})/q_n>0\) by a theorem of Ch\'eritat
\cite[Theorem~1.1]{CheritatExplosion}. The stronger hypothesis below gives a
period and a radius for each index that satisfies it.

\begin{prop}\label{prop:area-cycles}
Let \(f\) be the first return map of an irrationally indifferent cycle of a map
in \(\mathcal R\cup\Speiser\). There is a constant \(C_f>0\) such that, for
every sufficiently large \(n\) with
\[
                  \log q_{n+1}>C_fq_n\log q_n,
\]
the map \(f\) has a cycle of exact period \(q_n\) in
\(\{|z|<C_fq_n^{-2}\}\).
\end{prop}

\begin{remark}
The factor \(\log q_n\) is necessary. In
Proposition~\ref{prop:threshold-sharpness} we construct a quadratic polynomial
for which \((\log q_{n+1})/q_n\to\infty\) along a subsequence on which
\(f^{q_n}\) has no fixed point with \(0<|z|\le q_n^{-3/2}\).
\end{remark}

\begin{proof}[Proof of Proposition~\ref{prop:area-cycles}]
Write \(q=q_n\), \(Q=q_{n+1}\) and \(F=f^q\), and use the notation of
Section~\ref{sec:marks} for \(F\). Let \(t=c/q^2\) be the
radius \(r\) in Lemma~\ref{lem:local}. Suppose that \(F\) has no fixed point
in \(4t\D\) other than zero. We will show that \(\log Q\le Cq\log q\) with a
constant that depends only on \(f\). Then the proposition follows from
Lemma~\ref{lem:local}\ref{it:period}.

We may assume that \(\log Q\ge q\log q\). By
Lemma~\ref{lem:local}\ref{it:harnack} and Cauchy's estimates,
\[
   t^{-1}|F(z)-z|+|F'(z)-1|+t|F''(z)|\le CQ^{-1/3}\qquad(|z|\le t).
\]
Let \(u\) be the function in Proposition~\ref{energy} with
\(\ell=(\log Q)/10\), and put \(w=u/\ell\). Since \(\#E=O(q)\), we have
\[
                  \int_\C|\nabla w|^2\dd A\le\frac{Cq}{\log Q}.
\]
We will find a disk on which \(w=1\) and a set of fixed positive area on which
\(w=0\), and compare.

\paragraph{A disk on which \(w=1\).}
Put \(\rho=t/(10(\#E+1))\). The disks of radius \(3\rho\) about the
points of \(E\) do not cover \(\frac t2\D\), because their total area is too
small. So there is a disk \(B(z_0,\rho)\subset t\D\) at distance at least
\(2\rho\) from \(E\). On this disk \(|F(z)-z|\le CtQ^{-1/3}\), which is
much smaller than \(\rho\). So \(y=F(z)\) satisfies
\(\rho\le r(y)\le|y|\le2t\). The inverse branch \(g\) in \eqref{jet} has
\(g'(y)=1/F'(z)\) and \(g''(y)=-F''(z)/F'(z)^3\). Therefore
\[
 \Def(z)\le C\,\frac t\rho\,Q^{-1/3}\le Cq\,Q^{-1/3}
          \le e^{-A_0-\ell-1}
\]
for large \(q\), and \(w=1\) on \(B(z_0,\rho)\).

\paragraph{A set of fixed area on which \(w=0\).}
By Lemma~\ref{lem:iterates}\ref{it:two} we can fix a disk \(V\), independent
of \(q\), such that \(f\) has two finite inverse branches \(g_1\) and \(g_2\)
with disjoint images on a neighborhood of \(\overline V\). In particular
\(\inf_V|g_i'|>0\) for \(i=1,2\). By
Proposition~\ref{energy}\ref{it:injective}, \(F\) is injective on
\(\{z\in\C\setminus P:w(z)>0\}\). Since \(F=f^{q-1}\circ f\), for each
\(y\in V\) at most one of the points \(g_1(y)\) and \(g_2(y)\) belongs to this
set. We can ignore the countable set of \(y\) for which one of these points is
in \(P\). A change of variables on the two images gives
\[
 \area\bigl\{z\in g_1(V)\cup g_2(V):w(z)=0\bigr\}
     \ge\int_V\min_{i=1,2}|g_i'(y)|^2\dd A(y)\ge c>0 .
\]

\paragraph{Comparison.}
We fix \(R\) so large that \(B(z_0,R)\) contains both images. For almost every
\(\theta\) the function \(w\) is absolutely continuous on the segments of the
ray from \(z_0\) in the direction \(e^{i\theta}\) that do not contain
\(z_0\). By the Cauchy--Schwarz inequality, for \(\rho\le x\le R\),
\[
 |1-w(z_0+xe^{i\theta})|^2
 \le\log\frac R\rho
      \int_\rho^R|\nabla w(z_0+x'e^{i\theta})|^2x'\dd x' .
\]
Since \(\#E=O(q)\), we have \(\rho\ge cq^{-3}\) and
\(\log(R/\rho)\le C\log q\). Integration in polar coordinates yields
\[
 c\le\int_{B(z_0,R)}|1-w|^2\dd A
 \le\frac{R^2}2\log\frac R\rho\int_\C|\nabla w|^2\dd A
 \le C\,\frac{q\log q}{\log Q} .
\]
So \(\log Q\le Cq\log q\).
\end{proof}

\subsection{Proof of Theorem~\ref{thm:main}}\label{sec:reduction}

The following reduction combines the local results of
Section~\ref{sec:local-cycles} with the finiteness of the number of
nonrepelling cycles. We also use it for the other two proofs of
Theorem~\ref{thm:main}, in Section~\ref{sec:small-cycles} and
Appendix~\ref{sec:nullstellensatz}.

\begin{prop}[Reduction for small cycles]\label{prop:reduction}
Let \(\Gamma\) be a Cremer cycle of a map
\(\varphi\in\mathcal R\cup\Speiser\), and let \(f\) be its first return
map. Suppose that there are \(A\ge1\) and \(C>0\) such that, for every
sufficiently large \(n\) with
\begin{equation}\label{eq:reduction-threshold}
                 \log q_{n+1}>Cq_n^A\log q_n,
\end{equation}
the map \(f\) has a cycle of exact period \(q_n\) in
\(\{|z|\le Cq_n^{-2}\}\). Then the conclusions of
Theorem~\ref{thm:main} and Remark~\ref{rem:rotation-numbers} hold for
\(\Gamma\).
\end{prop}

\begin{proof}
We first find small cycles of \(f\), then small cycles of \(\varphi\),
and finally show that all but finitely many of them are repelling.

\paragraph{Cycles of the first return map.}
Fix \(r>0\) small enough that \(f\) is univalent on \(r\D\), and let
\(I_r^*\) be as in Section~\ref{sec:local-cycles}. Write \(q=q_n\) and
\(Q=q_{n+1}\). By Lemma~\ref{lem:return}, a single nonzero fixed point
of \(f^q\) within distance \(C/q^2\) of zero gives \(n\in I_r^*\) for all sufficiently large \(n\).
Thus \eqref{eq:reduction-threshold} implies \(n\in I_r^*\) for
all such \(n\).

For the remaining large indices \(n\notin I_r^*\) we have
\(\log\log Q\le\log C+A\log q+\log\log q\).
Since \(\sum_n(\log q_n)/q_n<\infty\), the series in
\eqref{eq:pm-missing} converges for \(I=I_r^*\).
Corollary~\ref{cor:pm} now gives cycles \(\gamma_j\) of \(f\)
shrinking to zero, of exact periods \(q_{n_j}\) and rotation
numbers \(p_{n_j}/q_{n_j}\), with strictly increasing indices
satisfying \eqref{eq:selected-brjuno} and multipliers satisfying
\eqref{eq:small-multipliers}.

\paragraph{Cycles of the original map.}
Let \(x_0\in\Gamma\) be the point that corresponds to zero, and let
\(x_k=\varphi^k(x_0)\) for \(0\le k<s\). We regard the \(\gamma_j\) as
cycles of \(\varphi^s\) near \(x_0\). The map \(\varphi^k\) is injective
near \(x_0\) and conjugates the germs of \(\varphi^s\) at \(x_0\) and
\(x_k\). So for large \(j\) the set \(\varphi^k(\gamma_j)\) is a cycle of
\(\varphi^s\) with the same period and rotation number as \(\gamma_j\). As
\(j\to\infty\), these sets tend to the \(s\) distinct points \(x_k\). So
for large \(j\) they are pairwise disjoint, and a return to \(\gamma_j\)
under \(\varphi\) takes a multiple of \(s\) steps. Therefore the union
\(\Gamma_j\) of these sets is a cycle of \(\varphi\) of exact period
\(sq_{n_j}\), with the same multiplier as \(\gamma_j\) for \(f\).
We have \(\Gamma_j\to\Gamma\) in the Hausdorff metric.

\paragraph{Repelling cycles.}
A rational map has only finitely many nonrepelling cycles, by the
Fatou--Shishikura inequality \cite{Shishikura} (see also
\cite[Corollary~1]{ep}). The same is true for
maps in \(\Speiser\) by a theorem of Epstein, see
Appendix~\ref{sec:nonrepelling}. For entire functions see also
\cite[Theorem~5]{EremenkoLyubich}. The periods \(sq_{n_j}\) tend to
infinity, so all but finitely many of the \(\Gamma_j\) are repelling. We
discard the others, which preserves \eqref{eq:selected-brjuno}
and \eqref{eq:small-multipliers}.
\end{proof}

\begin{proof}[Proof of Theorem~\ref{thm:main}]
Proposition~\ref{prop:area-cycles} gives the hypothesis of
Proposition~\ref{prop:reduction} with \(A=1\) for every Cremer cycle of a
map in \(\mathcal R\cup\Speiser\). This proves the theorem and
Remark~\ref{rem:rotation-numbers}.
\end{proof}

\clearpage
\paperpart{Quadratic differentials}\label{part:qd}

Part~\ref{part:area} proves the necessity of the Brjuno condition in
Theorem~\ref{thm:brjuno} and the small-cycles theorem
(Theorem~\ref{thm:main}) for rational maps and the Speiser class.
For rational maps and structurally finite entire functions we give
alternative proofs using quadratic differentials.
We also call nonconstant polynomials
structurally finite. They are the entire functions with \(f'=Pe^Q\) for which
\(Q\) is constant.

Epstein's proof of the refined Fatou--Shishikura inequality compares the mass
of a quadratic differential with that of its pushforward outside neighborhoods
of its nonintegrable poles \cite[Lemma~4]{ep}. We use a related comparison
around the given cycle. We choose a differential \(\Phi\) with prescribed
principal parts at zero such that its pushforward has no other poles in the
plane. This imposes finitely many linear conditions.
Lemma~\ref{lem:exterior-mass} then bounds the mass that returns to a
neighborhood of zero by the failure of invariance outside this neighborhood
and the mass that escapes from it.

The differential is almost invariant for different reasons in the two proofs.
For the Brjuno condition we use principal parts of order
\(\ell q_n+2\) in a linearizing coordinate. Under the pushforward by \(f\)
itself they acquire the factor \(\lambda^{\ell q_n}\), which is close to one.
By iterating the exterior mass estimate we control the iterates on a level set
of the differential. This gives bounds for Taylor coefficients and, through the
conjugacy equation, a comparison of univalence radii at different scales.

For small cycles, the absence of a nonzero fixed point of \(f^{q_n}\) near zero
forces this iterate to be close to the identity there. So its pushforward
nearly preserves the principal part. A lower bound for the mass of a returning
region limits how close the iterate can be to the identity, and hence how large
\(q_{n+1}\) can be.

\section{Pushforwards and mass estimates}\label{sec:tools}

\subsection{Pushforwards}\label{sec:pushforward}

For a rational map \(f\colon\sph\to\sph\) let \(S(f)\) be the set of critical
values on the sphere. For an entire map \(f\colon\C\to\C\) let \(S(f)\) be the
set of finite singular values. For polynomials the convention depends on the
domain. In particular, polynomial factors in a composition of entire functions
act on the plane. For structurally finite entire functions \(S(f)\) is finite
\cite[Theorems~1.1 and~1.2]{ok}. For compositions of either kind
\begin{equation}\label{eq:singular-composition}
                      S(f\circ g)\subset S(f)\cup f(S(g)),
\end{equation}
because a disk that does not meet the right-hand side lifts under \(f\) to
disjoint simply connected domains that do not meet \(S(g)\), and these lift
univalently under \(g\).

We denote a quadratic differential and its coefficient in the coordinate \(z\)
of the plane by the same letter, so \(\Phi=\Phi(z)\dd z^2\). Its mass
\(\int_W|\Phi|\) does not depend on the coordinate. In the coordinate \(z\) it
is the integral of \(|\Phi(z)|\) with respect to area. The \emph{pushforward}
\(f_*\Phi\) is the sum of the pullbacks \(g^*\Phi\) over all local inverse
branches \(g\) of \(f\), as in \cite{ep,bee}. For integrable differentials this
construction also works in infinite degree \cite{AstorgRigidity}. Epstein and
Rempe-Gillen \cite[Corollary~6.2]{EpsteinRempeArea} allow double poles,
including at infinity, for entire maps of finite type satisfying an area
condition. Our differentials are integrable near infinity. They have a pole of
arbitrary order at zero, and we treat the local inverse fixing zero separately.

\begin{lemma}\label{lem:pushforward}
Let \(f(0)=0\) and \(f'(0)\ne0\). Suppose that \(f\) is a rational map of the
sphere with \(f(\infty)=0\), or an entire map of the plane with \(S(f)\) finite.
Let \(\Phi\) be a meromorphic quadratic differential on the sphere with no poles
in \(\C\setminus\{0\}\) and at most a simple pole at infinity. Then \(f_*\Phi\)
extends to a meromorphic quadratic differential on the sphere.
\begin{properties}
  \item\label{it:push-poles} Its poles in \(\C\setminus\{0\}\) are simple and
  belong to \(S(f)\). At infinity it has at most a simple pole.
  \item\label{it:push-zero} If \(g\) is the local inverse branch of \(f\) that
  fixes zero, then \(f_*\Phi-g^*\Phi\) has at most a simple pole at zero.
  \item\label{it:push-mass} For every measurable set \(W\) we have
  \begin{equation}\label{contract}
                   \int_W|f_*\Phi|\le\int_{f^{-1}(W)}|\Phi| .
  \end{equation}
\end{properties}
\end{lemma}

\begin{proof}
Consider a disk in \(\C\) whose closure does not meet \(S(f)\cup\{0\}\). The
inverse branches have disjoint images there, and the masses of the pullbacks
add up to the mass of the preimage. The preimage avoids a neighborhood of zero,
which is the only nonintegrable pole of \(\Phi\). So this mass is finite, and by
the mean-value inequality the sum converges absolutely and locally uniformly.
This also gives \eqref{contract}, where both sides may be infinite.

The same estimate on punctured neighborhoods of infinity and of points of
\(S(f)\setminus\{0\}\) shows that \(f_*\Phi\) has finite mass there. So it has at
most a simple pole at these points, which proves \ref{it:push-poles}. Near zero
we remove the branch \(g\). When we go around zero, the other branches are
permuted, so their sum is single-valued. Their images avoid a neighborhood of
zero, and \(\Phi\) is integrable at infinity. So the sum has finite mass, and
\ref{it:push-zero} follows.
\end{proof}

\begin{lemma}\label{lem:pole-count}
A meromorphic quadratic differential on the sphere whose poles have total order
at most three vanishes identically.
\end{lemma}
\begin{proof}
A rational function that does not vanish identically has equally many zeros and
poles on the sphere, counted with multiplicity, and \(dz^2\) has a pole of order
four at infinity. So for a nonzero quadratic differential the total order of the
poles is the total order of the zeros plus four.
\end{proof}

\subsection{The exterior mass estimate}

We apply the next lemma to maps \(f\) as in Lemma~\ref{lem:pushforward}. Then
\(X\) is the sphere in the rational case and the plane in the entire case. In
Section~\ref{sec:entire}, \(X\) is a disjoint union of planes, and \(\g\) maps
each plane to the next by one factor of the first return map. The mass of a
differential on \(X\) is the sum of its masses on the planes. So
\eqref{contract} for the factors implies the same inequality for \(\g\).

\begin{lemma}[Exterior mass estimate]\label{lem:exterior-mass}
Let \(\g\colon X\to X\), and let \(\Phi\) be a quadratic differential on \(X\)
such that \eqref{contract} holds for \(\g\) in place of \(f\). Let \(D\subset X\)
be measurable and \(E=X\setminus D\). Write \(\mu(W)=\int_W|\Phi|\), suppose that
\(\mu(E)<\infty\), and put
\[
       \eta=\int_E|\g_*\Phi-\Phi|+\mu(D\cap\g^{-1}(E)).
\]
Then for every measurable \(W\subset X\)
\begin{equation}\label{mass}
             \mu\bigl(E\cap\g^{-1}(D\cup W)\bigr)\le\mu(E\cap W)+\eta .
\end{equation}
\end{lemma}

\begin{proof}
By the triangle inequality and \eqref{contract},
\[
  \mu(E\setminus W)
  \le\mu\bigl(\g^{-1}(E\setminus W)\bigr)+\int_E|\g_*\Phi-\Phi|
  \le\mu\bigl(E\cap\g^{-1}(E\setminus W)\bigr)+\eta .
\]
Subtracting both sides from \(\mu(E)<\infty\) gives \eqref{mass}.
\end{proof}

With \(W=\varnothing\) the lemma bounds the mass that enters \(D\) from outside
by \(\eta\). In the proof for small cycles we compare this with a lower bound.
In the proof of the Brjuno condition we iterate the lemma to control the orbits
of points at which the coefficient of the differential is large.

\subsection{Growth of structurally finite functions}\label{sec:growth}

We also need a bound for the derivative of a structurally finite function in
terms of its values, and disks far from zero that are mapped close to zero. Let
\(g'=Pe^Q\) with polynomials \(P\ne0\) and \(Q\), where \(d=\deg Q\ge1\). For the
asymptotic expansion used in the proof see Hemke
\cite[Lemma~4.1]{HemkeRecurrence} and, for a sharper expansion in the coordinate
\(v=Q(z)\), Wolff \cite[Lemma~4.1 and Corollary~4.2]{WolffNewton}. We give the
argument to include the case where \(g\) itself is a polynomial times the
exponential of a polynomial and to keep track of the locations and sizes of the
disks.

\begin{lemma}\label{lem:entire-growth}
Let \(g'=Pe^Q\) be as above.
\begin{properties}
  \item\label{it:growth} There is a constant \(C>0\) such that
  \begin{align*}
   |e^{Q(z)}| &\le C(1+|z|)^C(1+|g(z)|),\\
   |g'(w)| &\le C(1+|z|)^C(1+|g(z)|)
   \qquad\text{if }|w-z|\le C^{-1}(1+|z|)^{-C}.
  \end{align*}
  \item\label{it:returning} For every nonempty open disk \(U\) there are
  constants \(a\ne0\) and \(C_U>0\) and points \(z_k\), for all sufficiently
  large integers \(k\), with
  \[
   \frac1{z_k}=ak^{-1/d}+O\bigl(k^{-2/d}\log k\bigr),\qquad
   g\bigl(B(z_k,C_U^{-1}|z_k|^{-C_U})\bigr)\subset U .
  \]
  \item\label{it:unique} Suppose that \(g(0)=0\), \(g'(0)\ne0\) and
  \(g^{-1}(0)=\{0\}\). For small \(r>0\) there is a disk of radius one with
  center \(z_*\) such that \(|z_*|=O((\log(1/r))^{1/d})\), \(|g|=o(r)\) on this
  disk, and \(z_*\to\infty\) as \(r\to0\).
\end{properties}
\end{lemma}

\begin{proof}
We first describe the behavior of \(g\) near infinity.

\paragraph{Asymptotics.}
Choose \(R_0\) such that all critical values of \(Q\) lie in \(\{|v|<R_0\}\). On
\(\{|v|>R_0\}\), slit along the positive or the negative real ray, the \(d\)
branches \(z=Z(v)\) of \(Q^{-1}\) are single-valued. They have convergent
expansions in \(v^{-1/d}\), with \(Z(v)=bv^{1/d}+O(1)\) and \(b\ne0\). Put
\[
  a_0(v)=\frac{P(Z(v))}{Q'(Z(v))},\qquad\beta=\frac{\deg P-d+1}d .
\]
Then \((g\circ Z)'(v)=a_0(v)e^v\). On each branch
\(a_0(v)=b_0v^\beta(1+O(|v|^{-1/d}))\) with \(b_0\ne0\), and
\(a_0'(v)=O(|v|^{\beta-1})\).

First let \(\Re v\le0\) or \(|\Im v|\ge|\Re v|/2\). We use the domain slit along
the positive real ray and integrate from the left along the horizontal ray that
ends at \(v\). For large \(|v|\) this ray stays in the domain, because
\(|v-t|\ge c(|v|+t)\) for \(t\ge0\). At its left end \(g\circ Z\) tends to a
constant \(u_0\). It is the same for all rays in a given branch, as one sees by
integrating along bounded vertical segments and letting \(\Re v\to-\infty\). So
there are only finitely many such constants. Integration by parts gives
\begin{equation}\label{eq:stokes}
 g(Z(v))=u_0+e^va_0(v)\bigl(1+O(|v|^{-1})\bigr),
\end{equation}
since the error is at most
\(\int_0^\infty e^{\Re v-t}|a_0'(v-t)|\dd t=O(e^{\Re v}|v|^{\beta-1})\).

In the remaining sector \(\Re v>0\) and \(|\Im v|<\Re v/2\). Here we use the
domain slit along the negative real ray, and we integrate along the radial ray
through \(v\). Integration from a fixed large circle shows that
\(|g(Z(v/2))|\le C(1+|v|)^Ce^{\Re v/2}\), uniformly over these rays. Integration
by parts from \(v/2\) to \(v\) gives \eqref{eq:stokes} with \(u_0=0\), where the
exponentially smaller term from \(v/2\) is absorbed in the error.

\paragraph{Proof of \ref{it:growth}.}
The first inequality follows from \eqref{eq:stokes}, since \(|v|\) is comparable
to \(|z|^d\) for large \(|z|\). If \(C\) is sufficiently large, then \(Q\) changes
by at most one on the disk of radius \(C^{-1}(1+|z|)^{-C}\) about \(z\). So the
second inequality follows from the first and a bound for \(P(w)\).

\paragraph{Proof of \ref{it:returning}.}
Fix one branch \(Z\) on the domain slit along the positive real ray, and let
\(v_k=2\pi ik\) for large \(k\). Take \(u_*\in U\setminus\{u_0\}\), and choose
logarithms \(\ell_k\) of \((u_*-u_0)/a_0(v_k)\) with \(|\ell_k|=O(\log k)\). Fix
\(r_0\in(0,2\pi)\). For \(v=v_k+\ell_k+\xi\) with \(|\xi|\le r_0\)
\eqref{eq:stokes} gives
\[
 g(Z(v))-u_*=(u_*-u_0)(e^\xi-1)+O\left(\frac{\log k}k\right).
\]
The leading term has a single simple zero in the disk \(|\xi|\le r_0\), and its
modulus on the boundary is bounded from below. By Rouch\'e's theorem there is
\(v=v_k+O(\log k)\) with \(g(Z(v))=u_*\). Let \(z_k=Z(v)\). The expansion of
\(Z\) gives the asymptotics of \(1/z_k\) with \(a=1/(b(2\pi i)^{1/d})\), where we
use the same root throughout. By the derivative estimate in \ref{it:growth} a
disk of polynomially small radius about \(z_k\) is mapped into \(U\).

\paragraph{Proof of \ref{it:unique}.}
The argument for \ref{it:returning} gives infinitely many preimages of every
\(u_*\ne u_0\), for each branch on the domain slit along the positive real ray.
So \(g^{-1}(0)=\{0\}\) implies that \(u_0=0\) for all these branches. Let
\(z_*=Z(-T)\) for one of them, with \(T=4\log(1/r)\). On the disk of radius one
about \(z_*\) we have \(Q(z)=-T+O(T^{1-1/d})\), so it is contained in the image of
this branch, and \eqref{eq:stokes} gives
\(|g(z)|\le CT^{|\beta|}e^{-T/2}=o(r)\).
\end{proof}

\section{A second proof of necessity for rational maps}\label{sec:rational}

Let \(f\) be the first return map of a Siegel cycle of a rational map. Then \(f\)
is a rational map of some degree \(d\ge2\) that is linearizable at zero. We prove
again that \(\alpha\in\mathcal B\).

The proof compares the univalence radii of Taylor polynomials of the linearizing
map at different scales. If \(q_{n+1}\) is large relative to \(q_n\), then
\(\lambda^{q_n}\approx1\), and we find an almost invariant quadratic
differential. The exterior mass estimate bounds the first few iterates of \(f\)
on a level set of its coefficient. Linear combinations of these iterates isolate
Taylor coefficients of the linearizing map. The conjugacy equation then turns the
resulting bounds into a gain in the logarithm of the univalence radius at an
earlier scale. The sum of these gains is bounded.

\subsection{Comparison of univalence radii}\label{sec:univalence-radii}

Since \(f\) has degree at least two and is injective near zero, zero
has a preimage different from itself. By a M\"obius change of coordinate
fixing zero we move this preimage to infinity, so that \(f(\infty)=0\).

Write \(f=A/B\) with coprime polynomials, where \(B(0)\ne0\). As in
Section~\ref{sec:truncation}, let \(H(w)=\sum_{k\ge1}h_kw^k\) be the
normalized linearizing map and \(H_K\) its Taylor polynomial through degree
\(K\). At the scale of \(q_n\) we truncate at degree \(q_n^4\) and put
\[
 R_n=\sup\{r:H_{q_n^4}\text{ is univalent on }r\D\}.
\]

\begin{lemma}\label{lem:radii-bounded}
There are constants \(0<R_-<R_+<\infty\) with \(R_-\le R_n\le R_+\) for all
sufficiently large \(n\).
\end{lemma}
\begin{proof}
The map \(H\) is univalent on a disk about zero, and the Taylor polynomials
converge uniformly on smaller disks. By Hurwitz's theorem they are univalent on
any smaller concentric disk for large \(n\). This gives the lower bound.

If there is no upper bound, then there are \(n_j\to\infty\) and
\(r_j\to\infty\) such that \(H_{q_{n_j}^4}\) is univalent on \(r_j\D\). By Koebe
distortion these polynomials are uniformly bounded on every fixed disk for large
\(j\). So a subsequence converges locally uniformly on \(\C\) to an entire
function that extends \(H\). By Hurwitz's theorem it is univalent, so it is
affine. Then \(f(z)=\lambda z\), which contradicts \(d\ge2\).
\end{proof}

Put
\[
 L_n=\min(q_n,\log q_{n+1}),\qquad
 \mathcal S=\{n:\log q_{n+1}\ge q_n^{3/4}\}.
\]
Then \(L_n\ge q_n^{3/4}\) for \(n\in\mathcal S\).

\begin{prop}\label{prop:radius-gain}
There are constants \(c,C>0\) such that, for consecutive elements
\(n_1<n_2<n\) of \(\mathcal S\) with \(q_{n_1}\) sufficiently large,
\begin{equation}\label{target}
 \log R_{n_1}\ge\log R_n+c\,\frac{L_n}{q_n}-Cq_{n_1}^{-1/3}.
\end{equation}
\end{prop}

\begin{proof}[Proof of necessity in Theorem~\ref{thm:brjuno} for rational maps]
Let \(\nu_1<\nu_2<\cdots\) be the elements of \(\mathcal S\). We may assume that
there are infinitely many. If we add \eqref{target} for \(n=\nu_j\) and
\(n_1=\nu_{j-2}\), then the logarithms of the radii telescope separately for even
and odd \(j\). By Lemma~\ref{lem:radii-bounded} and since
\(\sum_jq_{\nu_j}^{-1/3}<\infty\), we get
\(\sum_{n\in\mathcal S}L_n/q_n<\infty\). In particular \(L_n=\log q_{n+1}\) for
all but finitely many \(n\in\mathcal S\). For \(n\notin\mathcal S\) the numbers
\((\log q_{n+1})/q_n\) are less than \(q_n^{-1/4}\) and have a finite sum. So
\(\alpha\in\mathcal B\).
\end{proof}

\begin{remark}\label{rem:yoccoz-comparison}
The comparison \eqref{target} plays a role at each scale similar to that of the
estimate \(\log r(\alpha)\le-\mathcal Y(\alpha)+C\) for quadratic polynomials,
which was conjectured by Yoccoz and proved by Buff and Ch\'eritat
\cite{BuffCheritatUpper,BuffCheritat}. Here \(r(\alpha)\) is the conformal radius
of the Siegel disk and \(\mathcal Y\) is Yoccoz's Brjuno function.
\end{remark}

In the rest of this section we prove Proposition~\ref{prop:radius-gain}.
Constants may depend on \(f\), \(R_-\) and \(R_+\) but not on \(n_1\), \(n_2\) and
\(n\). The first steps involve only the scale \(q_n\). The intermediate
denominator \(q_{n_2}\) lets us separate the frequencies up to \(q_{n_1}^4\) with
few iterates.

\subsection{Truncated charts}\label{sec:charts}

From now on let \(n\in\mathcal S\) be large and write
\[
 L=L_n,\qquad R=R_n,\qquad T(w)=H_{q_n^4}(Rw),\qquad D_s=T(s\D).
\]
The map \(T\) is univalent on \(\D\). Let \(\zeta\colon D_1\to\D\) be its inverse.
By the Koebe distortion theorems we have for \(|w|=s<1\)
\begin{equation}\label{koebe}
  \frac{Rs}{(1+s)^2}\le|T(w)|\le\frac{Rs}{(1-s)^2},\qquad
  c(1-s)\le|T'(w)|\le C(1-s)^{-3}.
\end{equation}

\begin{lemma}[Truncated chart]\label{lem:truncated-chart}
For all sufficiently large \(n\in\mathcal S\) the following holds.
\begin{properties}
  \item\label{it:chart-gap} If \(0<u<s\le1\), then the distance of
  \(\overline{D_u}\) from \(\C\setminus D_s\) is at least \(c(s-u)(1-u)\).
  \item\label{it:chart-error} \(|f(T(w))-T(\lambda w)|\le e^{-q_n^2}\) for
  \(|w|\le1-1/q_n\).
  \item\label{it:chart-bounded} \(D_{1-1/q_n}\) is contained in a disk that does
  not depend on \(n\).
  \item\label{it:chart-step}
  \(|\zeta(f(T(w)))-\lambda w|\le e^{-q_n^2/2}\) for \(|w|\le1-3/q_n\).
  \item\label{it:chart-orbits} Let \(D=D_{1-4/q_n}\). Then
  \(f^j(D)\subset D_{1-3/q_n}\) for \(0\le j\le q_n\), and
  \(D\setminus f^{-1}(D)\) is contained in the image under \(T\) of the annulus
  \(1-4/q_n-e^{-q_n^2/2}\le|w|<1-4/q_n\).
\end{properties}
\end{lemma}

\begin{proof}
\ref{it:chart-gap} We apply the quarter theorem to \(T\) on disks of radius
\(s-u\) centered at points with \(|w|\le u\) and use \eqref{koebe}.

\ref{it:chart-error} We apply Lemma~\ref{lem:approximate-conjugacy} on the disk of
radius \(1-1/(2q_n)\), where \(|T|\le Cq_n^2\) by \eqref{koebe}. The parameters
are \(k=q_n^4\) and \(\vartheta=1/(2q_n-1)\), so \(k\vartheta\ge q_n^3/2\).

\ref{it:chart-bounded} Suppose that \(|w|\le1-1/q_n\) and \(|T(w)|>2R_+\). By the
upper bound in \eqref{koebe} we have \(|w|>1/2\), and the lower bound gives
\(|T(\lambda w)|\ge2R_-/9\). Since \(f(\infty)=0\), there is a fixed radius beyond
which \(|f|<R_-/9\). If \(|T(w)|\) also exceeds this radius, then this contradicts
\ref{it:chart-error} for large \(n\).

\ref{it:chart-step} By \ref{it:chart-gap} and \ref{it:chart-error} the segment
between \(T(\lambda w)\) and \(f(T(w))\) lies in \(D_{1-2/q_n}\). There
\(|\zeta'|\le Cq_n\) by \eqref{koebe}. So the claim follows from
\ref{it:chart-error}.

\ref{it:chart-orbits} By \ref{it:chart-step} each application of \(f\) increases
the modulus of the chart coordinate by at most \(e^{-q_n^2/2}\), and
\(q_ne^{-q_n^2/2}<1/q_n\).
\end{proof}

\subsection{An almost invariant differential}\label{sec:rational-differential}

We want to construct an almost invariant differential \(\Phi\) on the sphere with
a pole at zero whose mass outside \(D=D_{1-4/q_n}\) is bounded by a power of
\(q_n\) and that satisfies \(|\Phi(T(w))|\ge1\) on a circle \(|w|=s_n\) close to
the unit circle.
Later we will consider the set \(\{|\Phi(z)|\ge t\}\) with \(t=e^{-L/4}\). If the
orbits of its points are bounded for some time, then so are the linear
combinations of iterates that isolate the Taylor coefficients of \(H\). The
maximum principle on this set contributes a factor \(t^{k/(Jq_n+2)}\) to the bound
for the \(k\)-th coefficient, where \(Jq_n+2\) is the order of the pole. Taking
the \(k\)-th root we gain a factor of order \(\exp(cL/q_n)\) for the radius. There
are two smaller losses, from the radius \(s_n\) and from the recovery of
univalence.

Let \(k\ge1\). The pullback of \(w^{-k-2}\dd w^2\) under \(\zeta\) is
\(G_k(z)\dd z^2\) with
\[
              G_k(z)=\frac{\zeta'(z)^2}{\zeta(z)^{k+2}},\qquad z\in D_1 .
\]
It has a pole of order \(k+2\) at zero. For \(k=jq_n\) with \(1\le j\le J\), where
\(J=2d-1\), let \(a_{-i}\) be the Laurent coefficients of \(G_k\) at zero and put
\[
                  \Pi_j=\sum_{i=3}^{jq_n+2}a_{-i}z^{-i}\dd z^2 .
\]
This is a meromorphic differential on the sphere. In the coordinate \(u=1/z\) at
infinity we have \(z^{-i}\dd z^2=u^{i-4}\dd u^2\). So the restriction to
\(i\ge3\) ensures that \(\Pi_j\) has at most a simple pole at infinity. We call
coefficients \(c_1,\ldots,c_J\in\C\) \emph{normalized} if \(\max_j|c_j|=1\).

\begin{lemma}\label{lem:rational-differential}
For all sufficiently large \(n\) there are normalized coefficients
\(c_1,\ldots,c_J\) such that \(\Phi=\sum_{j=1}^Jc_j\Pi_j\) satisfies
\begin{equation}\label{eq:rational-push}
 f_*\Phi-\Phi=\sum_{j=1}^Jc_j(\lambda^{jq_n}-1)\Pi_j .
\end{equation}
\end{lemma}
\begin{proof}
By Lemma~\ref{lem:pushforward} the pushforward \(f_*\Phi\) can have poles in
\(\C\setminus\{0\}\) only at critical values, and these poles are simple. Since
\(f\) has at most \(2d-2\) critical values, we can choose normalized coefficients
such that there are no such poles.

By the definition of \(T\) the inverse branch of \(f\) that fixes zero is
\(\lambda^{-1}\zeta+O(\zeta^{q_n^4+1})\) in the coordinate \(\zeta\). For
\(k=jq_n<q_n^4\) its pullback of \(\zeta^{-k-2}\dd\zeta^2\) is
\(\lambda^k\zeta^{-k-2}\dd\zeta^2\), up to terms of pole order at most two. The
terms of order at most two that we have omitted from \(\Pi_j\) do not matter,
because pole orders are preserved by an inverse branch that is regular at zero.
So by Lemma~\ref{lem:pushforward} the differential
\(f_*\Phi-\sum_jc_j\lambda^{jq_n}\Pi_j\) has at most a double pole at zero, at most
a simple pole at infinity, and no other poles. It vanishes by
Lemma~\ref{lem:pole-count}.
\end{proof}

\begin{lemma}\label{lem:contour}
There is a constant \(C>0\) such that the following holds for all sufficiently
large \(n\) and every \(\Phi=\sum_{j=1}^Jc_j\Pi_j\) with normalized coefficients.
Let \(D=D_{1-4/q_n}\).
\begin{properties}
  \item\label{it:mass-exterior} \(\int_{\sph\setminus D}|\Phi|\le q_n^C\).
  \item\label{it:mass-escape}
  \(\int_{D\setminus f^{-1}(D)}|\Phi|\le e^{-q_n^2/3}\).
  \item\label{it:circle} There is a radius \(s_n\) with
  \(e^{-C/\sqrt{q_n}}\le s_n<1-4/q_n\) such that \(|\Phi(T(w))|\ge1\) for
  \(|w|=s_n\).
\end{properties}
\end{lemma}
\begin{proof}
Let \(k=jq_n\) with \(1\le j\le J\).

\paragraph{The remainder in the chart.}
On the contour \(\mathcal C=T(\{|w|=1-1/q_n\})\) the modulus of \(G_k\) and the
length of the contour are bounded by powers of \(q_n\), by \eqref{koebe}. So the
Laurent coefficients \(a_{-1}\) and \(a_{-2}\) are bounded by a power of \(q_n\).
For \(z\) inside \(\mathcal C\),
\begin{equation}\label{cauchy}
 G_k(z)-\Pi_j(z)=\frac{a_{-1}}z+\frac{a_{-2}}{z^2}
       +\frac1{2\pi i}\int_{\mathcal C}\frac{G_k(u)}{u-z}\dd u .
\end{equation}
If \(1/2\le|w|\le1-3/q_n\), then the distance of \(T(w)\) from zero is bounded
from below, and its distance from \(\mathcal C\) is at least \(cq_n^{-2}\) by
Lemma~\ref{lem:truncated-chart}\ref{it:chart-gap}. So
\(|(G_k-\Pi_j)(T(w))|\le q_n^C\) for these \(w\).

\paragraph{Proof of \ref{it:mass-exterior} and \ref{it:mass-escape}.}
On the annulus in Lemma~\ref{lem:truncated-chart}\ref{it:chart-orbits} we have
\(|G_k(T(w))|=|w|^{-k-2}/|T'(w)|^2\le q_n^C\). So \(|\Pi_j(T(w))|\le q_n^C\) there,
and \ref{it:mass-escape} follows from the upper bound for \(|T'|\). For \(z\)
outside \(D\) we use the contour \(\mathcal C'=T(\{|w|=1-5/q_n\})\) and get
\[
 \Pi_j(z)=\frac1{2\pi i}\int_{\mathcal C'}G_k(u)
       \left(\frac1{z-u}-\frac1z-\frac u{z^2}\right)\dd u
       =\frac1{2\pi i}\int_{\mathcal C'}
          \frac{G_k(u)u^2}{z^2(z-u)}\dd u .
\]
By parts \ref{it:chart-gap} and \ref{it:chart-bounded} of
Lemma~\ref{lem:truncated-chart} this is at most \(q_n^C(1+|z|)^{-3}\) in modulus,
and integration gives \ref{it:mass-exterior}.

\paragraph{Proof of \ref{it:circle}.}
We choose a radius using only the normalized coefficients.
Put \(t=\sqrt{q_n}\). At each of the \(J+1\) half-integers
\(1/2,3/2,\ldots,J+1/2\), choose an index maximizing
\(L_j(x)=\log|c_j|+jxt\), omitting zero coefficients.
Some index \(i\) is chosen twice, at \(u<v\). Put \(a=u+1/2\).
For \(j<i\), comparison at \(u\) gives \(L_i(a)-L_j(a)\ge t/2\).
For \(j>i\) the same follows by comparison at \(v\).
Since \(1\le a\le J\), normalization gives \(L_i(a)\ge t\).
Thus on \(|w|=s_n=e^{-a/t}\),
\[
 \left|\sum_j c_j w^{-jq_n}\right|
 \ge e^t\bigl(1-(J-1)e^{-t/2}\bigr)\ge e^t/2
\]
for large \(n\). Here \(1/2\le s_n<1-4/q_n\).
Multiplication by \(w^{-2}/T'(w)^2\) costs at most a power of \(q_n\)
by \eqref{koebe}, and the remainder in \eqref{cauchy} is polynomially
bounded. This gives \(|\Phi(T(w))|\ge1\).
\end{proof}

\subsection{Bounded orbits on a level set}

\begin{lemma}\label{lem:rational-orbits}
There are \(\kappa\in(0,1)\) and \(M_0<\infty\) such that for all sufficiently
large \(n\in\mathcal S\) the differential \(\Phi\) in
Lemma~\ref{lem:rational-differential} has the following property. Let
\(t=e^{-L/4}\). Then
\[
 |\Phi(z)|\ge t\quad\Longrightarrow\quad
 |f^j(z)|\le M_0\quad(0\le j\le\kappa L).
\]
Here \(|\Phi(z)|\) is the modulus of the coefficient in the plane, extended by
\(+\infty\) at zero and by zero at infinity.
\end{lemma}
\begin{proof}
Let \(D=D_{1-4/q_n}\) and \(E=\sph\setminus D\), let \(\mu\) be the mass of
\(\Phi\), and let \(\eta\) be as in Lemma~\ref{lem:exterior-mass} with \(\g=f\).

We first show that \(\eta\le e^{-3L/4}\). Let
\(\varsigma=\max_j|c_j(\lambda^{jq_n}-1)|\). Then
\(0<\varsigma\le J|\lambda^{q_n}-1|\le2\pi J/q_{n+1}\). By
\eqref{eq:rational-push} the differential \((f_*\Phi-\Phi)/\varsigma\) is a
combination of the \(\Pi_j\) with normalized coefficients. So
Lemma~\ref{lem:contour}\ref{it:mass-exterior} for this combination and
Lemma~\ref{lem:contour}\ref{it:mass-escape} for \(\Phi\) give
\(\eta\le q_n^Ce^{-L}+e^{-q_n^2/3}\le e^{-3L/4}\).

Since \(f(\infty)=0\), and by
Lemma~\ref{lem:truncated-chart}\ref{it:chart-bounded}, there is a fixed open
neighborhood \(V\) of infinity on the sphere that does not meet \(D_{1-1/q_n}\)
and satisfies \(f(V)\subset D\). Lemma~\ref{lem:exterior-mass} with
\(W=\varnothing\) gives \(\mu(V)\le\eta\). Applying the lemma with
\(W=f^{-j}(V)\) for \(j=0,1,\ldots\) we obtain by induction
\[
                     \mu(E\cap f^{-j}(V))\le(j+1)\eta .
\]

Let \(V'\) be a smaller neighborhood of infinity with closure in \(V\), and let
\(\Lambda\ge2\) be a Lipschitz constant of \(f\) in the spherical metric. Suppose
that \(f^j(z)\in V'\), where \(z\ne\infty\) and \(0\le j\le q_n\). Then the spherical
disk of radius \(c\Lambda^{-j}\) about \(z\) is contained in \(f^{-j}(V)\). By
Lemma~\ref{lem:truncated-chart}\ref{it:chart-orbits} it does not meet \(D\). It
contains a Euclidean disk about \(z\) whose radius is at least
\(c\Lambda^{-j}\), so the mean-value inequality gives
\[
                 |\Phi(z)|\le C\Lambda^{2j}(j+1)\eta .
\]
Choose \(\kappa\in(0,1)\) with \(2\kappa\log\Lambda<1/4\). For \(j\le\kappa L\) and
large \(n\) the right-hand side is less than \(t\). So \(|\Phi(z)|\ge t\) implies
that \(f^j(z)\notin V'\) for these \(j\), and we can take \(M_0\) such that the
complement of \(V'\) is contained in \(\{|z|\le M_0\}\).
\end{proof}

\subsection{Bounds for Taylor coefficients}\label{sec:rational-coefficients}

Now let \(n_1<n_2<n\) be consecutive elements of \(\mathcal S\) and put
\(K=q_{n_1}^4\). If \(q_{n_1}\) is sufficiently large, then
\[
 q_{n_2}\ge q_{n_1+1}\ge\exp(q_{n_1}^{3/4})>K,\qquad
 L\ge q_n^{3/4}\ge\exp\bigl(\tfrac34q_{n_2}^{3/4}\bigr)
   \ge 2q_{n_2}/\kappa .
\]
For \(1\le k\le K\) take the coefficients of Lemma~\ref{lem:interpolation}
with \(m=q_{n_2}\) and put
\(\B_k=\sum_{j=0}^{N-2}a_{kj}f^j\), where \(N=2q_{n_2}\le\kappa L\).
Since \(T(w)\) agrees with \(H(Rw)\) through degree \(q_n^4\ge K\),
\eqref{eq:projection} with \(\psi=\id\) gives
\begin{equation}\label{extract}
 \B_k(T(w))=h_kR^kw^k+O(w^{k+1}) .
\end{equation}

\begin{prop}\label{gain}
Let \(\gamma=1/(4(J+2))\). There is a constant \(C_1\) such that, for consecutive
elements \(n_1<n_2<n\) of \(\mathcal S\) with \(q_{n_1}\) sufficiently large,
\[
 |h_k|\rho_n^k\le M_0\quad(1\le k\le q_{n_1}^4),\qquad
 \rho_n=R_n\exp\left(\gamma\frac{L_n}{q_n}-\frac{C_1}{\sqrt{q_n}}\right).
\]
\end{prop}
\begin{proof}
Let \(\Phi\), \(t\) and \(M_0\) be as in Lemma~\ref{lem:rational-orbits}, and let
\(U\) be the set of all \(z\) with \(|\Phi(z)|>t\), including zero. It is bounded,
since \(\Phi(z)=O(|z|^{-3})\) at infinity. On \(\overline U\) all iterates in
\(\B_k\) are bounded by \(M_0\), so \(\B_k\) is holomorphic near \(\overline U\) and
\(|\B_k|\le M_0\) there. Consider the function
\[
                 \B_k(z)^{Jq_n+2}\,\Phi(z)^k .
\]
It is holomorphic near \(\overline U\), because by \eqref{extract} the zero of the
first factor at zero cancels the pole of the second. By the maximum principle
\begin{equation}\label{prod}
              |\B_k(z)|^{Jq_n+2}|\Phi(z)|^k\le M_0^{Jq_n+2}t^k
                 \qquad(z\in U\setminus\{0\}).
\end{equation}
For this it does not matter whether \(U\) is connected or simply connected.

By Lemma~\ref{lem:contour}\ref{it:circle} we have \(|\Phi|\ge1\) on the curve
\(T(\{|w|=s_n\})\), so \(|\B_k|\le M_0t^{k/(Jq_n+2)}\) there. By
Lemma~\ref{lem:truncated-chart}\ref{it:chart-orbits} and \(N\le q_n\) the function
\(\B_k\) is holomorphic on \(D\), which contains the closed domain bounded by this
curve. So \eqref{extract} and Cauchy's estimate on \(|w|=s_n\) give
\[
        |h_k|(Rs_n)^k\le M_0\exp\left(-\frac{kL}{4(Jq_n+2)}\right).
\]
Now the claim follows from \(Jq_n+2\le(J+2)q_n\) and
\(s_n\ge e^{-C_1/\sqrt{q_n}}\).
\end{proof}

\subsection{Recovering univalence}\label{sec:rational-univalence}

Bounds for the coefficients of a polynomial do not imply that it is univalent on
nearly the same disk. The conjugacy equation gives the missing information.

\begin{lemma}\label{recover}
Let \(\rho_n\) be as in Proposition~\ref{gain}. Then
\(R_{n_1}\ge\rho_n\exp(-q_{n_1}^{-1/3})\) if \(q_{n_1}\) is sufficiently large.
\end{lemma}
\begin{proof}
Write \(q_*=q_{n_1}\), \(K=q_*^4\) and \(\vartheta=q_*^{-1/3}\), and let
\(Y(w)=H_K(\rho_nw)\). We have to show that \(Y\) is injective on
\(e^{-\vartheta}\D\). By Proposition~\ref{gain} the coefficients of \(Y\) have
modulus at most \(M_0\), so \(|Y|\le M_0K\) on \(\D\). By
Lemma~\ref{lem:radii-bounded} \(\rho_n\) lies between positive constants.

\paragraph{The conjugacy equation.}
Let \(\mathcal E(w)=Y(\lambda w)-f(Y(w))\). We apply
Lemma~\ref{lem:approximate-conjugacy} to \(Y\) on \(\D\) with shrinkage
\(\vartheta/2\) and then Cauchy's estimate on \(e^{-\vartheta}\D\).
Since \(K\vartheta=q_*^{11/3}\), we get
\[
 |\mathcal E(w)|+|\mathcal E'(w)|\le e^{-q_*^3},\qquad
 |B(Y(w))|\ge q_*^{-C}\qquad(|w|\le e^{-\vartheta}).
\]
For \(x\) and \(y\) in the image of this disk under \(Y\) it follows that
\(|f(x)-f(y)|\le q_*^C|x-y|\), because \((A(x)B(y)-A(y)B(x))/(x-y)\) is a fixed
polynomial in \(x\) and \(y\).

\paragraph{Values at powers of \(\lambda\).}
Suppose that \(Y(u)=Y(v)\) with \(u\ne v\) and \(|u|,|v|\le e^{-\vartheta}\).
Consider the polynomial
\[
            \delta(x)=\frac{Y(xu)-Y(xv)}{x(u-v)},\qquad\delta(0)=\rho_n .
\]
The difference of \(\mathcal E\) at \(\lambda^ju\) and \(\lambda^jv\) is at most
\(e^{-q_*^3}|u-v|\). So
\[
 |\delta(\lambda^{j+1})|\le q_*^C|\delta(\lambda^j)|+e^{-q_*^3},
 \qquad j\ge0 .
\]
Since \(\delta(1)=0\), we get \(|\delta(\lambda^j)|\le e^{-q_*^2}\) for
\(0\le j\le 2q_*\) if \(q_*\) is large.

\paragraph{Extracting the constant term.}
Apply Lemma~\ref{lem:interpolation} with \(m=q_*\) and \(k=1\) to
\(x\delta(x)\). The sum \(\sum_{j=0}^{2q_*-2}a_{1j}\lambda^j\delta(\lambda^j)\)
keeps the linear term and cancels degrees \(2,\ldots,q_*\). Since the
coefficient of \(x^k\) has modulus at most \(M_0ke^{-(k-1)\vartheta}\), we get
\[
 \rho_n\le e^{-q_*^2}+M_0\sum_{k>q_*}ke^{-(k-1)\vartheta}=o(1)
\]
as \(q_*\to\infty\). This contradicts the lower bound for \(\rho_n\). So \(Y\)
is injective on \(e^{-\vartheta}\D\).
\end{proof}

\begin{proof}[Proof of Proposition~\ref{prop:radius-gain}]
Combine Proposition~\ref{gain} and Lemma~\ref{recover}, and note that
\(q_n^{-1/2}\le q_{n_1}^{-1/3}\).
\end{proof}

\section{Extension to structurally finite maps}\label{sec:entire}

Let \(\Gamma\) be a Siegel cycle of a map \(\varphi\in\mathcal{SF}\). We prove
again that its rotation number \(\alpha\) is a Brjuno number.

\subsection{Comparison with the rational case}

The proof follows Section~\ref{sec:rational}, but most steps have to be modified.
Table~\ref{tab:comparison} lists the changes. The first change is necessary
because the first return map need not be structurally finite. So we work with its
factors.
In several steps we lose powers of \(\log q_n\). A preliminary bound for
\(\log q_{n+1}\) (Lemma~\ref{lem:entire-preliminary}) lets us absorb them into
powers of an auxiliary denominator \(\hat q\). Finally, to recover univalence we
need a bound for \(e^{Q_j}\) on the charts, where \(g_j'=P_je^{Q_j}\) are the
derivatives of the factors. For this reason we estimate the Taylor coefficients
not only of the linearizing maps but also of exponential functions of them.

\begin{table}[htbp]
\centering\small
\newcommand{\cell}{\raggedright\let\\\tabularnewline}
\begin{tabular}{@{}p{.17\linewidth}p{.34\linewidth}p{.41\linewidth}@{}}
\toprule
 & Rational maps (Section~\ref{sec:rational}) & Structurally finite maps\\
\midrule
Map & the first return map \(f\)
 & \cell its factors \(g_j\), acting on a union of planes\\
\addlinespace[4pt]
\cell Points mapped into \(D\) & a neighborhood of infinity
 & \cell small disks about points \(z_k\to\infty\). Markov's inequality then
   controls the differential near infinity\\
\addlinespace[4pt]
\cell Orbits on the level set & bounded by \(M_0\) up to time \(\kappa L\)
 & \cell bounded by \(q_n^{11}\) up to time \(\kappa L/\log q_n\)\\
\addlinespace[4pt]
\cell Maximum principle & applied to \(\B_k\)
 & \cell applied to \(\B_\psi/\mathcal{W}^{K_0}\), also for the observables
   \(\psi=e^{aQ_j}-e^{aQ_j(0)}\)\\
\addlinespace[4pt]
Taylor coefficients & up to degree \(q_{n_1}^4\)
 & \cell up to degree \(\hat q-1\), where \(\hat q\le q_n^{1/10}\) is a
   convergent denominator\\
\addlinespace[4pt]
Univalence & \cell weighted average over powers of \(\lambda\) through \(2q_{n_1}-2\)
 & \cell only \(\lfloor\sqrt{\hat q}\rfloor\) returns, then interpolation and
   Blaschke factors\\
\bottomrule
\end{tabular}
\caption{Changes in the proof for structurally finite maps.}\label{tab:comparison}
\end{table}

\subsection{Charts for the successive factors}\label{sec:entire-charts}

Let \(s\) be the period of \(x_0\in\Gamma\) and \(x_j=\varphi^j(x_0)\) for
\(0\le j\le s\). Put \(d_0=1\), \(d_{j+1}=\varphi'(x_j)d_j\) for
\(0\le j<s-1\), and \(d_s=d_0\). These numbers are not zero. In the affine
coordinates \(x_j+d_jz\) the successive factors of the first return map are
\[
 g_j(z)=\frac{\varphi(x_j+d_jz)-x_{j+1}}{d_{j+1}},\qquad
 g_j'=P_je^{Q_j},\qquad0\le j<s .
\]
The polynomials \(Q_j\) are not constant. Write \(\lambda_j=g_j'(0)\). Then
\(\lambda_j=1\) for \(j<s-1\), and \(\lambda_{s-1}=\lambda\). Indices of factors
and charts are taken modulo \(s\). There are convergent germs \(H_j\) with
\(H_j(0)=0\), \(H_j'(0)=1\) and
\begin{equation}\label{eq:phase-conjugacy}
           g_j(H_j(w))=H_{j+1}(\lambda_jw).
\end{equation}
To see this, let \(H_0\) linearize the first return map, and use the first
\(s-1\) equations to define the others. Let \(X\) be the disjoint union of \(s\)
copies of \(\C\), and let \(\g\) map copy \(j\) to copy \(j+1\) by \(g_j\). The
return \(\g^s\) has multiplier \(\lambda\) at zero in each copy.

Fix an integer \(A>2\max_j\deg Q_j+4\). Write \(H_{j,K}\) for the Taylor
polynomial of \(H_j\) of degree \(K\), and put
\[
 R_n=\sup\{R:H_{j,q_n^A}\text{ is univalent on }R\D\text{ for every }j\}.
\]
As in Lemma~\ref{lem:radii-bounded}, \(R_n\) lies between two positive constants
for all sufficiently large \(n\). For the upper bound we use that at least one
\(H_j\) is not linear, since otherwise all factors would be linear by
\eqref{eq:phase-conjugacy}, and we apply the argument to this \(H_j\).

For a convergent denominator \(q_n\) write
\[
 T_j(w)=H_{j,q_n^A}(R_nw),\qquad\zeta_j=T_j^{-1},\qquad D_{j,t}=T_j(t\D),\qquad
 D_j=D_{j,1-4/q_n}.
\]
Let \(D\subset X\) be the union of the \(D_j\), and let \(E=X\setminus D\).

\begin{lemma}\label{lem:entire-charts}
For all sufficiently large \(n\) and all \(j\) the following holds.
\begin{properties}
  \item\label{it:echart-gap} The estimates \eqref{koebe} and
  Lemma~\ref{lem:truncated-chart}\ref{it:chart-gap} hold for \(T_j\). In
  particular \(|T_j(w)|\le Cq_n^2\) for \(|w|\le1-1/(2q_n)\).
  \item\label{it:echart-step}
  \(|\zeta_{j+1}(g_j(T_j(w)))-\lambda_jw|\le e^{-q_n^2/2}\) for
  \(|w|\le1-3/q_n\).
  \item\label{it:echart-orbits} For \(0\le\ell\le q_n\) the set \(\g^\ell(D)\) is
  contained in the union of the \(D_{j,1-3/q_n}\). The part of \(D_j\) that is
  mapped into \(E\) is contained in the image under \(T_j\) of the annulus
  \(1-4/q_n-e^{-q_n^2/2}\le|w|<1-4/q_n\).
\end{properties}
\end{lemma}
\begin{proof}
Part \ref{it:echart-gap} holds because \(T_j\) is univalent on \(\D\) and
\(T_j'(0)=R_n\). By \eqref{eq:phase-conjugacy} the function
\(g_j(T_j(w))-T_{j+1}(\lambda_jw)\) vanishes at zero to order at least
\(q_n^A+1\). By integration of \(P_je^{Q_j}\) along segments and
\ref{it:echart-gap} it is bounded by \(\exp(Cq_n^{2\max_j\deg Q_j})\) on
\(|w|\le1-1/(2q_n)\). So Schwarz's lemma and the choice of \(A\) bound it by
\(e^{-q_n^2}\) on \(|w|\le1-1/q_n\). Now \ref{it:echart-step} and
\ref{it:echart-orbits} follow as in Lemma~\ref{lem:truncated-chart}.
\end{proof}

\subsection{The differential on a union of planes}\label{sec:entire-differential}

Let \(J=1+\sum_j\#S(g_j)\). For \(1\le\ell\le J\) let \(\Pi_{j,\ell}\) be the sum
of the terms of pole order at least three in the Laurent expansion of
\(\zeta_j^{-\ell q_n-2}\dd\zeta_j^2\) at zero, in the coordinate \(z\). We
consider differentials \(\Phi\) on \(X\) whose restriction to copy \(j\) is
\begin{equation}\label{eq:entire-differential}
 \Phi_j=\sum_{\ell=1}^Jc_\ell\Pi_{j,\ell},\qquad\max_\ell|c_\ell|=1 .
\end{equation}
The coefficients \(c_\ell\) are the same on all copies. The condition that none
of the \((g_j)_*\Phi_j\) has a pole in \(\C\setminus\{0\}\) amounts to at most
\(J-1\) homogeneous linear equations by Lemma~\ref{lem:pushforward}. We choose a
normalized solution. The inverse branch of \(g_j\) that fixes zero agrees in the
charts with multiplication by \(\lambda_j^{-1}\) up to order \(q_n^A\). So the
argument for Lemma~\ref{lem:rational-differential} gives
\begin{equation}\label{eq:phase-push}
       (g_j)_*\Phi_j-\Phi_{j+1}
        =\sum_{\ell=1}^Jc_\ell(\lambda_j^{\ell q_n}-1)\Pi_{j+1,\ell} .
\end{equation}

\begin{lemma}\label{lem:entire-contour}
There is a constant \(C>0\) such that the following holds for all sufficiently
large \(n\) and all \(\Phi\) as in \eqref{eq:entire-differential}.
\begin{properties}
  \item\label{it:emass-exterior}
  \(\int_E|\Phi|+\sum_{j,\ell}\int_{\C\setminus D_j}|\Pi_{j,\ell}|\le q_n^C\).
  \item\label{it:emass-escape}
  \(\int_{D\cap\g^{-1}(E)}|\Phi|\le e^{-q_n^2/3}\).
  \item\label{it:ecircle} There is a radius \(s_n\) with
  \(e^{-C/\sqrt{q_n}}\le s_n<1-4/q_n\) such that
  \begin{equation}\label{eq:phase-circle}
                 |\Phi_j(T_j(w))|\ge1
                  \qquad(|w|=s_n,\ 0\le j<s).
  \end{equation}
\end{properties}
\end{lemma}
\begin{proof}
The proof of Lemma~\ref{lem:contour} applies to each \(T_j\) with two changes.
First, the contours are not uniformly bounded, but they are contained in
\(\{|u|\le Cq_n^2\}\) by Lemma~\ref{lem:entire-charts}\ref{it:echart-gap}. This
changes the estimates only by powers of \(q_n\). In particular the kernel
\(u^2/(z^2(z-u))\) for the exterior is still bounded by
\(q_n^C(1+|z|)^{-3}\) for \(z\in\C\setminus D_j\). Second, the radius \(s_n\) has
to be the same for all \(j\). The choice in the proof of
Lemma~\ref{lem:contour}\ref{it:circle} depends only on \(q_n\) and the
common coefficients \(c_\ell\), so it works in every copy.
\end{proof}

Let \(\mu\) be the mass of \(\Phi\), summed over the copies, and let \(\eta\) be
as in Lemma~\ref{lem:exterior-mass}. Define \(L=L_n\) and \(\mathcal S\) as in
Section~\ref{sec:univalence-radii}. For large \(n\in\mathcal S\) the last lemma,
\eqref{eq:phase-push} and \(|1-\lambda^{q_n}|\le2\pi/q_{n+1}\) give
\begin{equation}\label{eq:entire-eta}
                              \eta\le e^{-3L/4}
\end{equation}
as in the proof of Lemma~\ref{lem:rational-orbits}.

\subsection{A preliminary bound for the denominators}\label{sec:preliminary}

The following bound is weaker than Theorem~\ref{thm:brjuno} but has a
short proof. It also holds for rational maps.

\begin{lemma}\label{lem:entire-preliminary}
Let \(\alpha\) be the rotation number of a Siegel cycle of a map in
\(\mathcal R\cup\mathcal{SF}\). Then there is \(C>0\) with
\begin{equation}\label{eq:entire-preliminary}
 \log q_{n+1}\le Cq_n
\end{equation}
for all sufficiently large \(n\).
\end{lemma}
\begin{proof}
First let the map be in \(\mathcal{SF}\). We use exact charts
\(T_j(w)=H_j(r_0w)\) that are univalent on \(2\D\), with a fixed small
\(r_0>0\), and put \(D_j=T_j(\D)\). Then \(\g(D)=D\). We form the principal parts
\(\Pi_{j,\ell}\) in these charts and choose normalized coefficients as above. For
the resulting differential \(\Phi\) again \eqref{eq:phase-push} holds. The representation of \(\Pi_{j,\ell}\) by a
Cauchy integral over the circle of chart radius \(3/4\) gives
\(\int_{\C\setminus D_j}|\Pi_{j,\ell}|\le C^{q_n}\). So
\(\eta\le C^{q_n}/q_{n+1}\).

By Lemma~\ref{lem:entire-growth}\ref{it:returning} there is a fixed disk \(V\) in
copy zero that does not meet \(\overline{D_0}\) and is mapped into \(D_1\) by
\(g_0\). By Lemma~\ref{lem:exterior-mass} we have \(\mu(V)\le\eta\). So
\(|\Phi_0|\le C\eta\) on a smaller disk by the mean-value inequality. The
function \(\Phi_0(1/y)\) is a polynomial in \(y\) of degree at most \(Jq_n+2\).
Therefore it is bounded by \(C^{q_n}\eta\) on every fixed compact set in the
\(y\)-plane. In particular
\[
        |\Phi_0(T_0(w))T_0'(w)^2|\le C^{q_n}\eta\qquad(|w|=1/2).
\]
The coefficient of \(w^{-\ell q_n-2}\) in the Laurent expansion of this function
is \(c_\ell\). One of these coefficients has modulus one, so
\(1\le C^{q_n}\eta\le C^{q_n}/q_{n+1}\), with a larger constant in the last
expression.

If the map is rational, we use the notation of Section~\ref{sec:rational} and one
exact chart \(T(w)=H(r_0w)\). Since \(f(\infty)=0\), a fixed finite disk \(V\)
sufficiently close to infinity does not meet \(\overline{T(\D)}\) and is mapped
into \(T(\D)\). The rest of the argument is the same.
\end{proof}

\subsection{Orbits on a level set}

We return to the polynomial charts and to large \(n\in\mathcal S\). The modulus of
a point of \(X\) is the modulus of its complex coordinate.

\begin{lemma}\label{lem:entire-orbits}
There is \(\kappa>0\) such that the following holds for all sufficiently large
\(n\in\mathcal S\) with \(t=e^{-L/4}\). If \(z\) is a point in copy \(j\) and
\(|\Phi_j(z)|\ge t\), then
\begin{equation}\label{eq:entire-orbits}
 |\g^\ell(z)|\le q_n^{11}\qquad(0\le\ell\le\kappa L/\log q_n).
\end{equation}
\end{lemma}
\begin{proof}
We first bound \(\Phi_j\) near infinity, and then we consider points whose orbits
leave a large disk.

\paragraph{The differential near infinity.}
Every \(D_{j+1}\) contains a fixed disk about zero. We apply
Lemma~\ref{lem:entire-growth}\ref{it:returning} to \(g_j\) with this disk as
\(U\), and obtain disks about points \(z_k\) in copy \(j\). Let \(d=\deg Q_j\) and
\(k_0=\lceil q_n^{5d}\rceil\). For \(k\ge k_0\) the disks do not meet \(D_j\), and
they are mapped into \(D_{j+1}\). By Lemma~\ref{lem:exterior-mass} their mass is
at most \(\eta\), and the mean-value inequality gives
\(|\Phi_j(z_k)|\le C|z_k|^{2C_U}\eta\). Choose an integer \(b\ge2C_U\) and put
\[
                     p_j(y)=y^b\,\Phi_j(1/y).
\]
This is a polynomial of degree at most \(Jq_n+2+b\) that vanishes at zero to order
at least \(b+3\), and \(|p_j(1/z_k)|\le C\eta\) for \(k\ge k_0\).

Let \(I\) be the segment from zero to \(ak_0^{-1/d}\), where \(a\) is the constant
in Lemma~\ref{lem:entire-growth}\ref{it:returning}. Its length is comparable to
\(q_n^{-5}\). The points \(ak^{-1/d}\) with \(k\ge k_0\) divide it into intervals
of length \(O(q_n^{-10})\) and differ from \(1/z_k\) by \(O(q_n^{-10}\log q_n)\).
Let \(M_I=\sup_I|p_j|\). By Markov's inequality for polynomials, applied to real
parts of constant multiples of \(p_j\) and its derivatives, we have
\(\sup_I|p_j^{(h)}|\le(Cq_n^7)^hM_I\) for all \(h\ge0\). For \(y\in I\) and
complex \(u\) with \(|u|=O(q_n^{-10}\log q_n)\) Taylor expansion gives
\[
 |p_j(y+u)-p_j(y)|\le M_I\bigl(\exp(Cq_n^7|u|)-1\bigr)=o(M_I).
\]
So the values at the points \(1/z_k\) yield \(M_I\le C\eta+o(M_I)\), and
\(M_I\le C\eta\). Taylor expansion at zero then shows that \(|p_j|\le C\eta\) for
\(|y|\le q_n^{-8}\). Since \(p_j\) vanishes to order \(b+3\) at zero, the maximum
principle gives
\begin{equation}\label{eq:near-infinity}
 |\Phi_j(z)|\le Cq_n^{8(b+3)}\eta\,|z|^{-3}\qquad(|z|\ge q_n^{10}).
\end{equation}

\paragraph{Orbits that escape.}
Let \(V\subset X\) be the union of the sets \(\{|z|>q_n^{10}\}\) in all copies.
Then \(\mu(V)\le q_n^C\eta\) by \eqref{eq:near-infinity}. As in the proof of
Lemma~\ref{lem:rational-orbits}, iteration of Lemma~\ref{lem:exterior-mass} gives
\(\mu(E\cap\g^{-\ell}(V))\le(q_n^C+\ell)\eta\).

Let \(z\) be a point in copy \(j\), and let \(\ell\le q_n\) be the first index with
\(|\g^\ell(z)|>q_n^{11}\). We claim that \(\g^\ell\) maps the disk of radius
\(q_n^{-C(\ell+1)}\) about \(z\) into \(V\). For \(\ell=0\) this is clear. For
\(\ell\ge1\) the points \(\g^i(z)\) with \(i<\ell\) have modulus at most
\(q_n^{11}\). So by Lemma~\ref{lem:entire-growth}\ref{it:growth} the derivative of
the factor applied at \(\g^i(z)\), \(i<\ell-1\), is at most \(q_n^C\) on a disk of
radius \(q_n^{-C}\) about this point. Let \(u=\g^{\ell-1}(z)\), and let \(g_i\) be
the last factor. Its derivative is at most \(q_n^C(1+|g_i(u)|)\) on such a disk.
On a smaller disk of radius \(q_n^{-C'}\) about \(u\) the values of \(g_i\)
therefore differ from \(g_i(u)\) by at most \(|g_i(u)|/2\), and they lie in \(V\).
We pull this disk back with the Lipschitz bounds for the previous factors, which
proves the claim.

By Lemma~\ref{lem:entire-charts} the points of \(\g^\ell(D)\) have modulus at most
\(Cq_n^2\). So the disk about \(z\) is contained in \(E\cap\g^{-\ell}(V)\), and the
mean-value inequality gives \(|\Phi_j(z)|\le q_n^{C(\ell+1)}\eta\). If
\(\kappa>0\) is sufficiently small, then by \eqref{eq:entire-eta} this is less than
\(e^{-L/4}\) for \(\ell\le\kappa L/\log q_n\).
\end{proof}

\subsection{Taylor coefficients of observables}

Let \(n_1<n_2<n\) be consecutive elements of \(\mathcal S\), and let
\(\hat q=q_\nu\) be the largest convergent denominator with
\(\hat q\le q_n^{1/10}\). Since \(q_n\ge\exp(q_{n_2}^{3/4})\), we have
\(\hat q\ge q_{n_2}\) if \(q_{n_1}\) is large. Since
\(q_{\nu+1}>q_n^{1/10}\), Lemma~\ref{lem:entire-preliminary} gives
\begin{equation}\label{eq:qhat}
                 \log q_n\le10\log q_{\nu+1}\le C\hat q .
\end{equation}

For \(1\le k<\hat q\) take the coefficients \(a_{k\ell}\) of
Lemma~\ref{lem:interpolation} with \(m=\hat q\) and put \(N=2\hat q\).
Since \(\hat q\le q_n^{1/10}\) and \(L\ge q_n^{3/4}\), we have
\(sN+2\le\kappa L/\log q_n\) for large \(n\).

On copy \(j\) we consider the \emph{observables}
\[
   \psi(z)=z\qquad\text{and}\qquad\psi(z)=e^{aQ_j(z)}-e^{aQ_j(0)}
                                    \quad(0\le a\le1).
\]

\begin{prop}\label{prop:entire-coeff}
Let \(\gamma=1/(4(J+2))\). There is a constant \(C_1\) such that for
\[
 \rho_n=R_n\exp\left(\gamma\frac{L_n}{q_n}-\frac{C_1}{\sqrt{q_n}}\right)
\]
and for every copy \(j\), every observable \(\psi\) on it and
\(1\le k<\hat q\), the coefficient \([w^k](\psi\circ H_j)\) of \(w^k\) in
\(\psi\circ H_j\) satisfies
\begin{equation}\label{eq:entire-coeff}
 \bigl|[w^k](\psi\circ H_j)\bigr|\,\rho_n^k\le\hat q^C .
\end{equation}
\end{prop}
\begin{proof}
Let \(U_j=\{|\Phi_j|>t\}\cup\{0\}\) and
\[
 \B_\psi(z)=\sum_{\ell=0}^{N-2}a_{k\ell}\,\psi(\g^{s\ell}(z)),\qquad
 \mathcal{W}(z)=\sum_{\ell=0}^{sN+1}
      \bigl(C_0\log q_n-Q_{j+\ell}(\g^\ell(z))\bigr)^{1/2} .
\]
We use \(\mathcal{W}\) to compensate for the growth of \(\psi\) along the orbits.

\paragraph{The function \(\mathcal{W}\).}
The points \(\g^\ell(z)\) with \(0\le\ell\le sN+2\) have modulus at most
\(q_n^{11}\) if \(z\in\overline{U_j}\), by \eqref{eq:entire-orbits}, and at most
\(Cq_n^2\) if \(z\in D_j\). By the first inequality in
Lemma~\ref{lem:entire-growth}\ref{it:growth} the real parts of the
\(Q_{j+\ell}(\g^\ell(z))\) in \(\mathcal{W}\) are at most \(C\log q_n\). So if \(C_0\) is
large, then the numbers under the square roots have real part at least
\(\frac12C_0\log q_n\) on \(\overline{U_j}\) and on \(D_j\). We take the principal
branches. Their values lie in the sector \(|\arg w|<\pi/4\). So \(\mathcal{W}\) is
holomorphic and has no zeros near \(\overline{U_j}\) and on \(D_j\), and
\(|\mathcal{W}|^2\) is at least a constant times
\(|C_0\log q_n-Q_{j+\ell}(\g^\ell(z))|\) for each \(\ell\). The lower bound for
the real part shows that this also controls \(|Q_{j+\ell}(\g^\ell(z))|\). Since
the polynomials \(Q_{j+\ell}\) are not constant, \(1+|\g^\ell(z)|\) is at most a
constant times a fixed power of \(|\mathcal{W}|\) for every \(\ell\) in the sum.

\paragraph{The quotient.}
For the exponential observables we use
\[
 |e^{aQ_j(z)}|\le1+|e^{Q_j(z)}|\le C(1+|z|)^C(1+|g_j(z)|)
\]
at the points \(\g^{s\ell}(z)\). So there is a fixed integer \(K_0\) with
\(|\B_\psi/\mathcal{W}^{K_0}|\le C\) on \(\overline{U_j}\) for all observables, uniformly in
\(a\). By \eqref{eq:phase-conjugacy}, \(H_j\) linearizes \(\g^s\) on
copy \(j\). Applying \eqref{eq:projection} to this return gives
\[
 \frac{\B_\psi(T_j(w))}{\mathcal{W}(T_j(w))^{K_0}}
  =\frac{R_n^k}{\mathcal{W}(0)^{K_0}}\,[w^k](\psi\circ H_j)\,w^k+O(w^{k+1}).
\]

\paragraph{The maximum principle.}
The set \(U_j\) is bounded, since \(\Phi_j(z)=O(|z|^{-3})\) at infinity. As in the
proof of Proposition~\ref{gain} we apply the maximum principle on \(U_j\) to
\((\B_\psi/\mathcal{W}^{K_0})^{Jq_n+2}\Phi_j^k\). By \eqref{eq:phase-circle} the quotient
\(\B_\psi/\mathcal{W}^{K_0}\) is at most \(Ct^{k/(Jq_n+2)}\) on the curve
\(T_j(\{|w|=s_n\})\). It is holomorphic on \(D_j\), which contains the closed
domain bounded by this curve. Moreover
\(|\mathcal{W}(0)|^{K_0}\le C\bigl((sN+2)\sqrt{\log q_n}\bigr)^{K_0}\le\hat q^C\) by
\eqref{eq:qhat}. Now Cauchy's estimate on \(|w|=s_n\) gives
\eqref{eq:entire-coeff}, if \(C_1\) is so large that
\(\rho_n\le R_ns_nt^{-1/(Jq_n+2)}\).
\end{proof}

\subsection{Univalence in all charts}

\begin{lemma}\label{lem:entire-recover}
Let \(\rho_n\) be as in Proposition~\ref{prop:entire-coeff}. For all sufficiently
large \(q_{n_1}\),
\begin{equation}\label{eq:entire-gain}
 \log R_{n_1}\ge\log R_n+\gamma\frac{L_n}{q_n}-C_1q_n^{-1/2}
                         -\hat q^{-1/4}-q_{n_1}^{-1/3}.
\end{equation}
\end{lemma}
\begin{proof}
The radius \(\rho_n\) lies between two positive constants. Let
\(\vartheta=\hat q^{-1/4}\) and \(Y_j(w)=H_{j,\hat q-1}(\rho_nw)\). We first show
that all \(Y_j\) are univalent on \(e^{-\vartheta}\D\).

\paragraph{The exponentials.}
For \(0\le a\le1\) let \(\Theta_{j,a}\) be the Taylor polynomial of
\(e^{aQ_j(Y_j)}\) of degree \(\hat q-1\). By \eqref{eq:entire-coeff} the
coefficients of \(Y_j\) and \(\Theta_{j,a}\) are at most \(\hat q^C\), uniformly
in \(j\) and \(a\). Differentiation with respect to \(a\) gives
\[
        \partial_a\Theta_{j,a}=Q_j(Y_j)\Theta_{j,a}
                 +O\bigl(e^{-c\hat q^{3/4}}\bigr)\qquad(|w|\le e^{-\vartheta/2}),
\]
because the error consists of terms of degree at least \(\hat q\) in a product of
polynomials of degree \(O(\hat q)\) with coefficients at most \(\hat q^C\). Fix
\(w\), and let \(\xi=Q_j(Y_j(w))\). If \(\Re\xi\le0\), then we integrate this
equation from \(\Theta_{j,0}=1\). If \(\Re\xi\ge0\), then we integrate backward
from \(a=1\) and get \(1=e^{-\xi}\Theta_{j,1}(w)+O(e^{-c\hat q^{3/4}})\), so
\(|e^\xi|\le2|\Theta_{j,1}(w)|\le\hat q^C\). In both cases we obtain
\begin{equation}\label{eq:entire-exp}
 |e^{Q_j(Y_j(w))}|\le\hat q^C,\qquad
 |e^{Q_j(Y_j(w))}-\Theta_{j,1}(w)|\le e^{-c\hat q^{3/4}}
                                \qquad(|w|\le e^{-\vartheta/2}).
\end{equation}

\paragraph{The conjugacy equation.}
Let \(\mathcal E_j(w)=Y_{j+1}(\lambda_jw)-g_j(Y_j(w))\). Since
\(g_j'=P_je^{Q_j}\), the derivative of \(g_j(Y_j)\) differs from the polynomial
\(P_j(Y_j)Y_j'\Theta_{j,1}\) by \(O(e^{-c\hat q^{3/4}})\) on
\(|w|\le e^{-\vartheta/2}\). By \eqref{eq:phase-conjugacy} the Taylor coefficients
of this polynomial up to degree \(\hat q-2\) agree with those of the derivative of
\(Y_{j+1}(\lambda_jw)\), and its other terms are exponentially small on this disk.
Since \(\mathcal E_j(0)=0\), integration gives
\begin{equation}\label{eq:entire-error}
 |\mathcal E_j(w)|+|\mathcal E_j'(w)|\le e^{-c\hat q^{3/4}}
             \qquad(|w|\le e^{-\vartheta}).
\end{equation}

\paragraph{Divided differences.}
Suppose that \(Y_j(u)=Y_j(v)\) with \(u\ne v\) and \(|u|,|v|\le e^{-\vartheta}\).
We multiply \(u\) and \(v\) successively by \(\lambda_j,\lambda_{j+1},\ldots\) and
consider in each step the difference of the values of the corresponding chart
\(Y_i\), divided by \(u-v\). In the first step it is zero. If in some step the two
values of \(Y_i\) have distance at most \(\hat q^{-C_2}\) with a large constant
\(C_2\), then the derivative of \(g_i\) is at most \(\hat q^C\) on the segment
between them. This follows from \eqref{eq:entire-exp} at one endpoint and
\(g_i'=P_ie^{Q_i}\), because \(Q_i\) changes by at most one on this segment. By
\eqref{eq:entire-error} the next divided difference is then at most \(\hat q^C\)
times the present one plus \(e^{-c\hat q^{3/4}}\). In \(s\lfloor\sqrt{\hat q}\rfloor\)
steps the factors multiply to at most \(\exp(O(\sqrt{\hat q}\log\hat q))\). So by
induction all divided differences up to this step are at most
\(e^{-c\hat q^{3/4}}\), and the condition on the distance is satisfied in each step.

\paragraph{Interpolation.}
Consider the polynomial
\[
             \delta(x)=\frac{Y_j(xu)-Y_j(xv)}{x(u-v)},\qquad\delta(0)=\rho_n .
\]
It is bounded by \(\hat q^C\) on the disk \(|x|\le e^{\vartheta/2}\). Let
\(\hat N=\lfloor\sqrt{\hat q}\rfloor\). At the points \(\lambda^\ell\) with
\(0\le\ell<\hat N\), which belong to the returns to copy \(j\), we have shown that
\(|\delta|\le e^{-c\hat q^{3/4}}\). The distances between these points are at least
\(c/\hat q\), since \(\hat q\) is a convergent denominator. So the Lagrange
interpolation polynomial for these values is at most
\(\hat N(C\hat q)^{\hat N}e^{-c\hat q^{3/4}}=o(1)\) on
\(|x|\le e^{\vartheta/2}\). We subtract it from \(\delta\), divide the difference
by the \(\hat N\) Blaschke factors of the disk \(|x|<e^{\vartheta/2}\) with zeros
at these points, and apply the maximum principle. At zero this gives
\[
       \rho_n\le o(1)+\hat q^Ce^{-\hat N\vartheta/2}=o(1),
\]
since \(\hat N\vartheta\) is comparable to \(\hat q^{1/4}\). This contradicts the
lower bound for \(\rho_n\). So all \(Y_j\) are univalent on \(e^{-\vartheta}\D\).

\paragraph{Truncation.}
It remains to pass to the Taylor polynomials of degree \(q_{n_1}^A\), which is at
most \(\hat q-1\). Let \(\widetilde Y_j\) be the univalent map on \(\D\) with
\(\widetilde Y_j'(0)=1\) that is a multiple of \(Y_j(e^{-\vartheta}w)\). Its
coefficients are bounded by \(Ck^2\) by the growth theorem and Cauchy's estimate.
Let \(r=\exp(-q_{n_1}^{-1/3})\). The derivative of the sum of the terms of degree
larger than \(q_{n_1}^A\) is \(o((1-r)^2)\) on \(r\D\). On the other hand
\[
 |\widetilde Y_j(u)-\widetilde Y_j(v)|\ge c(1-r)^2|u-v|
                    \qquad(u,v\in r\D).
\]
To see this, we apply the lower bound in the growth theorem after a disk
automorphism that takes zero to \(u\), and use
\((1-|u|^2)|\widetilde Y_j'(u)|\ge c(1-r)^2\) from Koebe distortion. So the
truncated polynomials are still injective on \(r\D\). In the original coordinate
this means that \(R_{n_1}\ge\rho_ne^{-\vartheta}r\). Taking logarithms we get
\eqref{eq:entire-gain}.
\end{proof}

\begin{proof}[Proof of necessity in Theorem~\ref{thm:brjuno} for \(\mathcal{SF}\)]
We have \(\hat q\ge q_{n_2}\ge q_{n_1}\). So \eqref{eq:entire-gain} gives the
estimate \eqref{target} with the error term \(Cq_{n_1}^{-1/4}\) instead of
\(Cq_{n_1}^{-1/3}\). The proof is completed as in
Section~\ref{sec:univalence-radii}.
\end{proof}

\section{A second proof of small cycles}\label{sec:small-cycles}

\subsection{Cycles for compositions of entire functions}\label{sec:qd-returns}

We prove the statement of Proposition~\ref{prop:area-cycles} again, for rational
maps and compositions of structurally finite entire functions. We need
compositions because the first return map of a structurally finite function need
not be structurally finite.

\begin{prop}\label{prop:quantitative}
Let \(f\) be a rational map of degree at least two, or a finite composition of
structurally finite entire functions fixing zero, at least one of which is not
affine. Suppose that \(f(0)=0\) and \(f'(0)=\lambda=e^{2\pi i\alpha}\) with
\(\alpha\) irrational. There is a constant \(C_f>0\) such that, for every
sufficiently large \(n\) with
\[
                    \log q_{n+1}>C_fq_n\log q_n,
\]
the map \(f\) has a cycle of exact period \(q_n\) in
\(\{|z|<C_fq_n^{-2}\}\).
\end{prop}

By Proposition~\ref{prop:threshold-sharpness} the order \(q_n\log q_n\) is sharp
for cycles of this size, even for quadratic polynomials.

\begin{proof}[Proof of Theorem~\ref{thm:main} for \(\mathcal R\cup\mathcal{SF}\)]
Let \(\Gamma\) be a Cremer cycle of period \(s\) of a map
\(\varphi\in\mathcal R\cup\mathcal{SF}\), and let \(f\) be its first return map.
If \(\varphi\) is rational, then \(f\) is a rational map of degree
\((\deg\varphi)^s\ge2\). If \(\varphi\) is entire, we take \(x_0\in\Gamma\), put
\(x_k=\varphi^k(x_0)\) and use the coordinate \(z\mapsto z-x_0\). Then
\(f=g_s\circ\cdots\circ g_1\) with
\[
 g_{k+1}(z)=\varphi(x_k+z)-x_{k+1},\qquad0\le k<s .
\]
These factors fix zero because \(x_s=x_0\). They are structurally finite and not
affine, since \(\varphi'=Pe^Q\) implies
\(g_{k+1}'(z)=P(x_k+z)e^{Q(x_k+z)}\). So in both cases
Proposition~\ref{prop:quantitative} gives the hypothesis of
Proposition~\ref{prop:reduction} with \(A=1\).
\end{proof}

We prove Proposition~\ref{prop:quantitative} in the rest of this section.

\subsection{A differential with almost invariant principal part}\label{sec:almost-invariant}

For rational \(f\) we may assume that \(f(\infty)=0\), as in
Section~\ref{sec:univalence-radii}. The change of coordinate only
affects the constant \(C_f\) in Proposition~\ref{prop:quantitative}.

Let \(r=c/q_n^2\) be the radius in Lemma~\ref{lem:local}, and let
\(F=f^{q_n}\). Suppose that \(F\) has no fixed point in \(4r\D\) other than zero.
We will show that \(\log q_{n+1}\le Cq_n\log q_n\) with a constant that depends
only on \(f\). Then the proposition follows from
Lemma~\ref{lem:local}\ref{it:period}. By
Lemma~\ref{lem:local}\ref{it:harnack} we have
\begin{equation}\label{eq:close-iterate}
 |F(z)-z|\le\varepsilon|z|\quad(|z|\le2r),\qquad
 \varepsilon\le Cq_{n+1}^{-1/3}.
\end{equation}

By \eqref{eq:singular-composition} the set \(S(F)\) is contained in the union of
the \(f^j(S(f))\) with \(0\le j<q_n\). So it has at most \(N-1\) points, where
\(N=q_n\cdot\#S(f)+1\). Consider the \(N\)-dimensional space of differentials
\begin{equation}\label{eq:differential}
 \Phi=\sum_{\ell=1}^Nb_\ell z^{-\ell-2}\dd z^2 .
\end{equation}
Their only pole in the plane is zero, and they have at most a simple pole at
infinity. So Lemma~\ref{lem:pushforward} applies to \(F\) and \(\Phi\). The
condition that \(F_*\Phi\) has no poles in \(\C\setminus\{0\}\) amounts to at most
\(N-1\) homogeneous linear equations for the \(N\) coefficients. We choose a
solution with \(\max_\ell|b_\ell|=1\).

Then \(F_*\Phi-\Phi\) again has the form \eqref{eq:differential}, with
coefficients \(\beta_j\) in place of \(b_j\). To see this, subtract its terms of
pole order at least three at zero. The remainder has at most a double pole at
zero and a simple pole at infinity, so it vanishes by Lemma~\ref{lem:pole-count}.

We compute \(\beta_j\) as a residue. The coefficient of \(w^{-j-2}\) is the
residue at zero after multiplication by \(w^{j+1}\). Since \(j\ge1\), poles of
order at most two do not contribute. So by
Lemma~\ref{lem:pushforward}\ref{it:push-zero} the pushforward contributes only
through the inverse branch fixing zero. With the change of variables \(w=F(z)\)
on this branch we get
\begin{equation}\label{eq:residue}
 \beta_j=\Res_{z=0}
 \left[
 \left(\frac{F(z)^{j+1}}{F'(z)}-z^{j+1}\right)
 \sum_{\ell=1}^Nb_\ell z^{-\ell-2}\right],\qquad1\le j\le N .
\end{equation}
By \eqref{eq:close-iterate} and Cauchy's estimate \(|F'-1|\le2\varepsilon\) on
\(|z|\le r\). So on the circle \(|z|=r\) we have
\[
 \left|\frac{F(z)^{j+1}}{F'(z)}-z^{j+1}\right|
       \le C^N\varepsilon r^{j+1},
\]
and the sum in \eqref{eq:residue} is at most \(Nr^{-N-2}\). This gives
\begin{equation}\label{eq:beta}
              |\beta_j|\le C^N\varepsilon r^{j-N}.
\end{equation}

Let \(D=r\D\), let \(E\) be its complement in the domain of \(F\), and let
\(\mu\) be the mass of \(\Phi\). We apply Lemma~\ref{lem:exterior-mass} with
\(\g=F\) and \(W=\varnothing\). By \eqref{eq:beta} and integration in polar
coordinates,
\[
                  \int_E|F_*\Phi-\Phi|\le C^N\varepsilon r^{-N} .
\]
By \eqref{eq:close-iterate} the part of \(D\) that is mapped to \(E\) lies in the
annulus \(r/(1+\varepsilon)\le|z|<r\), and its mass is at most
\(C^N\varepsilon r^{-N}\) as well. So the lemma gives
\begin{equation}\label{eq:upper}
               \mu(E\cap F^{-1}(D))\le C^N\varepsilon r^{-N}.
\end{equation}

\subsection{The mass of a returning region}

We need a lower bound for the left-hand side of \eqref{eq:upper}. If \(V\subset E\)
and \(f(V)\subset\frac r3\D\), then \(V\subset F^{-1}(D)\), since the next
\(q_n-1\) iterates of a point of \(\frac r3\D\) stay in \(D\) by
Lemma~\ref{lem:local}\ref{it:orbit}.

\begin{lemma}\label{lem:returning-mass}
Let \(\Phi\) be as in \eqref{eq:differential} with \(\max_\ell|b_\ell|=1\). Let
\(V\) be a measurable set whose image under \(z\mapsto1/z\) contains a disk
\(B(y_0,\rho)\) with \(|y_0|\le B_0\) and \(0<\rho\le1\). Then
\begin{equation}\label{eq:polynomial-mass}
                         \mu(V)\ge\rho^2(\rho/C)^N,
\end{equation}
where \(C\) depends only on \(B_0\).
\end{lemma}
\begin{proof}
In the coordinate \(y=1/z\) we have \(\Phi=y^{-1}p(y)\dd y^2\) with
\(p(y)=\sum_{\ell=1}^Nb_\ell y^{\ell-1}\). So the integral of \(|p|\) over
\(B(y_0,\rho)\) is at most \((B_0+1)\mu(V)\). By the mean-value inequality
\(|p|\le C\mu(V)/\rho^2\) on the concentric disk of half the radius. Cauchy's
estimates for the Taylor coefficients of \(p\) at \(y_0\) give
\[
           \max_{|y|=1}|p(y)|\le(C/\rho)^N\mu(V)/\rho^2 .
\]
This maximum is at least one, since one of the coefficients of \(p\) has modulus
one.
\end{proof}

\begin{proof}[Proof of Proposition~\ref{prop:quantitative}]
We look for a set \(V\subset E\) with \(f(V)\subset\frac r3\D\) to which
Lemma~\ref{lem:returning-mass} applies with \(\rho\ge cr\) and a constant \(B_0\)
that does not depend on \(n\). There are three cases.

\paragraph{Rational maps.}
Since \(f(\infty)=0\), we have \(|f(1/y)|\le C|y|\) near \(y=0\). We take
\(V=\{1/y:|y|<c'r\}\) with a small constant \(c'>0\).

\paragraph{Entire maps with a second preimage of zero.}
Let \(f=g_k\circ\cdots\circ g_1\) with structurally finite factors that fix zero.
We compose affine factors at the beginning with the factor that follows them. So
we can assume that \(g_1\) is not affine. The composition of the other factors
fixes zero and is Lipschitz near zero. Suppose that \(g_1(z_*)=0\) for some
\(z_*\ne0\). Then \(f\) maps the disk \(V\) of radius \(c'r\) about \(z_*\) into
\(\frac r3\D\) if \(c'>0\) is sufficiently small. The image of \(V\) under
\(z\mapsto1/z\) contains a disk of radius \(c''r\) about \(1/z_*\).

\paragraph{Entire maps with a unique preimage of zero.}
Now suppose that \(g_1^{-1}(0)=\{0\}\). The zero of \(g_1\) at zero is simple
since \(f'(0)\ne0\), and \(g_1\) is not affine. So \(g_1\) is transcendental, and
\(g_1'=Pe^Q\) with \(\deg Q\ge1\). Let \(V\) be the disk of radius one about
\(z_*\) in Lemma~\ref{lem:entire-growth}\ref{it:unique}, and put \(T=|z_*|\).
Then \(|g_1|=o(r)\) on \(V\) and \(T\to\infty\) as \(r\to0\). So \(V\subset E\) and
\(f(V)\subset\frac r3\D\) for large \(n\). The image of \(V\) under
\(z\mapsto1/z\) contains the disk of radius \(1/(4T^2)\) about \(1/z_*\), because
in this disk \(|y|\ge1/(2T)\) and \(|1/y-z_*|\le2T^2|y-1/z_*|<1\). This radius is
at least \(c(\log(1/r))^{-2/\deg Q}\) and so larger than \(r\) for large \(n\).

\paragraph{Conclusion.}
In each case \eqref{eq:polynomial-mass} and \eqref{eq:upper} give
\[
           \exp\bigl(-CN\log(1/r)\bigr)
           \le\mu(V)\le C^N\varepsilon r^{-N}.
\]
Since \(N=O(q_n)\) and \(r=c/q_n^2\), this implies that
\(\log(1/\varepsilon)\le Cq_n\log q_n\). By \eqref{eq:close-iterate} the same
bound holds for \(\log q_{n+1}\), with a larger constant.
\end{proof}

\clearpage
\appendix
\makeatletter\renewcommand*{\toclevel@section}{0}\makeatother
\addtocontents{toc}{\protect\addvspace{1.6em}}
\section{Sharpness of the threshold for small cycles}\label{sec:threshold}
\markright{Appendix~\thesection\enspace\textperiodcentered\enspace Sharpness of the threshold for small cycles}

Propositions~\ref{prop:area-cycles} and~\ref{prop:quantitative} give a cycle of
period \(q_n\) in a disk of radius \(O(q_n^{-2})\) if \(\log q_{n+1}\) is larger
than a constant times \(q_n\log q_n\). We show that this order is sharp for the
quadratic polynomials \(P_\beta(z)=e^{2\pi i\beta}z+z^2\).

\begin{prop}\label{prop:threshold-sharpness}
There is an irrational number \(\alpha\) such that \(P_\alpha\) has a Cremer
point at zero and the convergents \(p_n/q_n\) of \(\alpha\) satisfy, along an
infinite subsequence,
\[
 \log q_{n+1}\sim q_n\log q_n,\qquad
 P_\alpha^{q_n}(z)\ne z\quad(0<|z|\le q_n^{-3/2}).
\]
\end{prop}

For every \(C>0\) the disk of radius \(Cq_n^{-2}\) is contained in the disk of
radius \(q_n^{-3/2}\) for all large \(n\). So no threshold of order
\(o(q_n\log q_n)\) suffices in Propositions~\ref{prop:area-cycles}
and~\ref{prop:quantitative}, even with constants that depend on the map. This is
consistent with Ch\'eritat's criterion \cite[Theorem~1.1]{CheritatExplosion},
which gives small cycles without prescribing this rate of shrinkage.

\begin{proof}
We construct the continued fraction of \(\alpha\) step by step. Fix the first
partial quotients and complete them by an infinite sequence of ones to a number
\(\theta\) of bounded type. In one step we replace the tail of \(\theta\) by a
long string of ones followed by one large partial quotient. The estimates in this
step may depend on \(\theta\), but they will hold for every irrational number
whose continued fraction starts in this way.

\paragraph{Control near \(\theta\).}
Write \(F_\beta=P_\beta^q\) for \(\beta\in\C\). There are constants
\(c,r,M>0\) such that for every integer \(q\ge1\)
\begin{equation}\label{eq:threshold-chart}
 |F_\beta(z)|\le M
 \qquad(|\beta-\theta|\le c/q,\ |z|\le r).
\end{equation}
To see this, let \(H\) be a linearizing map of \(P_\theta\) at zero, which exists
by Siegel's theorem \cite{Siegel}. Choose \(s>0\) such that \(H\) is univalent on
a neighborhood of \(2s\overline\D\). For \(\beta\) near \(\theta\) the map
\(H^{-1}\circ P_\beta\circ H\) is defined on \(2s\overline\D\). It differs from
\(w\mapsto e^{2\pi i\theta}w\) by at most \(K|\beta-\theta|\), since it depends
holomorphically on \(\beta\). Choose \(c\) with \(Kc<s\) and \(r\) with
\(r\overline\D\subset H(s\D)\). If we start in \(s\D\), then the modulus
increases by at most \(Kc/q\) in each step, so the first \(q\) iterates stay in
\(2s\D\). This gives \eqref{eq:threshold-chart} with
\(M=\max_{|w|\le2s}|H(w)|\).

\paragraph{The rational parameter.}
Let \(p/q=p_n/q_n\) be a convergent of \(\theta\) with large \(q\). Since
\(|\theta-p/q|<q^{-2}\), the estimate \eqref{eq:threshold-chart} holds for
\(|\beta-p/q|\le c/(2q)\). We have \(F_{p/q}(z)-z=O(z^{q+1})\). In fact
\(F_{p/q}'(0)=1\), and if the first nonlinear term has degree \(k\), then
\(e^{2\pi i(k-1)p/q}=1\) because \(F_{p/q}\) commutes with \(P_{p/q}\). So
\(k\ge q+1\). The maximum principle for \((F_{p/q}(z)-z)/z^{q+1}\) gives
\begin{equation}\label{eq:threshold-resonance}
 |F_{p/q}(z)-z|\le C_\theta|z|\left(\frac{|z|}r\right)^q
 \qquad(|z|\le r).
\end{equation}

\paragraph{The next denominator.}
Let \(\alpha\) agree with \(\theta\) up to the chosen convergent and have the next
partial quotient \(q^{q-1}\). Then
\[
 Q=q_{n+1}=q^q+q_{n-1},\qquad
 \frac1{Q+q}<|q\alpha-p|<\frac1{Q}.
\]
For large \(q\) the segment from \(p/q\) to \(\alpha\) lies in
\(|\beta-p/q|\le c/(4q)\). Cauchy's estimate in \(\beta\) gives
\(|\partial_\beta F_\beta(z)|\le4Mq/c\) there for \(|z|\le r\). Since
\(|\alpha-p/q|<1/(qQ)\), it follows that
\(|F_\alpha-F_{p/q}|\le C_\theta/Q\) for \(|z|\le r\). The linear coefficient of
this difference is \(\delta=e^{2\pi iq\alpha}-1\), and
\[
 \frac2{Q}\le\frac4{Q+q}\le|\delta|\le\frac{2\pi}{Q}.
\]
If we subtract \(\delta z\), then the difference vanishes at zero to order at
least two. So the maximum principle gives
\[
 |F_\alpha(z)-F_{p/q}(z)-\delta z|
 \le\frac{C_\theta|z|^2}{Q}\qquad(|z|\le r).
\]
Combining this with \eqref{eq:threshold-resonance} we obtain for
\(0<|z|\le q^{-3/2}\)
\[
 \frac{Q|F_\alpha(z)-z|}{|z|}
 \ge2-C_\theta q^{-3/2}
       -C_\theta Q\left(\frac{q^{-3/2}}r\right)^q .
\]
Since \(Q\le2q^q\), the last term is at most \(2C_\theta(r\sqrt q)^{-q}\) in
absolute value. So the lower bound is positive for all sufficiently large \(q\),
uniformly in the remaining partial quotients of \(\alpha\).

\paragraph{Construction of \(\alpha\).}
Start with any first partial quotients. Append ones until we reach a convergent
for which the preceding estimates hold, and then append the partial quotient
\(q^{q-1}\). Repeat this with the longer sequence and a new number \(\theta\).
Since the estimates hold for every continuation, each step preserves what we have
shown before about fixed points. The resulting irrational number \(\alpha\) has
the required subsequence with \(\log q_{n+1}\sim q_n\log q_n\). In particular
\(\alpha\notin\mathcal B\), so zero is a Cremer point of \(P_\alpha\) by
Yoccoz's theorem \cite{Yoccoz}.
\end{proof}

\section{Finiteness of nonrepelling cycles}\label{sec:nonrepelling}
\markright{Appendix~\thesection\enspace\textperiodcentered\enspace Finiteness of nonrepelling cycles}

In Section~\ref{sec:reduction} we used only the finiteness of the number of
nonrepelling cycles. The bound below is a consequence of Epstein's
Fatou--Shishikura inequality for finite type maps, stated in
\cite[slide~31]{EpsteinFiniteType}. See also
\cite[Introduction]{AstorgBianchiHorn}. For the whole class \(\Speiser\)
the only source for a proof of finiteness that we know is his Ph.D. thesis
\cite{EpsteinTowers}. For the convenience of the reader we include a short
direct proof, which adapts the comparison of masses in
\cite[Lemma~4]{ep}.

\begin{theorem}[Epstein]\label{thm:finite-nonrepelling}
Let \(\varphi\in\Speiser\) and let \(S\) be its set of finite singular values.
Then \(\varphi\) has at most \(\#S\) nonrepelling cycles.
\end{theorem}
\begin{proof}
We work in the original plane. The set \(S\) is nonempty, since otherwise
\(\varphi\) would give a connected covering of \(\C\) after removal of
its poles. Such a covering is one-to-one, contrary to Picard's theorem.

Suppose there are \(k>\#S\) distinct nonrepelling cycles, of which \(h\)
are superattracting. Let \(T\) be their union and \(N=\#T\ge k\ge2\).
Each superattracting cycle contains a critical value, so
\(\#(S\cap T)\ge h\).

\paragraph{An invariant differential.}
Consider the quadratic differentials
\[
 \Phi=\sum_{x\in T}\left(\frac{a_x}{(z-x)^2}+\frac{b_x}{z-x}\right)\dd z^2
\]
with \(a_x\) constant along each cycle and zero on the superattracting
cycles. We allow at most a simple pole at infinity, so the coefficients
of \(z^{-1}\) and \(z^{-2}\) in the expansion at infinity must vanish.
This leaves a space of dimension at least \(N+k-h-2\).

Let \(\varphi_*\Phi\) be the sum of the pullbacks \(g^*\Phi\) over the local
inverse branches \(g\) of \(\varphi\), as in Section~\ref{sec:pushforward}. We
claim that \(\Phi-\varphi_*\Phi\) has at most simple poles, all in
\(T\cup S\cup\{\infty\}\). Preimages of small disks about points of
\(\C\setminus(T\cup S)\) avoid a neighborhood of \(T\), so the sum converges
absolutely and locally uniformly there, as in the proof of
Lemma~\ref{lem:pushforward}. Near a point \(y\) of a chosen cycle with
nonzero multiplier, separate the inverse branch taking \(y\) to its
predecessor \(x\). Its pullback has the same double-pole coefficient
\(a_x=a_y\) as \(\Phi\). The other sheets avoid a neighborhood of \(T\),
so their sum has finite mass near \(y\) and at most a simple pole there.
At a point of a superattracting cycle the entire pushforward has finite
mass locally, since \(\Phi\) has at most a simple pole at the predecessor
and the preimage of a small disk avoids all other points of \(T\).
The same finite mass argument applies at points of \(S\setminus T\)
and at infinity.

Since \(T\) contains at least two points, the two conditions at infinity
are independent for differentials with only simple poles in
\(T\cup S\cup\{\infty\}\). Thus the space of possible differences has
dimension at most
\[
 \#(T\cup S)-2\le N+\#S-h-2<N+k-h-2 .
\]
Hence there is a nonzero \(\Phi\) with \(\varphi_*\Phi=\Phi\).

\paragraph{Comparison of masses.}
We also write \(|\Phi|\) for the mass measure of \(\Phi\) and
\(\varphi_*|\Phi|\) for its pushforward. By the triangle inequality
\(\varphi_*|\Phi|-|\Phi|\) is a nonnegative measure outside \(T\). For \(x\in T\)
of period \(s\), put
\[
 L_x=\sum_{j=0}^{s-1}|(\varphi^j)'(x)|,\qquad r_x=1/L_x .
\]
Since \(|\varphi'(x)|L_{\varphi(x)}=L_x-1+|(\varphi^s)'(x)|\le L_x\),
we have \(|\varphi'(x)|r_x\le r_{\varphi(x)}\).
Put \(Y_t=\sph\setminus\bigcup_{x\in T}B(x,tr_x)\).
For fixed \(\kappa>1\) and all sufficiently small \(t>0\),
\(\varphi(B(x,tr_x))\subset B(\varphi(x),\kappa t r_{\varphi(x)})\)
for every \(x\in T\). Hence \(\varphi^{-1}(Y_{\kappa t})\subset Y_t\),
and
\[
 0\le\int_{Y_{\kappa t}}(\varphi_*|\Phi|-|\Phi|)
 \le\int_{Y_t\setminus Y_{\kappa t}}|\Phi|
 \le C\log\kappa .
\]
Indeed the density near \(x\) is at most \(C_x/|z-x|^2\).
Letting \(t\) decrease to zero and then \(\kappa\) decrease to one
gives \(\varphi_*|\Phi|=|\Phi|\) outside \(T\).

\paragraph{Contradiction.}
By Picard's theorem there is a disk in the plane that does not meet \(S\cup T\) or
the zeros of \(\Phi\) and has infinitely many inverse branches \(g\). On this disk
\(\sum_g|g^*\Phi|=|\sum_gg^*\Phi|\). So the holomorphic functions \(g^*\Phi/\Phi\)
are nonnegative almost everywhere, and each of them is a positive constant
\(c_g\). Pulling back by \(\varphi\) we get \(\Phi=c_g\varphi^*\Phi\) on the image
of \(g\) and hence on \(\C\). Thus all \(c_g\) are equal, which contradicts
\(\sum_gc_g=1\).
\end{proof}

\section{A third proof of small cycles}\label{sec:nullstellensatz}
\markright{Appendix~\thesection\enspace\textperiodcentered\enspace A third proof of small cycles}

For rational maps and structurally finite entire functions,
Theorem~\ref{thm:main} already follows from Part~\ref{part:area}.
We give a third proof because the arithmetic method may be of
independent interest. As in Ch\'eritat's argument for quadratic polynomials
\cite{CheritatExplosion}, we first move the multiplier to a nearby root of unity.
There a bound for the number of cycles of parabolic petals ensures that some
coefficient in a finite Taylor jet of the iterate is not zero. The arithmetic
Nullstellensatz \cite{KPS} gives a lower bound for the size of this jet. We
transfer the bound to the original multiplier and use the estimates in
Lemma~\ref{lem:local} to find a cycle near the fixed point.

\begin{prop}\label{prop:arithmetic-cycles}
Let \(f\) satisfy the hypotheses of Proposition~\ref{prop:quantitative}. There are
constants \(C_f>0\) and \(A_f\ge2\) such that, for every sufficiently large
\(q=q_n\) with
\begin{equation}\label{eq:arithmetic-threshold}
                     \log q_{n+1}>C_fq^{A_f}\log q,
\end{equation}
the map \(f\) has a cycle of exact period \(q\) in \(\{|z|<C_fq^{-2}\}\).
\end{prop}

\begin{proof}[Proof of Theorem~\ref{thm:main} for \(\mathcal R\cup\mathcal{SF}\)]
In Section~\ref{sec:qd-returns} we have seen that the first return map \(f\) of a
Cremer cycle of a map in \(\mathcal R\cup\mathcal{SF}\) satisfies the hypotheses of
Proposition~\ref{prop:quantitative}. So
Proposition~\ref{prop:arithmetic-cycles} gives the hypothesis of
Proposition~\ref{prop:reduction} with \(A=A_f\).
\end{proof}

\subsection{Parameter families and the petal bound}

After a change of coordinate fixing zero, \(f\) is a member
\(g=g_{\lambda,y_0}\) of a family of maps \(g_{a,y}\) with \(g_{a,y}(0)=0\) and
\(g_{a,y}'(0)=a\) that depends on \(N\) complex parameters \((a,y)\). We choose the
family such that the following holds whenever \(a\) is a root of unity. No iterate
of \(g_{a,y}\) is the identity, and the number of cycles of attracting petals at
zero is at most a constant \(B\) that depends only on the family.

\paragraph{Rational maps.}
Let \(d=\deg f\). Conjugation by \(z\mapsto z/(1-tz)\) changes the quadratic
coefficient by \(t(\lambda^2-\lambda)\), so we can make it zero. Write the
resulting map as \(P/D\) with \(D(0)=1\) and both degrees at most \(d\). The first
nonzero term of \(P-\lambda zD\) has degree \(m\) with \(3\le m\le d+1\). If
\(m\le d\), then we can make its coefficient equal to one by a scaling, and we use
the family
\[
 g_{a,y}(z)=az+
 \frac{z^m+\sum_{j=m+1}^dc_jz^j-ab_dz^{d+1}}{D(z)},\qquad
 D(z)=1+\sum_{j=1}^db_jz^j .
\]
The terms of degree \(d+1\) cancel in the combined numerator. If \(m=d+1\), then
we make \(b_d=1\) by a scaling and use
\[
             g_{a,y}(z)=az-
              \frac{az^{d+1}}{1+\sum_{j=1}^{d-1}b_jz^j+z^d}.
\]
These families have \(1+d+(d-m)\) and \(d\) parameters, respectively. For
\(a\ne0\) each member has a nonzero higher coefficient and zero quadratic
coefficient. A M\"obius map fixing zero with zero quadratic coefficient is linear.
So even after cancellations the degree is at least two, and no iterate is the
identity. The parabolic petal bound gives \(B=2d-2\) \cite[pp.~1--2]{ep}.

For a polynomial we can instead make the leading coefficient one by a scaling and
use the family \(g_{a,y}(z)=az+\sum_{j=2}^{d-1}c_jz^j+z^d\) with \(N=B=d-1\), the
number of finite critical points counted with multiplicity.

\paragraph{Compositions of entire functions.}
If all factors are polynomials, then the polynomial family applies. Otherwise
write \(f=g_\ell\circ\cdots\circ g_1\) with \(g_j'=P_je^{Q_j}\), where
\(Q_j(0)=0\) after absorbing constants into \(P_j\). Put \(p_j=\deg P_j\) and
\(r_j=\deg Q_j\), with \(r_j=0\) for polynomial factors, and choose an index
\(j_*\) with \(r_{j_*}\ge1\). We use the rescaled factors
\(z\mapsto c_j^{-1}g_j(c_{j-1}z)\), where \(c_j=c_{j-1}g_j'(0)\) for \(j<\ell\) and
\(c_\ell=c_0\). Since every \(g_j'(0)\ne0\), we can choose \(c_0\ne0\) such that
\(Q_{j_*}(c_{j_*-1}z)\) is monic. The composition of the rescaled factors is
\(c_0^{-1}f(c_0z)\). The parameter family is
\[
 g_{a,y}=G_\ell\circ\cdots\circ G_1,\qquad
 G_j(z)=\int_0^z\left(a_j+\sum_{k=1}^{p_j}u_{jk}t^k\right)
              \exp\left(\sum_{k=1}^{r_j}v_{jk}t^k\right)\dd t,
\]
where \(a_j=1\) for \(j<\ell\), \(a_\ell=a\), and \(v_{j_*,r_{j_*}}=1\). All other
\(u_{jk}\) and \(v_{jk}\) are free. Thus \(N=\sum_j(p_j+r_j)\).

For \(a\ne0\) the factors are not constant, and \(G_{j_*}\) is transcendental. By
Picard's theorem it has an infinite fiber. The image of the preceding composition
omits at most one point, so it contains infinitely many points of this fiber.
Hence \(g_{a,y}\) is not injective, and no iterate is the identity, even as a
germ. The factor \(G_j\) has at most \(p_j+r_j\) finite singular values, by the
characterization of structurally finite functions in \cite[Theorem~1.1]{ok} and the
count of critical points for polynomials. So by \eqref{eq:singular-composition} the composition has at most
\(B=N\) finite singular values, and the petal bound for maps of finite type applies
\cite[Lemma~7.4]{bee}. The singular value at infinity does not matter, since it has
no forward orbit.

\paragraph{The resonant iterate.}
Let \(a\) be a root of unity of order \(\tau\). Since \(g_{a,y}\) commutes with
its \(\tau\)-th iterate, the first nonlinear term of this iterate has degree
\(1+\nu\tau\) for some \(\nu\ge1\). The \(\nu\tau\) attracting petals form
\(\nu\) cycles under \(g_{a,y}\). So in each of the families
\begin{equation}\label{eq:arithmetic-petals}
          g_{a,y}^\tau(z)
            =z+uz^{1+\nu\tau}+O(z^{2+\nu\tau}),
            \qquad u\ne0,\quad1\le\nu\le B.
\end{equation}

\subsection{A lower bound at resonance}

Fix \(q\ge2\) and put \(J=Bq+1\). For \(2\le k\le J\) let
\[
 L_k(a,y)=k!\,[z^k](g_{a,y}^q(z)-z),\qquad
 R_k(a,y)=L_k(a,y)\bmod(a^q-1),
\]
where the remainder has degree less than \(q\) in \(a\). We estimate the degrees
and the coefficients of these polynomials and then apply the Nullstellensatz.

\paragraph{Degrees.}
Every derivative of order \(k\ge1\) at zero of one of the maps above, or of one of
the factors \(G_j\), is a polynomial in \((a,y)\) with integer coefficients and
degree at most \(k-1\) in \(y\). For the rational families this follows by
expanding \(1/D\). Its coefficient of degree \(j\) in \(z\) has degree at most
\(j\) in the parameters, and the nonlinear part of the numerator starts in degree
at least three with coefficients at most linear in \(y\). For a factor \(G_j\)
write \(G_j'=PE\) with \(E=e^Q\). Differentiating \(E'=Q'E\) and using
\(E(0)=1\) we see that \(E^{(i)}(0)\) is an integer polynomial of degree at most
\(i\) in the parameters. The constant term of \(P\) does not depend on \(y\), so
Leibniz's rule gives the bound. The polynomial case is immediate.

The \(k\)-th derivative at zero of a composition of germs fixing zero is a sum over
the partitions \(\pi\) of \(\{1,\ldots,k\}\). Each term contains an outer derivative
of order \(\#\pi\) and an inner derivative of order \(\#\beta\) for each block
\(\beta\in\pi\). Since
\[
                (\#\pi-1)+\sum_{\beta\in\pi}(\#\beta-1)=k-1,
\]
the integrality and the bound for the degree in \(y\) persist under composition. It
follows that \(R_k\) has integer coefficients and total degree at most
\(q+k-2=O(q)\).

\paragraph{Coefficients.}
If all parameters have modulus at most one, then
\(|g_{a,y}(z)-az|\le M|z|^2\) on a fixed disk about zero. The proof of
Lemma~\ref{lem:local}\ref{it:orbit} then gives \(|g_{a,y}^q(z)|\le2|z|\) for
\(|z|\le c/q\) with a small constant \(c>0\). By Cauchy's estimate
\[
                        |L_k(a,y)|\le3k!(q/c)^{k-1}.
\]
For \(0\le j<q\) the coefficient of \(a^j\) in \(R_k\) is
\(q^{-1}\sum_{\omega^q=1}\omega^{-j}L_k(\omega,y)\), so it satisfies the same bound
if all coordinates of \(y\) have modulus at most one. Cauchy's estimate in \(y\)
shows that the logarithm of the largest modulus of a coefficient of \(R_k\) is
\(O(q\log q)\), if \(R_k\ne0\).

\paragraph{The Nullstellensatz.}
The polynomials \(a^q-1,R_2,\ldots,R_J\) have no common zero over \(\C\). To see
this, let \(a\) be a \(q\)-th root of unity, and let \(\tau\) be its order. In the
\((q/\tau)\)-th iterate of \eqref{eq:arithmetic-petals} the coefficient of degree
\(1+\nu\tau\le J\) is \((q/\tau)u\ne0\). Since \(R_k=L_k\) at such points, at least
one \(R_k\) does not vanish.

The arithmetic Nullstellensatz of Krick, Pardo and Sombra
\cite[Theorem~1]{KPS} now gives an identity
\[
          b=V(a^q-1)+\sum_{k=2}^JU_kR_k,\qquad
                    b\in\mathbb Z\setminus\{0\},
\]
with polynomials \(V\) and \(U_k\) with integer coefficients, where \(U_k=0\) if
\(R_k=0\). For a system of \(e\) equations in \(N\) variables with maximal degree
\(D_0\) and maximal logarithmic height \(H_0\) of the coefficients, the degrees and
heights of the multipliers are \(O_N(D_0^N)\) and
\(O_N(D_0^N(H_0+\log e+D_0))\). In our case these are \(O(q^N)\) and
\(O(q^{N+1}\log q)\).

Let \(\omega^q=1\). At the point \((\omega,y_0)\) each \(U_k\) is at most
\(\exp(Cq^{N+1}\log q)\) in modulus, because for fixed \(N\) the number of
monomials is polynomial in the degree, and each monomial is at most a constant to
the power of the degree. Since \(R_k(\omega,y_0)=L_k(\omega,y_0)\), evaluation of
the identity gives
\[
 1\le|b|\le(J-1)\max_{2\le k\le J}|U_k(\omega,y_0)|
                   \max_{2\le k\le J}|L_k(\omega,y_0)| .
\]
The passage from derivatives to coefficients costs at most a factor \(J!\), and
\(\log(J!)=O(q\log q)\). We conclude that
\begin{equation}\label{eq:arithmetic-jet}
   \max_{2\le k\le J}\bigl|[z^k](g_{\omega,y_0}^q(z)-z)\bigr|
                  \ge\exp(-Cq^{N+1}\log q).
\end{equation}
Here \(y_0\) can be any vector of complex parameters, and \(C\) depends on
\(y_0\).

\subsection{Transfer to the irrational multiplier}

\begin{proof}[Proof of Proposition~\ref{prop:arithmetic-cycles}]
Let \(q=q_n\) and \(\omega=e^{2\pi ip_n/q}\). Then
\(|\lambda-\omega|\le2\pi/(qq_{n+1})\). For the fixed parameter \(y_0\) the bound
\(|L_k(a,y_0)|\le3k!(q/c)^{k-1}\) still holds for \(|a|\le1\), with a constant
\(c>0\) that depends on \(y_0\). The degree of \(L_k\) in \(a\) is \(O(qk)\). In
fact a derivative of order \(j\ge1\) at zero of one of the maps or factors above
has degree at most \(j\) in \(a\), and the same formula with partitions gives the
bound \(ik\) for a composition of \(i\) of them. By Cauchy's estimate on the unit
circle in \(a\) and \(|\lambda^j-\omega^j|\le j|\lambda-\omega|\) we get
\[
 |L_k(\lambda,y_0)-L_k(\omega,y_0)|
                 \le\exp(C'q\log q)|\lambda-\omega| .
\]
Let \(A_f=N+1\). If \eqref{eq:arithmetic-threshold} holds with a sufficiently
large \(C_f\), then by \eqref{eq:arithmetic-jet} the power series of
\(g^q(z)-z\) has a coefficient of degree \(k\) with \(2\le k\le J\) and modulus at
least \(\frac12\exp(-Cq^{A_f}\log q)\).

We apply Lemma~\ref{lem:local} to the normalized germ \(g\), with
\(r=c/q^2\). Suppose that \(g^q\) has no fixed point in \(4r\D\) other than zero.
Then Lemma~\ref{lem:local}\ref{it:harnack} and Cauchy's estimate on \(|z|=2r\)
give
\[
  \max_{2\le k\le J}\bigl|[z^k](g^q(z)-z)\bigr|
                   \le C(2r)^{1-J}q_{n+1}^{-1/3} .
\]
Since \((J-1)\log(1/(2r))=O(q\log q)\), this contradicts the lower bound if
\(C_f\) is sufficiently large. So there is a fixed point, and by
Lemma~\ref{lem:local}\ref{it:period} it belongs to a cycle of exact period \(q\)
in \(8r\D\). The coordinate change back to \(f\) does not depend on \(q\) and
multiplies the radius by at most a constant.
\end{proof}

\section*{Genesis of the paper and AI statement}
\phantomsection
\addcontentsline{toc}{section}{Genesis of the paper and AI statement}
\markright{Genesis of the paper and AI statement}

This paper grew out of extended conversations with ChatGPT (various
models up to GPT-6.3 Astra) and occasional discussions with Claude
(up to Opus~5.6).

The three proofs of the small-cycles theorem appear here in reverse
chronological order. While I was studying a more
specialized family of maps, ChatGPT suggested using the arithmetic
Nullstellensatz to prove the existence of small cycles at every Cremer
point of a rational map. We then extended the argument to structurally
finite entire functions. Appendix~\ref{sec:nullstellensatz} presents this
proof.

Further discussions led to the quadratic differential argument in
Part~\ref{part:qd}. This argument yields small cycles under a weaker
arithmetic hypothesis, although either proof suffices in combination
with P\'erez-Marco's theorem. More importantly, this approach
also established the necessity of the Brjuno
condition. The manuscript still needed substantial editing, but given
the pace of AI-assisted mathematical research, I decided to post the
first version on arXiv without delay.

While revising the paper, I asked ChatGPT whether we could adapt
the hyperbolic area method from Ye's new proof of the No Wandering
Domains Theorem \cite{Ye}. This question led to the Dirichlet energy
argument in Part~\ref{part:area}, which proves both the necessity of
the Brjuno condition and the existence of small cycles for the larger
class \(\mathcal R\cup\Speiser\). Hyperbolic area still plays a role
in the proof. We use it to bound the Dirichlet energy of a cutoff
function on the thick part of a punctured sphere.

Investigating further, we discovered that the Dirichlet energy method also gives a new proof of the sufficiency of the Brjuno condition, including Yoccoz's lower bound for the size of the Siegel disk in terms of the Brjuno function. This motivated yet another major revision and restructuring of the paper.

Once these results were written up, I decided to use ChatGPT to verify
the whole paper in Lean, including all auxiliary results. In the course
of this project we found that the methods of this paper also give a new
proof of P\'erez-Marco's small-cycles theorem, which is now included in
Section~\ref{sec:local-cycles}.

While the earlier proofs of small cycles and of the necessity of the Brjuno condition have been superseded by the Dirichlet energy method, I decided to leave them in the arXiv version, since the techniques used may be useful in other contexts in complex dynamics.

I made extensive use of AI in writing, editing, and proofreading
the paper. In particular, giving high-level editing instructions to AI without having to dig into \LaTeX\ technicalities has been a sea change in my writing process. That said, I take full responsibility for the correctness and presentation of the results in this paper. The Lean verification was produced completely by AI, mainly by ChatGPT.

\begingroup
\small\raggedright
\markright{References}
\phantomsection
\addcontentsline{toc}{section}{References}
\let\bibliographylist\thebibliography
\renewcommand{\thebibliography}[1]{%
  \bibliographylist{#1}\setlength{\itemsep}{1pt plus 1pt minus 1pt}}
\bibliographystyle{amsalpha}
\bibliography{brjuno_optimality_and_small_cycles}
\endgroup

\medskip
\noindent
\begin{minipage}[t]{0.48\linewidth}
\small\raggedright
\textsc{Lukas Geyer}\\[.3ex]
Department of Mathematical Sciences\\
Montana State University\\
Bozeman, MT 59717, USA\\
\href{mailto:geyer@montana.edu}{\texttt{geyer@montana.edu}}
\end{minipage}
\end{document}